\documentclass[11pt]{article}

\usepackage[a4paper,margin=1in]{geometry}
\usepackage{amsmath,amssymb,amsthm,mathtools}
\usepackage{bm}
\usepackage{graphicx}
\usepackage{xcolor}
\usepackage{microtype}
\usepackage{booktabs}
\usepackage{cite}
\usepackage[colorlinks=true,linkcolor=blue!55!black,citecolor=blue!55!black,urlcolor=blue!55!black]{hyperref}

\theoremstyle{plain}
\newtheorem{theorem}{Theorem}[section]
\newtheorem{corollary}[theorem]{Corollary}
\newtheorem{lemma}[theorem]{Lemma}
\newtheorem{proposition}[theorem]{Proposition}
\theoremstyle{definition}
\newtheorem{remark}{Remark}[section]

\newcommand{\Om}{\Omega}
\newcommand{\ep}{\epsilon_\phi}
\newcommand{\epp}{\epsilon_p}
\newcommand{\epn}{\epsilon_n}
\newcommand{\dD}{\partial\Omega_D}
\newcommand{\dN}{\partial\Omega_N}
\newcommand{\HD}{H^1_D(\Om)}
\newcommand{\nrm}[2][2]{\lVert #2\rVert_{L^{#1}(\Om)}}
\newcommand{\dx}{\,\mathrm{d}x}
\newcommand{\dt}{\,\mathrm{d}t}
\newcommand{\grad}{\nabla}
\newcommand{\T}{\mathcal{T}}
\newcommand{\Ec}{E_{c}}
\newcommand{\Gs}{G_{\ast}}
\newcommand{\half}{\tfrac12}
\newcommand{\eqdef}{\vcentcolon=}
\newcommand{\VT}{V^\ast_{\Theta}}
\newcommand{\Vs}{V^\ast_{\mathrm{sharp}}}
\newcommand{\lmax}{\lambda_{\mathrm{lead}}}
\DeclareMathOperator{\diver}{div}

\title{\bfseries Asymptotic stability of stationary solutions of a drift--diffusion system for electrical discharge in MEMS micro-gaps}
\author{Runan He\thanks{Instituto de Ciencias Matem\'aticas (ICMAT), Calle Nicol\'as Cabrera 13--15, Campus de Cantoblanco, 28049 Madrid, Spain. E-mail: \texttt{runan.he@icmat.es}}}
\date{}

\begin{document}
\maketitle

\begin{abstract}\noindent
We study the stability of steady states of a drift--diffusion--Poisson model for electrical discharge in MEMS
micro-gaps, with Townsend ionisation and attachment. For steady states with bounded densities and field, small $L^2$ perturbations decay exponentially whenever an
explicit number $\Theta$ of the steady state and the physical constants is less than one; the criterion improves
below the critical field, where ionisation balances attachment. It is sufficient but not sharp. For the quiescent (injection-free) state
between parallel electrodes the linearisation has explicit spectrum, and the sharp
threshold voltage, the first root of $g(V)=\pi^2+V^2/4$ ($g$ the net ionisation rate), is the counterpart of the sparking voltage of the
Degond--Lucquin-Desreux--Morrow model. Below it we
prove nonlinear stability, beyond it instability up to a re-stabilisation voltage,
and compare it with the threshold guaranteed by $\Theta<1$. At the sharp threshold a curve of positive steady states satisfying the
hypotheses of the stability theorem bifurcates from the quiescent state (Crandall--Rabinowitz). The bifurcation is
transcritical, with direction given by an explicit integral; for the parameters computed, the positive branch is supercritical and linearly stable (exchange of stability), as computations
confirm. One-dimensional computations of injected branches and spectra complement the analysis. A formal relative-entropy computation identifies the steady current and the ionisation source as
obstructions to the free-energy method.
\end{abstract}



\section{Introduction}\label{sec:intro}

\paragraph{Motivation.}
Electrostatically actuated microelectromechanical systems (MEMS) operate with electrode gaps of a few micrometres,
often in air at atmospheric pressure, where electrical discharge is a reliability concern. At such
separations breakdown deviates from Paschen's law \cite{TorresDhariwal}, discharges in planar MEMS have
been measured \cite{StrongSkinnerTien}, and modified Paschen curves with field emission have been proposed \cite{GoPohlman,LovelessGarner}.
Electrons multiply by Townsend's impact ionisation, whose rate increases steeply with the field
\cite{Townsend,Raizer}, and in an electronegative gas such as air are also lost by attachment \cite{Raizer}. It therefore matters whether an operating point is robust to small
space-charge fluctuations and at which voltage this fails.

\paragraph{The model.}
We study the scaled drift--diffusion--Poisson model \eqref{eq:trans}--\eqref{eq:bc} of \cite{GHL,HX} for a MEMS micro-gap. Positive ions $p$ and
electrons $n$ drift in the self-consistent field $-\grad\phi$, diffuse, and are advected by a prescribed
incompressible gas flow $\bm v$. Both species are created in pairs at the rate $F=\epn\,n\,g(|\grad\phi|)$, where the
\emph{ionisation gate} $g(s)=s\big(\alpha_1e^{-\alpha_2/s}-\eta_0\big)$ (Townsend ionisation minus attachment, times the
field strength $s$) is negative below the critical
field $\Ec=\alpha_2/\ln(\alpha_1/\eta_0)$ and positive above it. The electrodes carry Dirichlet data and the other
walls are insulating. Such fluid models are standard in discharge physics \cite{Morrow85,EbertEtAl06,DegondLD07};
ours is a variant of the Degond--Lucquin-Desreux--Morrow model \cite{Morrow85,DegondLD07,SuzukiTani18} with ion
diffusion, attachment and gas flow but without secondary emission.

\paragraph{Previous analysis and the question.}
Gimperlein, He and Lacey \cite[Thm.~1.1]{GHL} prove local-in-time existence and uniqueness of weak solutions of
the transient system in $d\in\{2,3\}$ and ask whether the densities blow up in finite time \cite[Rem.~1.2]{GHL}.
He \cite{He26} shows that a finite-time singularity forces the space charge $p-n$ to be unbounded in
$H^{-1}_D(\Om)$, so that blow-up cannot be quasi-neutral, and proves global existence for equal
diffusivities and a bounded vacuum field; the stability of stationary
discharges is posed there as the open breakdown-threshold problem \cite[Problem~6.2]{He26}. He and Xie \cite{HX}
prove existence of stationary weak solutions with uniform $L^\infty$ bounds under a smallness assumption on the
data, and compute them in planar and axisymmetric geometries. None of these papers addresses the
\emph{dynamic} stability of the steady states, whether small perturbations of the densities decay and
how this depends on the voltage $V$, which is our question.

Other discharge models are locally well posed \cite{SeverinNouri02,SuzukiTani18}.
Closest to this paper is work on the Degond--Lucquin-Desreux--Morrow model between parallel plates
without secondary emission: Suzuki and Tani \cite{SuzukiTani20} show that the trivial (zero-density) solution loses
stability at a threshold voltage, the \emph{sparking voltage}, so that a discharge can occur even without the
$\gamma$-mechanism, and obtain a bifurcation of nontrivial steady states there. Strauss and Suzuki \cite{StraussSuzuki19} construct a global branch of steady states emanating from the
sparking voltage, along which either the density becomes unbounded or the branch terminates at an anti-sparking
voltage. The Townsend-to-glow transition has been analysed in one dimension \cite{SijacicEbert02}.

\paragraph{Related mathematical literature.}
Mock \cite{Mock74,Mock75} first studied the initial-value problem and the large-time behaviour of the van Roosbroeck
(semiconductor drift--diffusion) system. The free-energy method gives global solutions \cite{Gaj,GG} and, under sufficient conditions, convergence to thermal equilibrium or
quasi-equilibrium \cite{Gaj}, and under small data the steady state is unique and attracts arbitrary perturbations
exponentially \cite{Gaj85b}; see also \cite{Markowich,MRS,Jungel}, \cite{Jungel16} for entropy methods, \cite{GH97}
for electro-reaction--diffusion systems and \cite{KNR} for classical solutions in two dimensions with mixed boundary
conditions. These results do not transfer to a biased, ionisation-driven discharge
(Section~\ref{sec:relation}). The principle of linearised stability \cite{Henry,Lunardi,Pruss,PSZ09} needs no
Lyapunov functional but requires spectral information, which is rarely explicit for non-self-adjoint operators; for
a positive corona discharge, Budd \cite{Budd} shows that the steady state may lose stability to a travelling wave.

\paragraph{Contributions.}
Let $(\phi_\ast,p_\ast,n_\ast)$ be a steady state with $0\le p_\ast,n_\ast\le K$ and bounded field, as in hypothesis
(H1) of Section~\ref{sec:setup}, where (H0) and (H2) are the cited existence and regularity results.
\begin{enumerate}
\item \emph{A conditional stability theorem} (Theorem~\ref{thm:main}). An explicit dimensionless number $\Theta$,
built from the steady state, the gate on the steady field, the mobilities $\epp,\epn$, the permittivity $\ep$ and the
Poincar\'e constant $\lambda_1$, is defined in \eqref{eq:Theta}. If $\Theta<1$, every admissible
perturbation small in $L^2$ decays exponentially, at the explicit energy rate
$\omega=\frac{3\epp\epn\lambda_1}{2\bar\epsilon}(1-\Theta)$. Along a branch of steady states parametrised by $V$,
$\Theta<1$ defines the guaranteed threshold $\VT$.
\item \emph{Two refinements} (Theorem~\ref{thm:main}(b), Corollary~\ref{cor:subT}). For a sub-critical field (steady field below $\Ec$), the positive part of the ionisation term drops out of $\Theta$. For any field, the Coulomb
self-interaction of the perturbation can be bounded using only $p,n\ge0$, at the cost of replacing $\Theta$ by
$\Theta^+$; smallness is then needed only for the cubic term generated by the field dependence of the gate.
\item \emph{An explicitly solvable example} (Section~\ref{sec:quiescent}). On a slab with two plane electrodes,
insulating side walls and no injection, the \emph{quiescent state} $\phi_\ast=V(1-x_1)$, $p_\ast=n_\ast=0$ is a steady
state for every $V$. Here $\Theta$, $\VT$ and the full spectrum of the linearisation $\mathcal L_\ast$ are
explicit, and the sharp threshold $\Vs$ is the first root of $g(V)=\pi^2+V^2/4$, a Townsend-type self-sustainment
condition in which electron back-diffusion replaces secondary emission. It is the counterpart of the sparking voltage of \cite{SuzukiTani20}. We obtain the comparison with $\VT$, nonlinear stability below
$\Vs$ at a rate arbitrarily close to the linear one, and instability, even within nonnegative perturbations, wherever
$g(V)>\pi^2+V^2/4$, i.e.\ up to a re-stabilisation voltage $V^{\ast\ast}$. For $\alpha_1=6$, $\alpha_2=0.4$, $\eta_0=0.1$ and $\epp=\epn$, one has $\VT=1.18$ against
$\Vs=2.26$. For $\alpha_1=1.5$ (the He--Xie regime of Section~\ref{sec:numerics}), the quiescent state is stable at every voltage, although
$\Theta\ge1$ for $V\ge\VT\approx3.932$.
\item \emph{Steady states by bifurcation} (Section~\ref{sec:bif}). Following Suzuki and Tani
\cite{SuzukiTani20}, the Crandall--Rabinowitz theorem \cite{CR71} gives
a curve of steady states bifurcating from the quiescent state at $\Vs$ (Theorem~\ref{thm:bif}). For one sign of the
parameter the densities are positive and bounded and the field is bounded, so these states satisfy (H1): they
are admissible steady states for Theorem~\ref{thm:main}, obtained independently of the existence theory of \cite{HX}.
Stability is decided spectrally (Proposition~\ref{prop:bif-stab}): the bifurcation is transcritical, with
direction given by an explicit integral ($\tau'(0)=0.531$ for the parameters of Section~\ref{sec:linstab}), and the
positive branch is supercritical and takes over the stability of the quiescent state (exchange of stability
\cite{CR73}). The computed branch agrees with both predictions (the slopes of $V$ in the total charge and of the leading
eigenvalue) to within $0.02$ per cent. Small injection unfolds this bifurcation (Proposition~\ref{prop:bif-inj}).
\item \emph{A one-dimensional numerical study} (Section~\ref{sec:linstab}). For the gap $(0,1)$ with injected electrode densities $p=n=\delta$, we compute branches of steady states and the spectrum of $\mathcal L_\ast$
with a Scharfetter--Gummel discretisation \cite{SG69}, checked under mesh refinement. In the He--Xie regime,
$\VT\approx3.91$ for $\delta=10^{-3}$, while the steady state is linearly stable for all computed $V\in[0.05,14]$. With
strong multiplication ($\alpha_1=6$, $\ep=0.02$), the computed injection-free branch confirms
Proposition~\ref{prop:bif-stab}, and injection turns the bifurcation at $\Vs$ into an imperfect one: for
small $\delta$ the leading eigenvalue comes within about $0.80\sqrt\delta$ of zero near $\Vs$, but the injected
branch remains linearly stable, with respect to perturbations independent of the transverse variables, throughout the
computed range. Once the electrode boundary layers are resolved, the branch shows neither a fold nor an asymptote up
to $V=8.31$; the apparent runaway on uniform meshes is a discretisation artefact.
\item \emph{A structural comparison} (Section~\ref{sec:relation}). A formal relative-entropy computation identifies
two obstructions to the free-energy method, the steady current and the ionisation source, and the linearisation is
not self-adjoint. This indicates why these tools, applied directly, give no more than conditional, local results.
\end{enumerate}
We do not determine the sharp threshold for general steady states in $d\in\{2,3\}$, treat large perturbations,
include secondary emission, or continue the bifurcating branch globally; whether it ends at $V^{\ast\ast}$, as at the anti-sparking voltage of \cite{StraussSuzuki19}, remains open (Section~\ref{sec:concl}).

\paragraph{Outline.}
Section~\ref{sec:setup} states the model and hypotheses, Section~\ref{sec:thm} the main results and the
sharp threshold, and Section~\ref{sec:proof} the proofs. Section~\ref{sec:quiescent} treats the quiescent state,
Section~\ref{sec:bif} the bifurcating steady states, and Section~\ref{sec:linstab} linearised stability and
the computations. Section~\ref{sec:concl} discusses admissible
perturbations, the relation to the free-energy method and the equilibrium theory, and open problems.

\section{Setting and standing hypotheses}\label{sec:setup}

We work with the scaled drift--diffusion model of \cite{HX}, in its time-dependent form. On a bounded domain $\Om\subset\mathbb{R}^d$, $d\in\{2,3\}$, whose boundary consists of an electrode part $\dD$ and an insulating part $\dN$ (assumption (A) below),
the unknowns are the electrostatic potential $\phi$, the positive-ion density $p$ and the electron density
$n$, governed by
\begin{subequations}\label{eq:trans}
\begin{align}
 -\ep\,\Delta\phi &= p-n, & &\text{in }\Om\times(0,\infty),\label{eq:trans-phi}\\
 \partial_t p-\diver\!\big(\epp\grad p+p\,(\epp\grad\phi-\bm v)\big) &= F(n,|\grad\phi|), & &\text{in }\Om\times(0,\infty),\label{eq:trans-p}\\
 \partial_t n-\diver\!\big(\epn\grad n-n\,(\epn\grad\phi+\bm v)\big) &= F(n,|\grad\phi|), & &\text{in }\Om\times(0,\infty),\label{eq:trans-n}\\
 F(n,s) &= \epn\,n\,s\,\big(\alpha_1 e^{-\alpha_2/s}-\eta_0\big),\label{eq:source}
\end{align}
\end{subequations}
subject to mixed boundary conditions
\begin{equation}\label{eq:bc}
 \phi=\phi_D,\ \ p=p_D,\ \ n=n_D \ \ \text{on }\dD,\qquad
 \nu\!\cdot\!\grad\phi=\nu\!\cdot\!\grad p=\nu\!\cdot\!\grad n=0 \ \ \text{on }\dN ,
\end{equation}
and to an initial condition $(p,n)|_{t=0}=(p_0,n_0)$. The constants satisfy
$\ep,\epp,\epn>0$, $\alpha_1,\alpha_2>0$, $\eta_0\ge0$; the prescribed gas velocity $\bm v\in H^2(\Om)^d$ is
\emph{incompressible and tangential},
\begin{equation}\label{eq:vel}
 \diver\bm v=0\ \text{ in }\Om,\qquad \nu\cdot\bm v=0\ \text{ on }\partial\Om,
\end{equation}
and we take $\bm v$ and the boundary data time-independent, so that \eqref{eq:trans} possesses genuine steady
states. The stationary version of \eqref{eq:trans}, with $\partial_t p=\partial_t n=0$, is the system analysed
in \cite{HX}.

Throughout, $\HD=\{u\in H^1(\Om):u=0\text{ a.e.\ on }\dD\}$ and $\HD'=H^{-1}_D(\Om)$ is its dual. Since $\Om$ is connected and $|\dD|>0$ by (A1) below,
the Poincar\'e inequality for mixed conditions holds: there is a constant $\lambda_1>0$ (the lowest
Dirichlet--Neumann eigenvalue of $-\Delta$) with
\begin{equation}\label{eq:poincare}
 \lambda_1\,\nrm{u}^2\le \nrm{\grad u}^2,\qquad \forall\,u\in\HD .
\end{equation}
We write $c_0$ for the constant in the Sobolev inequality $\nrm[3]{u}\le c_0\nrm{\grad u}$, $u\in\HD$ \cite[(2.1)]{HX} (finite since $d\le3$), $c_S$ for the norm of the embedding $H^2(\Om)\hookrightarrow
W^{1,6}(\Om)$, and $c_R$ for the $H^2$-regularity constant of the mixed problem in Lemma~\ref{lem:H2} below. Finally, set
\begin{equation}\label{eq:epbar}
 \underline\epsilon\eqdef\min\{\epp,\epn\},\qquad \bar\epsilon\eqdef\max\{\epp,\epn\}.
\end{equation}

\paragraph{The ionisation gate.} It is convenient to factor the source through the scalar gate
\begin{equation}\label{eq:g}
 g(s)\eqdef s\big(\alpha_1 e^{-\alpha_2/s}-\eta_0\big),\quad s>0,\qquad g(0)\eqdef0=g(0^+),\qquad F(n,s)=\epn\,n\,g(s).
\end{equation}
A direct computation gives, for $s>0$,
\[
 g'(s)=\alpha_1 e^{-\alpha_2/s}\Big(1+\tfrac{\alpha_2}{s}\Big)-\eta_0\in(-\eta_0,\ \alpha_1-\eta_0),
\]
since $u\mapsto\alpha_1 e^{-u}(1+u)$ decreases on $(0,\infty)$ from $\alpha_1$ to $0$. Hence $g$ is globally
Lipschitz on $(0,\infty)$ with
\begin{equation}\label{eq:Lg}
 L_g\eqdef\sup_{s>0}|g'(s)|=\max\{\eta_0,\ \alpha_1-\eta_0\}\quad(\le\alpha_1+\eta_0),\qquad |g(s)|\le L_g\,s .
\end{equation}
When $\alpha_1>\eta_0>0$, the gate changes sign at the critical field
\begin{equation}\label{eq:Ec}
 \Ec\eqdef\frac{\alpha_2}{\ln(\alpha_1/\eta_0)},\qquad
 g(s)<0\ \text{ for }0<s<\Ec,\qquad g(s)>0\ \text{ for }s>\Ec .
\end{equation}
(If $\alpha_1\le\eta_0$, then $g<0$ for all $s>0$.)
Physically, $g<0$ is the net-attachment regime (a sink) and $g>0$ the net-ionisation regime (a source).
Thus $\Ec$ is the field at which ionisation balances attachment (the critical field of an electronegative gas); it is not a breakdown field. Since the model has no secondary emission, electrons can be regenerated upstream only by back-diffusion (see Section~\ref{sec:quiescent}).

\paragraph{Standing assumption (A).} The following conditions, those of \cite[Assumption~1.5]{GHL} and \cite[Assumption~2.1]{He26} in the notation of \eqref{eq:trans}, are in force throughout.
\begin{itemize}
\item[\textnormal{(A1)}] \emph{(Domain).} $\Om$ is a bounded domain, $\partial\Om=\dD\cup\dN$ with $\dD\cap\dN=\emptyset$, the sets $\dD,\dN$ are open subsets of $\partial\Om$ of class $C^{1,1}$ enclosing an angle at most $\pi/2$, and $|\dD|>0$.
\item[\textnormal{(A2)}] \emph{(Electrode potential).} The electrode potential is the trace on $\dD$ of a function in $H^2(\Om)$. We denote by $\phi_D$ its harmonic extension, the solution of $\Delta\phi_D=0$ in $\Om$ with the electrode potential on $\dD$ and $\nu\cdot\grad\phi_D=0$ on $\dN$; it lies in $H^2(\Om)$ by \cite[Prop.~2.2]{GHL} (cf.\ Lemma~\ref{lem:H2}).
\item[\textnormal{(A3)}] \emph{(Carrier data).} $p_D,n_D\in W^{2,\sigma}(\Om)$ for some $\sigma\ge3$, $p_D,n_D\ge0$ in $\Om$, $\nu\cdot\grad p_D=\nu\cdot\grad n_D=0$ on $\dN$, and $R_a\le p_D,n_D\le R_b$ on $\dD$ for constants $0<R_a\le R_b$ (see Remark~\ref{rem:Ra}).
\item[\textnormal{(A4)}] \emph{(Gas velocity).} $\bm v\in H^2(\Om)^d$ is time-independent and satisfies \eqref{eq:vel}.
\end{itemize}
An initial datum $(p_0,n_0)$ is \emph{admissible} if $p_0,n_0\in H^1(\Om)$, $p_0,n_0\ge0$ a.e.\ in $\Om$ and $p_0-p_D,\,n_0-n_D\in\HD$; this is the class of \cite[Prop.~3.2]{He26}, which contains the compatible $W^{2,\sigma}$ data of \cite[Assumption~1.5]{GHL}. The model of \cite{GHL,He26} carries a permittivity $\epsilon_0$, diffusivities $\epsilon_\pm$ and mobilities $\mu_\pm$, with source $\mu_-n\,g(|\grad\phi|)$; system \eqref{eq:trans} is the case $\epsilon_0=\ep$, $\epsilon_+=\mu_+=\epp$, $\epsilon_-=\mu_-=\epn$ (the Einstein relation, as in \cite{HX}), and the results of \cite{GHL,He26} quoted below hold for arbitrary positive constants.

\begin{theorem}[Transient flow, property (H0); {\cite[Thm.~1.1]{GHL}}, {\cite[Thm.~3.1, Prop.~3.2, Lemma~3.3]{He26}}]\label{thm:H0}
Let assumption \textnormal{(A)} hold and let $(p_0,n_0)$ be admissible. Then \eqref{eq:trans}--\eqref{eq:bc} has a unique maximal weak solution $(\phi,p,n)$ on $[0,T_{\max})$, $T_{\max}\in(0,\infty]$, in the sense of \cite[Def.~2.2]{He26}: for every $T<T_{\max}$,
\begin{gather*}
 \phi\in L^\infty(0,T;H^2(\Om)),\qquad p,n\in L^\infty(0,T;L^2(\Om))\cap L^2(0,T;H^1(\Om))\cap H^1(0,T;\HD'),\\
 p-p_D,\,n-n_D\in L^2(0,T;\HD),\qquad p,n\ge0\ \text{ a.e.\ in }\Om\times(0,T),
\end{gather*}
$\phi(t)-\phi_D\in\HD$ satisfies the weak form of \eqref{eq:trans-phi} for a.e.\ $t$, and \eqref{eq:trans-p}--\eqref{eq:trans-n} hold for a.e.\ $t$ in the weak (conservative) form, tested with functions in $\HD$. If $T_{\max}<\infty$, then $\limsup_{t\uparrow T_{\max}}\big(\nrm{p(t)}+\nrm{n(t)}\big)=\infty$.
\end{theorem}

Existence, uniqueness and nonnegativity for the data of \cite[Assumption~1.5]{GHL} is \cite[Thm.~1.1]{GHL}; the extension to admissible data is \cite[Prop.~3.2]{He26}, the maximal solution is constructed in \cite[Sect.~3.1]{He26}, and the blow-up alternative, conjectured in \cite[Rem.~1.2]{GHL}, is \cite[Lemma~3.3]{He26}. If $(\phi_\ast,p_\ast,n_\ast)$ satisfies (H1) below, then $p-p_\ast,\,n-n_\ast\in L^2(0,T;\HD)\cap H^1(0,T;\HD')$ for every $T<T_{\max}$, because $p-p_D\in L^2(0,T;\HD)$ while $p_\ast-p_D\in\HD$ does not depend on $t$. Only the properties listed in Theorem~\ref{thm:H0} are used below.

\begin{remark}[Continuation and global existence]
If $T_{\max}<\infty$, then by \cite[Thm.~1.1]{He26} $\int_0^{T_{\max}}\nrm{\grad\phi(t)}^{2\kappa}\dt=\infty$, with $\kappa=1$ for $d=2$ and $\kappa=2$ for $d=3$, hence $\limsup_{t\uparrow T_{\max}}\|p(t)-n(t)\|_{\HD'}=\infty$: a finite-time singularity is carried by a macroscopic separation of charge. When $\epp=\epn$ (equal diffusivities in the scaled model) and $\grad\phi_D\in L^\infty(\Om)$, \cite[Thm.~1.2]{He26} gives $T_{\max}=\infty$ for every admissible datum \cite[Sect.~3.1]{He26}. We do not use these results.
\end{remark}

\begin{remark}[On the lower bound $R_a$]\label{rem:Ra}
Sections~\ref{sec:quiescent}--\ref{sec:bif} concern the injection-free data $p_D=n_D=0$, which the condition $R_a>0$ in (A3) excludes. Our reading of the proofs is that this condition is inessential. In \cite{GHL} it is used only in the proof of \cite[Lemma~4.1]{GHL} (nonnegativity of the approximate densities), where it serves to conclude that the negative parts of $p$ and $n$ vanish on $\dD$; this conclusion holds for $p_D,n_D\ge0$ as well. The constants $R_a,R_b$ do not enter the estimates of \cite{He26}, as the discussion of the constants in \cite[Rem.~4.8]{He26} records. We therefore use Theorem~\ref{thm:H0} also for $p_D=n_D=0$.
\end{remark}

\paragraph{Hypothesis (H1): steady state.} We assume that $(\phi_\ast,p_\ast,n_\ast)\in(H^1(\Om))^3$ is a weak solution of
the stationary counterpart of \eqref{eq:trans}--\eqref{eq:bc} with the data of (A2)--(A3), or with $p_D=n_D=0$ (Remark~\ref{rem:Ra}): $\phi_\ast-\phi_D,\,p_\ast-p_D,\,n_\ast-n_D\in\HD$ and, for all $v\in\HD$,
\begin{gather*}
 \ep\!\int_\Om\!\grad\phi_\ast\cdot\grad v\dx=\int_\Om\!(p_\ast-n_\ast)v\dx,\\
 \int_\Om\!\big(\epp\grad p_\ast+p_\ast(\epp\grad\phi_\ast-\bm v)\big)\cdot\grad v\dx=\int_\Om\!F(n_\ast,|\grad\phi_\ast|)\,v\dx,\\
 \int_\Om\!\big(\epn\grad n_\ast-n_\ast(\epn\grad\phi_\ast+\bm v)\big)\cdot\grad v\dx=\int_\Om\!F(n_\ast,|\grad\phi_\ast|)\,v\dx;
\end{gather*}
the transient solution of Theorem~\ref{thm:H0} has the same Dirichlet data. Beyond this, only the following properties are used:
the uniform bounds
\begin{equation}\label{eq:Kbound}
 0\le p_\ast,n_\ast\le K\quad\text{a.e.\ in }\Om,\ \text{for some constant }K\ge0,
\end{equation}
and the boundedness of the steady field, $\Gs\eqdef\|\grad\phi_\ast\|_{L^\infty(\Om)}<\infty$. We write
$\Lambda_\ast\eqdef\|p_\ast-n_\ast\|_{L^\infty(\Om)}=\ep\|\Delta\phi_\ast\|_{L^\infty(\Om)}\le K$, and
\[
 g_\ast\eqdef g(|\grad\phi_\ast|),\qquad
 \gamma\eqdef\|g_\ast\|_{L^\infty(\Om)}\ (\le L_g\Gs),\qquad
 \gamma_+\eqdef\|g_\ast^+\|_{L^\infty(\Om)}.
\]
The steady states of \cite{HX}, which exist for small data, satisfy the weak formulation above and \eqref{eq:Kbound}: the bound $0\le p,n\le K$ is part of the notion of solution \cite[Def.~1.4]{HX} and is obtained by Stampacchia truncation \cite[Thm.~2.6]{HX}; the boundedness of their field is discussed in Remark~\ref{rem:reg}. Hypothesis (H1) also holds for the steady states bifurcating from the quiescent state constructed in Section~\ref{sec:bif} (Theorem~\ref{thm:bif}), whose construction is independent of \cite{HX}. Under assumption (A), the three standing properties (H0)--(H2) thus reduce to the hypothesis (H1); we keep the three tags, since the proofs use the three properties separately.

\begin{lemma}[Elliptic regularity, property (H2); {\cite[Prop.~2.2]{GHL}}, {\cite[Lemma~2.3(ii)]{He26}}]\label{lem:H2}
Let \textnormal{(A1)} hold. If $u\in\HD$ and $f\in L^2(\Om)$ satisfy $\int_\Om\grad u\cdot\grad v\dx=\int_\Om fv\dx$ for all $v\in\HD$ (the weak form of $-\Delta u=f$ with $\nu\cdot\grad u=0$ on $\dN$), then $u\in H^2(\Om)$, $\nu\cdot\grad u=0$ on $\dN$ in the sense of traces, and $\|u\|_{H^2(\Om)}\le c_R\nrm{f}$.
\end{lemma}

For the Dirichlet problem ($\dN=\emptyset$) on a $C^2$ domain this is the classical global $H^2$ estimate \cite[Thm.~8.12]{GilbargTrudinger}; the mixed problem requires the angle condition in (A1), see \cite{Grisvard,Dauge}. On the slab of Section~\ref{sec:quiescent}, whose Dirichlet--Neumann junctions are right angles, Lemma~\ref{lem:slab} gives $c_R=(1+\pi^{-2}+\pi^{-4})^{1/2}$ by eigenfunction expansion. The regularity $\phi\in L^\infty(0,T;H^2(\Om))$ in Theorem~\ref{thm:H0} is this lemma applied to $\phi(t)-\phi_D\in\HD$ with datum $(p-n)(t)/\ep\in L^2(\Om)$.

\begin{remark}[On (H1)]\label{rem:reg}
Given $p_\ast,n_\ast\in L^\infty(\Om)$, the right-hand side $(p_\ast-n_\ast)/\ep$ of \eqref{eq:trans-phi} lies in every
$L^q(\Om)$. Interior regularity, $\phi_\ast\in W^{2,q}_{\mathrm{loc}}$, does not by itself bound $\grad\phi_\ast$ up to the boundary, in particular at the Dirichlet--Neumann junction, so in general we keep $\Gs<\infty$ as part of (H1). It follows from $K<\infty$ in the geometry of \cite[Fig.~1]{GHL}: $\dN$ consists of planar pieces that do not meet one another, and the electrodes are $C^{1,1}$ surfaces at constant potentials meeting $\dN$ at right angles. Near each planar piece, the even reflection of $\phi_\ast$ across its plane solves the Poisson equation with a bounded right-hand side in a domain whose boundary there is $C^{1,1}$ with constant Dirichlet data, so the $W^{2,q}$ theory of the Dirichlet problem in $C^{1,1}$ domains \cite[Thm.~2.4.2.5]{Grisvard}, \cite[Thm.~9.15]{GilbargTrudinger} gives $\phi_\ast\in W^{2,q}(\Om)$ for every $q<\infty$, hence $\grad\phi_\ast\in L^\infty(\Om)$ ($q>d$); this is the argument of \cite[Sect.~6.2]{He26} for the vacuum field $\phi_D$. Note that $\Gs$ enters $\Theta$ only through $\gamma$ and $\gamma_+$. If $\grad\phi_\ast$ is merely in $L^q$, $q<\infty$, the estimate \eqref{eq:Slin} has to be redone with H\"older and Sobolev inequalities: this uses part of the dissipation, changes the structure of $\Theta$, and loses the pointwise sink of Corollary~\ref{cor:subT}. We do not pursue this.
\end{remark}

\section{Main results}\label{sec:thm}

Let $(\phi,p,n)$ be the transient solution of Theorem~\ref{thm:H0} and set the perturbations
\begin{equation}\label{eq:pert}
 \psi\eqdef\phi-\phi_\ast,\qquad P\eqdef p-p_\ast,\qquad N\eqdef n-n_\ast .
\end{equation}
Both states share the Dirichlet data \eqref{eq:bc} on $\dD$ and the homogeneous Neumann data on $\dN$, hence
\begin{equation}\label{eq:pert-bc}
 P(\cdot,t),\,N(\cdot,t),\,\psi(\cdot,t)\in\HD\quad\text{for a.e.\ }t,\qquad
 -\ep\Delta\psi=P-N\ \text{ in }\Om .
\end{equation}
Subtracting the stationary equations from \eqref{eq:trans-p}--\eqref{eq:trans-n} and using the algebraic
identity $q\grad\phi-q_\ast\grad\phi_\ast=Q\grad\phi_\ast+q_\ast\grad\psi+Q\grad\psi$ (with $(q,Q)\in\{(p,P),(n,N)\}$) gives
\begin{subequations}\label{eq:PN}
\begin{align}
 \partial_t P-\diver\!\big(\epp\grad P+\epp(P\grad\phi_\ast+p_\ast\grad\psi+P\grad\psi)-P\bm v\big)&=\Delta F,\label{eq:PNp}\\
 \partial_t N-\diver\!\big(\epn\grad N-\epn(N\grad\phi_\ast+n_\ast\grad\psi+N\grad\psi)-N\bm v\big)&=\Delta F,\label{eq:PNn}
\end{align}
\end{subequations}
where, by \eqref{eq:g} and \eqref{eq:Lg},
\begin{equation}\label{eq:DF}
\begin{aligned}
 \Delta F&\eqdef F(n,|\grad\phi|)-F(n_\ast,|\grad\phi_\ast|)
 =\epn\,N\,g_\ast+\epn\,(N+n_\ast)\big(g(|\grad\phi|)-g_\ast\big),\\
 &\qquad\text{with}\quad \big|g(|\grad\phi|)-g_\ast\big|\le L_g|\grad\psi| .
\end{aligned}
\end{equation}
Both transport equations carry the same source (pair production); since $F$ does not depend on $p$, $\Delta F$ involves $N$ but not $P$. We measure
the perturbation by the mobility-weighted energy
\begin{equation}\label{eq:energy}
 E(t)\eqdef\half\int_\Om\!\big(\epn\,P^2+\epp\,N^2\big)\dx,\qquad
 \tfrac{\underline\epsilon}{2}\,\| (P,N)\|_{L^2}^2\le E\le \tfrac{\bar\epsilon}{2}\,\|(P,N)\|_{L^2}^2,
\end{equation}
with $\|(P,N)\|_{L^2}^2\eqdef\nrm{P}^2+\nrm{N}^2$. The weights $(\epn,\epp)$ give the diffusion and drift terms the common prefactor $\epp\epn$ (Lemma~\ref{lem:energy}). Define the dimensionless \emph{stability number}
\begin{equation}\label{eq:Theta}
 \boxed{\;
 \Theta\eqdef\frac{4}{3\,\epp\epn\,\lambda_1}\!\left[
 \underbrace{\frac{\epp\epn\,\Lambda_\ast}{2\ep}}_{\text{net charge}}
 +\underbrace{\frac{C_b\,\epp\epn\,K^2}{\ep^2\,\lambda_1}}_{\text{space charge}}
 +\underbrace{\frac{\epn^2\,\gamma}{2}+\epp\epn\,\gamma_+}_{\text{ionisation}}
 +\underbrace{\frac{C_g\,\epn\,\bar\epsilon\,L_g\,K}{\ep\,\sqrt{\lambda_1}}}_{\text{field--density}}
 \right] ,\;}
\end{equation}
where $C_b=8$ and $C_g=2$ (see \eqref{eq:b} and \eqref{eq:Sg-lin}). We also set
\begin{equation}\label{eq:Thetaplus}
 \Theta^+\eqdef\Theta+\frac{8K}{3\ep\lambda_1}.
\end{equation}
Initial data are \emph{admissible} in the sense of Section~\ref{sec:setup}: nonnegative, in $H^1(\Om)$, with $p_0-p_D,\,n_0-n_D\in\HD$.

\begin{theorem}[Conditional exponential stability]\label{thm:main}
Assume \textnormal{(H0)--(H2)}.
\begin{itemize}
\item[(a)] If $\Theta<1$, set
\[
 \omega\eqdef\frac{3\,\epp\epn\,\lambda_1}{2\,\bar\epsilon}\,(1-\Theta)>0,\qquad \rho\eqdef\rho_0\sqrt{\underline\epsilon/\bar\epsilon},\qquad
 \rho_0\eqdef\frac{\epp\,\ep}{8\,c_0c_Sc_R\big(\sqrt2\,\epp+2\,\bar\epsilon\,L_g\,c_0|\Om|^{1/6}\big)},
\]
with the constants of Section~\ref{sec:setup}. For every admissible initial datum with
$\|(p_0-p_\ast,n_0-n_\ast)\|_{L^2}<\rho$ the transient solution exists for all
$t\ge0$ and satisfies
\begin{equation}\label{eq:decay}
 \|(p-p_\ast,n-n_\ast)(t)\|_{L^2}^2
 \le \frac{\bar\epsilon}{\underline\epsilon}\,
 e^{-\omega t}\,\|(p_0-p_\ast,n_0-n_\ast)\|_{L^2}^2,\qquad t\ge0,
\end{equation}
together with
\[
 \int_0^\infty\!\big(\nrm{\grad P}^2+\nrm{\grad N}^2\big)\dt<\infty
 \quad\text{and}\quad
 \nrm{\grad(\phi-\phi_\ast)(t)}\le\frac{2\sqrt{E(0)}}{\ep\sqrt{\lambda_1\underline\epsilon}}\,e^{-\omega t/2}.
\]
In particular $(p,n,\phi)\to(p_\ast,n_\ast,\phi_\ast)$ exponentially in $L^2(\Om)\times L^2(\Om)\times H^1(\Om)$.
\item[(b)] If $\Theta^+<1$, the conclusions of (a) hold with $\Theta$ replaced by $\Theta^+$ (also in $\omega$) and $\rho_0$ replaced by
\begin{equation}\label{eq:rho0plus}
 \rho_0^+\eqdef\frac{\epp\,\ep}{16\,\bar\epsilon\,L_g\,c_0^2c_Sc_R|\Om|^{1/6}} .
\end{equation}
Thus $\rho_0^+$ is $\rho_0$ with the drift contribution $\sqrt2\,\epp$ removed: in (b) smallness is needed only for the term generated by the field dependence of the ionisation gate.
\end{itemize}
\end{theorem}

In general neither part implies the other: $\Theta^+-\Theta=8K/(3\ep\lambda_1)$, whereas $\rho_0^+>\rho_0$. When $K=0$ (as for the quiescent state of Section~\ref{sec:quiescent}), $\Theta^+=\Theta$ and (b) is strictly stronger than (a).

How $\Theta$ depends on the applied voltage $V$ (the boundary potential on the energised electrode) is not explicit, since $\Theta$ involves the whole steady state through $K$, $\Lambda_\ast$, $\gamma$ and $\gamma_+$. Steady states need not be unique: He and Xie \cite{HX} prove existence only, and near $\Vs$ the quiescent state of Section~\ref{sec:quiescent} coexists with the positive steady states of Theorem~\ref{thm:bif}. Moreover, $\gamma=\|g(|\grad\phi_\ast|)\|_{L^\infty}$ is not monotone in the field: $|g|$ decreases to $0$ between the minimiser of $g$ and $\Ec$. Along a given branch $V\mapsto(\phi_\ast,p_\ast,n_\ast)(V)$ we set
$\VT\eqdef\sup\{\bar V>0:\ \Theta(V)<1\ \text{for all }V\in[0,\bar V)\}$ (with $\VT\eqdef0$ if this set is empty). Theorem~\ref{thm:main}(a) guarantees stability for $V<\VT$.

\begin{corollary}[Sub-critical field]\label{cor:subT}
Suppose in addition that either $\alpha_1\le\eta_0$ (pure attachment), or $\alpha_1>\eta_0>0$ and the steady field is everywhere below the critical value,
$\Gs<\Ec$. Then $g_\ast\le0$ a.e., so $\gamma_+=0$, and, if $\Theta_{\rm sub}<1$, the conclusions of Theorem~\ref{thm:main}(a) hold with $\Theta$ replaced (also in $\omega$) by
\[
 \Theta_{\rm sub}\eqdef\frac{4}{3\,\epp\epn\,\lambda_1}\left[\frac{\epp\epn\,\Lambda_\ast}{2\ep}+\frac{C_b\,\epp\epn\,K^2}{\ep^2\,\lambda_1}
 +\min\Big\{\frac{\epn^2}{2},\frac{\epn^3}{4\epp}\Big\}\gamma+\frac{C_g\,\epn\,\bar\epsilon\,L_g\,K}{\ep\,\sqrt{\lambda_1}}\right]\le\Theta .
\]
Equivalently, $\Theta_{\rm sub}<1$ if and only if
\begin{equation}\label{eq:cleancond}
 \frac{\Lambda_\ast}{2\ep\,\lambda_1}+\frac{C_b K^2}{\ep^2\lambda_1^2}
 +\min\Big\{\frac{\epn}{2\epp},\frac{\epn^2}{4\epp^2}\Big\}\frac{\gamma}{\lambda_1}+\frac{C_g\bar\epsilon\,L_g\,K}{\epp\,\ep\,\lambda_1^{3/2}}<\frac34,
\end{equation}
and then the steady state is locally exponentially stable in the sense of Theorem~\ref{thm:main}(a).
\end{corollary}

\begin{remark}[No general rate gain]\label{rem:rate}
If in addition $m\eqdef\operatorname*{ess\,inf}_\Om|\grad\phi_\ast|>0$, then $g_\ast\le-g_0<0$ with $g_0\eqdef\min_{[m,\Gs]}(-g)$, and keeping the sink $\epp\epn g_0\nrm{N}^2$, instead of discarding it (proof of Theorem~\ref{thm:main}) or spending it in Young's inequality (proof of Corollary~\ref{cor:subT}), gives $\frac{\mathrm d}{\mathrm dt}E\le-a\nrm{P}^2-(a+b)\nrm{N}^2$, with $a\eqdef\frac34\epp\epn\lambda_1-\mathcal Z_0'$ ($\mathcal Z_0'$ being $\mathcal Z_0$ of \eqref{eq:diffineq} with $\gamma_+$ deleted) and $b\eqdef\epp\epn g_0$. The resulting rate $\min\{2a/\epn,\,2(a+b)/\epp\}$ exceeds $\omega=2a/\bar\epsilon$ only if $\epp>\epn$. The sink acts on $N$ alone, and on the slab of Section~\ref{sec:quiescent} with $p_\ast=n_\ast=0$ the set $\{N\equiv0\}$ is invariant, so no gain proportional to $g_0$ holds in general. Moreover, $m=0$ if $\grad\phi_\ast$ vanishes somewhere, e.g.\ at a Dirichlet--Neumann junction of angle $<\pi/2$ with constant electrode potential.
\end{remark}

Condition \eqref{eq:cleancond} requires the steady densities to be small compared with $\ep\lambda_1$: the term $C_bK^2/(\ep^2\lambda_1^2)$ alone must be below $\frac34$. Since $p_\ast=p_D$ and $n_\ast=n_D$ on $\dD$, we have $K\ge\max\{\|p_D\|_{L^\infty(\dD)},\|n_D\|_{L^\infty(\dD)}\}$. So \eqref{eq:cleancond} is not implied by smallness of the applied field and of the gas velocity alone (under which the steady states of \cite{HX} are constructed); it also requires small injected densities.

How conservative $\VT$ is can be judged at the quiescent state of Section~\ref{sec:quiescent}, where $\VT$ and $\Vs$ are explicit (Table~\ref{tab:quiescent}). In the one-dimensional computations of Section~\ref{sec:numerics} in the He--Xie regime, $\Theta\ge\frac{2}{\pi^2}g(V)>1$ for $V>3.9324$ whatever $K$ is (since $\Gs\ge V$ and $g$ increases beyond $\Ec$), whereas every computed steady state is linearly stable; $\VT$ is a guarantee, not an instability threshold.

\subsection{The linearised operator and the sharp threshold}\label{sec:Lstar}
The criterion $\Theta<1$ is obtained by bounding the indefinite drift and source couplings, not by diagonalising them; the sharp threshold is spectral. Linearising \eqref{eq:trans} about $(\phi_\ast,p_\ast,n_\ast)$, with $\psi$ slaved to $(P,N)$ via
$-\ep\Delta\psi=P-N$, yields a closed evolution $\partial_t(P,N)=\mathcal L_\ast(P,N)$ for the generator
\begin{equation}\label{eq:Lstar}
 \mathcal L_\ast\!\begin{pmatrix}P\\N\end{pmatrix}
 =\begin{pmatrix}
 \diver(\epp\grad P+\epp P\grad\phi_\ast-P\bm v)+\epp\diver(p_\ast\grad\psi)+\epn g_\ast N+\cdots\\[2pt]
 \diver(\epn\grad N-\epn N\grad\phi_\ast-N\bm v)-\epn\diver(n_\ast\grad\psi)+\epn g_\ast N+\cdots
 \end{pmatrix},
\end{equation}
the dots denoting the field-derivative terms $\epn n_\ast g'(|\grad\phi_\ast|)\,\widehat{e}_\ast\!\cdot\!\grad\psi$
with $\widehat e_\ast=\grad\phi_\ast/|\grad\phi_\ast|$. When $\eta_0>0$ this requires $n_\ast=0$ a.e.\ on $\{\grad\phi_\ast=0\}$ (for instance $|\{\grad\phi_\ast=0\}|=0$): the map $\xi\mapsto g(|\xi|)$ is not differentiable at $\xi=0$ ($g(s)\sim-\eta_0 s$) and enters the linear part only through the factor $n_\ast$. The drift, the Poisson coupling and the ionisation
gate make $\mathcal L_\ast$ non-self-adjoint, so its spectrum may be complex. The energy argument of Section~\ref{sec:proof}
shows that $\Theta<1$ forces the numerical range of $\mathcal L_\ast$, in the inner product $\langle\cdot,\cdot\rangle_W$ for which $E=\half\langle(P,N),(P,N)\rangle_W$, into $\{\Re z\le-\omega/2\}$. Since $\mathcal L_\ast$ comes from a closed sectorial form on $\HD^2$ \cite{Kato}, it generates an analytic semigroup, and the numerical-range bound gives $\|e^{t\mathcal L_\ast}\|\le e^{-\omega t/2}$ in the weighted norm. The \emph{sharp} stability boundary is the locus where the spectral abscissa
$s(\mathcal L_\ast)\eqdef\sup\{\Re z:z\in\sigma(\mathcal L_\ast)\}$ crosses $0$. Along a branch of steady states we write $\Vs$ for the first voltage at which $s(\mathcal L_\ast)=0$. Since $\Theta<1$ implies $s(\mathcal L_\ast)\le-\omega/2<0$, we have $\VT\le\Vs$. At the quiescent state $s(\mathcal L_\ast)$ is computed in closed form (Section~\ref{sec:quiescent}), and in one dimension we compute it numerically (Section~\ref{sec:linstab}).

\section{Proof of Theorem~\ref{thm:main}}\label{sec:proof}

\subsection{Energy identity}

The following lemma justifies integrating by parts against $P^2$ or $N^2$, which need not lie in $\HD$.

\begin{lemma}[Integration by parts against squares]\label{lem:ibp}
Let $\chi\in H^1(\Om)$ with $\grad\chi\in L^3(\Om)^d$ and $f\in L^2(\Om)$ satisfy $\int_\Om\grad\chi\cdot\grad v\dx=\int_\Om fv\dx$ for all $v\in\HD$. Then $2\int_\Om w\,\grad\chi\cdot\grad w\dx=\int_\Om fw^2\dx$ for every $w\in\HD$.
\end{lemma}

\begin{proof}
For $k>0$ let $T_kw\eqdef\max\{-k,\min\{w,k\}\}$. Then $(T_kw)^2\in\HD$ and $\grad(T_kw)^2=2\,T_kw\,\mathbf 1_{\{|w|<k\}}\grad w$, so testing with $v=(T_kw)^2$ gives
\[
 2\int_\Om T_kw\,\mathbf 1_{\{|w|<k\}}\grad\chi\cdot\grad w\dx=\int_\Om f(T_kw)^2\dx .
\]
Since $w\in L^6(\Om)$ ($d\le3$), the integrands are dominated by $|w||\grad\chi||\grad w|\in L^1$ and $|f|w^2\in L^1$, and dominated convergence as $k\to\infty$ gives the claim.
\end{proof}

We apply Lemma~\ref{lem:ibp} with $\chi=\phi_\ast$, $f=(p_\ast-n_\ast)/\ep$ (weak form of \eqref{eq:trans-phi} tested with $v\in\HD$; $\grad\phi_\ast\in L^\infty$), and with $\chi=\psi$, $f=(P-N)/\ep$ ($\grad\psi\in L^6$ by (H2)). The convective term is treated in the same way, using $\int_\Om\bm v\cdot\grad(T_kw)^2\dx=0$ and $\bm v\in H^2(\Om)\subset L^\infty(\Om)$.

\begin{lemma}\label{lem:energy}
For a.e.\ $t$ in the existence interval, the perturbation \eqref{eq:PN} satisfies
\begin{equation}\label{eq:eident}
 \frac{\mathrm{d}}{\mathrm{d}t}E(t)+\epp\epn\!\int_\Om\!\big(|\grad P|^2+|\grad N|^2\big)\dx
 =\T_{\mathrm{drift}}+\T_{\mathrm{src}},
\end{equation}
where, writing $\langle\cdot,\cdot\rangle$ for the $\Om$-integral,
\begin{align*}
 \T_{\mathrm{drift}}&=-\epp\epn\big\langle P\grad\phi_\ast+p_\ast\grad\psi+P\grad\psi,\grad P\big\rangle
 +\epp\epn\big\langle N\grad\phi_\ast+n_\ast\grad\psi+N\grad\psi,\grad N\big\rangle,\\
 \T_{\mathrm{src}}&=\big\langle \Delta F,\ \epn P+\epp N\big\rangle .
\end{align*}
\end{lemma}

\begin{proof}
Use the admissible test functions $\epn P\,\mathbf{1}_{(0,t)}$ in the weak form of \eqref{eq:PNp} and
$\epp N\,\mathbf{1}_{(0,t)}$ in that of \eqref{eq:PNn}, as in \cite{GHL}. All pairings are finite and integrable in time: by (H2), $\grad\psi\in L^6(\Om)$, so $P\grad\psi,N\grad\psi\in L^3(\Om)$ and $|\langle P\grad\psi,\grad P\rangle|\le c_0\nrm[6]{\grad\psi}\nrm{\grad P}^2\in L^1(0,T)$, and likewise for $\Delta F$ by \eqref{eq:DF}. The time-derivative
pairings are justified by $P,N\in L^2(\HD)\cap H^1(\HD')$ from (H0) (by the Lions--Magenes lemma \cite{LionsMagenes}) and produce
$\tfrac{\epn}{2}\tfrac{\mathrm d}{\mathrm dt}\nrm{P}^2$ and $\tfrac{\epp}{2}\tfrac{\mathrm d}{\mathrm dt}\nrm{N}^2$; in particular $E$ is absolutely continuous on $[0,T]$ for $T<T_{\max}$.
No boundary terms arise, since the Neumann conditions on $\dN$ are natural and the test functions vanish on $\dD$.
The convective contribution vanishes by Lemma~\ref{lem:ibp} and \eqref{eq:vel}:
\[
 \epn\!\int_\Om\! P\,\bm v\!\cdot\!\grad P\dx+\epp\!\int_\Om\! N\,\bm v\!\cdot\!\grad N\dx
 =\tfrac{\epn}{2}\!\int_\Om\!\bm v\!\cdot\!\grad(P^2)\dx+\tfrac{\epp}{2}\!\int_\Om\!\bm v\!\cdot\!\grad(N^2)\dx=0 .
\]
With the diffusion terms $\epp\epn\big(\nrm{\grad P}^2+\nrm{\grad N}^2\big)$, summing yields \eqref{eq:eident}.
\end{proof}

We abbreviate $\mathcal D\eqdef\nrm{\grad P}^2+\nrm{\grad N}^2$ and
$\mathcal E\eqdef\nrm{P}^2+\nrm{N}^2$, and use the elliptic bounds obtained by testing $-\ep\Delta\psi=P-N$ (see \eqref{eq:pert-bc}) with $\psi\in\HD$ and using \eqref{eq:poincare} and (H2):
\begin{equation}\label{eq:psi-bounds}
\begin{gathered}
 \nrm{\grad\psi}\le\frac{1}{\ep\sqrt{\lambda_1}}\,\nrm{P-N}\le\frac{\sqrt2}{\ep\sqrt{\lambda_1}}\,\mathcal E^{1/2},\\
 \nrm[6]{\grad\psi}\le c_S\,\|\psi\|_{H^2(\Om)}\le\frac{c_S c_{R}}{\ep}\,\nrm{P-N}.
\end{gathered}
\end{equation}

\subsection{Estimate of \texorpdfstring{$\T_{\mathrm{drift}}$}{the drift term}}

\paragraph{(a) The background-field pieces.} By Lemma~\ref{lem:ibp} with $\chi=\phi_\ast$,
\begin{multline*}
 -\epp\epn\langle P\grad\phi_\ast,\grad P\rangle+\epp\epn\langle N\grad\phi_\ast,\grad N\rangle\\
 =\frac{\epp\epn}{2}\!\int_\Om\!\Delta\phi_\ast\,(P^2-N^2)\dx
 =-\frac{\epp\epn}{2\ep}\!\int_\Om\!(p_\ast-n_\ast)(P^2-N^2)\dx,
\end{multline*}
whence, since $\Lambda_\ast=\|p_\ast-n_\ast\|_{L^\infty}$,
\begin{equation}\label{eq:a}
 \Big|\,\text{(a)}\,\Big|\le \frac{\epp\epn\,\Lambda_\ast}{2\ep}\,\mathcal E .
\end{equation}

\paragraph{(b) The background-density pieces.} By Cauchy--Schwarz, Young's inequality and \eqref{eq:psi-bounds},
\begin{align}
 \Big|-\epp\epn\langle p_\ast\grad\psi,\grad P\rangle+\epp\epn\langle n_\ast\grad\psi,\grad N\rangle\Big|
 &\le \epp\epn K\,\nrm{\grad\psi}\,\big(\nrm{\grad P}+\nrm{\grad N}\big)\notag\\
 &\le \frac{\epp\epn}{8}\,\mathcal D+\frac{C_b\,\epp\epn K^2}{\ep^2\lambda_1}\,\mathcal E,
 \label{eq:b}
\end{align}
with $C_b=8$: the middle term is at most $\frac{2\epp\epn K}{\ep\sqrt{\lambda_1}}\mathcal E^{1/2}\mathcal D^{1/2}$, and $xy\le\frac{y^2}{8}+2x^2$.

\begin{remark}[Dielectric relaxation]\label{rem:relax}
The bound \eqref{eq:b} discards structure: testing the weak equation for $\psi$ with $p_\ast T_kP,\,n_\ast T_kN\in\HD$ and letting $k\to\infty$ as in Lemma~\ref{lem:ibp} (recall $p_\ast,n_\ast\in H^1\cap L^\infty$ by (H1)) gives
\[
 \text{(b)}=-\frac{\epp\epn}{2\ep}\!\int_\Om\!(p_\ast+n_\ast)(P-N)^2\dx-\frac{\epp\epn}{2\ep}\!\int_\Om\!(p_\ast-n_\ast)(P^2-N^2)\dx
 +\epp\epn\big\langle\grad\psi,\ P\grad p_\ast-N\grad n_\ast\big\rangle .
\]
The first term is a dielectric-relaxation \emph{sink}. For $p_\ast=n_\ast\equiv c$ the whole of (b) equals $-\frac{\epp\epn c}{\ep}\nrm{P-N}^2\le0$. We do not use this sink, which would require bounds on $\grad p_\ast,\grad n_\ast$; hence the space-charge term in $\Theta$ is conservative, increasingly so as $\ep\to0$.
\end{remark}

\paragraph{(c) The quadratic pieces.} By H\"older $(L^3\!\cdot\!L^6\!\cdot\!L^2)$, the Sobolev bound
$\nrm[3]{w}\le c_0\nrm{\grad w}$, and \eqref{eq:psi-bounds},
\begin{align}
 &\Big|-\epp\epn\langle P\grad\psi,\grad P\rangle+\epp\epn\langle N\grad\psi,\grad N\rangle\Big|\notag\\
 &\qquad\le \epp\epn\,\nrm[6]{\grad\psi}\big(\nrm[3]{P}\nrm{\grad P}+\nrm[3]{N}\nrm{\grad N}\big)\notag\\
 &\qquad\le \frac{\epp\epn\,c_0c_Sc_R}{\ep}\,\nrm{P-N}\,\mathcal D
 \le C_{c}\,\mathcal E^{1/2}\,\mathcal D,
 \label{eq:c}
\end{align}
with $C_c\eqdef\sqrt2\,\epp\epn c_0c_Sc_R/\ep$.

\begin{remark}[The drift self-interaction]\label{rem:cubic}
By Lemma~\ref{lem:ibp} with $\chi=\psi$ and \eqref{eq:pert-bc},
\begin{equation}\label{eq:cubic-onesided}
\begin{aligned}
 -\epp\epn\langle P\grad\psi,\grad P\rangle+\epp\epn\langle N\grad\psi,\grad N\rangle
 &=-\frac{\epp\epn}{2\ep}\!\int_\Om\!(P-N)^2(P+N)\dx\\
 &\le\frac{\epp\epn K}{\ep}\nrm{P-N}^2\le\frac{2\epp\epn K}{\ep}\,\mathcal E,
\end{aligned}
\end{equation}
because $p,n\ge0$ by (H0) gives $P+N\ge-(p_\ast+n_\ast)\ge-2K$. Physically, the Coulomb self-interaction is repulsive for both species; hence no smallness is needed.
\end{remark}

\subsection{Estimate of \texorpdfstring{$\T_{\mathrm{src}}$}{the source term}}

By \eqref{eq:DF}, $\T_{\mathrm{src}}=S_{\mathrm{lin}}+S_{\mathrm{grad}}$ with
\[
 S_{\mathrm{lin}}=\epn\langle N g_\ast,\ \epn P+\epp N\rangle,\qquad
 S_{\mathrm{grad}}=\epn\big\langle (N+n_\ast)\big(g(|\grad\phi|)-g_\ast\big),\ \epn P+\epp N\big\rangle .
\]

\paragraph{Linear-in-source part.} Expanding $S_{\mathrm{lin}}=\epn^2\!\int g_\ast NP+\epp\epn\!\int g_\ast N^2$
and using $\|g_\ast\|_{L^\infty}=\gamma$, $\|g_\ast^+\|_{L^\infty}=\gamma_+$,
\begin{equation}\label{eq:Slin}
 S_{\mathrm{lin}}\le \frac{\epn^2\gamma}{2}\,\mathcal E\ +\ \epp\epn\,\gamma_+\,\nrm{N}^2 .
\end{equation}

\paragraph{Gradient-in-source part.} Using $|g(|\grad\phi|)-g_\ast|\le L_g|\grad\psi|$ and splitting
$N+n_\ast$, the $n_\ast$-part (linear in the perturbation, since $\grad\psi$ is) obeys, by
Cauchy--Schwarz and \eqref{eq:psi-bounds},
\begin{align}
 \epn L_g\!\int_\Om\! n_\ast|\grad\psi|\,|\epn P+\epp N|\dx
 &\le \epn L_g K\,\nrm{\grad\psi}\,\bar\epsilon\,\big(\nrm{P}+\nrm{N}\big)\notag\\
 &\le \frac{C_g\,\epn\bar\epsilon L_g K}{\ep\sqrt{\lambda_1}}\,\mathcal E,
 \qquad C_g=2.
 \label{eq:Sg-lin}
\end{align}
The $N$-part (quadratic in the perturbation) obeys, by H\"older
$(L^3\!\cdot\!L^3\!\cdot\!L^3)$, the Sobolev bounds $\nrm[3]{N}\le c_0\mathcal D^{1/2}$ and $\nrm[3]{\epn P+\epp N}\le \sqrt2\,c_0\bar\epsilon\,\mathcal D^{1/2}$,
and $\nrm[3]{\grad\psi}\le |\Om|^{1/6}\nrm[6]{\grad\psi}\le|\Om|^{1/6}c_S c_{R}\ep^{-1}\nrm{P-N}$,
\begin{align}
 \epn L_g\!\int_\Om\!|N|\,|\grad\psi|\,|\epn P+\epp N|\dx
 &\le \epn L_g\,\nrm[3]{N}\,\nrm[3]{\grad\psi}\,\nrm[3]{\epn P+\epp N}\notag\\
 &\le C_c'\,\mathcal E^{1/2}\,\mathcal D,
 \qquad C_c'\eqdef\frac{2\,\epn\bar\epsilon L_g\,c_0^2c_Sc_R|\Om|^{1/6}}{\ep}.
 \label{eq:Sg-quad}
\end{align}

\subsection{Differential inequality}\label{sec:diffineq}

Collect \eqref{eq:a}--\eqref{eq:Sg-quad} in \eqref{eq:eident}. The cubic terms \eqref{eq:c} and
\eqref{eq:Sg-quad} are bounded by $(C_c+C_c')\,\mathcal E^{1/2}\mathcal D$. Impose the smallness condition
\begin{equation}\label{eq:rho0}
 \mathcal E(t)^{1/2}=\big(\nrm{P(t)}^2+\nrm{N(t)}^2\big)^{1/2}\le\rho_0=\frac{\epp\epn}{8(C_c+C_c')},
\end{equation}
with $\rho_0$ as in Theorem~\ref{thm:main}(a), so that these terms are absorbed by $\tfrac{\epp\epn}{8}\mathcal D$. Together with the $\tfrac{\epp\epn}{8}\mathcal D$
from \eqref{eq:b}, a total of $\tfrac{\epp\epn}{4}\mathcal D$ is moved to the left of \eqref{eq:eident},
leaving
\begin{equation}\label{eq:diffineq}
 \frac{\mathrm d}{\mathrm dt}E+\frac{3\,\epp\epn}{4}\,\mathcal D\ \le\ \mathcal Z_0\,\mathcal E,
\end{equation}
where the zeroth-order coefficient gathers \eqref{eq:a}, \eqref{eq:b}, \eqref{eq:Slin} and \eqref{eq:Sg-lin}:
\[
 \mathcal Z_0\eqdef\frac{\epp\epn\Lambda_\ast}{2\ep}+\frac{C_b\epp\epn K^2}{\ep^2\lambda_1}
 +\frac{\epn^2\gamma}{2}+\epp\epn\gamma_+ +\frac{C_g\,\epn\bar\epsilon L_g K}{\ep\sqrt{\lambda_1}} .
\]
By Poincar\'e \eqref{eq:poincare}, $\tfrac{3}{4}\epp\epn\mathcal D\ge\tfrac34\epp\epn\lambda_1\mathcal E$, hence
\[
 \frac{\mathrm d}{\mathrm dt}E\ \le\ -\Big(\tfrac34\epp\epn\lambda_1-\mathcal Z_0\Big)\mathcal E
 \ \le\ -\frac{2}{\bar\epsilon}\Big(\tfrac34\epp\epn\lambda_1-\mathcal Z_0\Big)E,
\]
using $E\le\tfrac{\bar\epsilon}{2}\mathcal E$ from \eqref{eq:energy}. Recognising
$\Theta=\tfrac{4\mathcal Z_0}{3\epp\epn\lambda_1}$ from \eqref{eq:Theta}, the hypothesis $\Theta<1$ gives
\begin{equation}\label{eq:Gronwall}
 \frac{\mathrm d}{\mathrm dt}E\le-\omega\,E,\qquad
 \omega=\frac{3\epp\epn\lambda_1}{2\bar\epsilon}\,(1-\Theta)>0,
\end{equation}
for a.e.\ $t$ in any interval on which \eqref{eq:rho0} holds; as $E$ is absolutely continuous, Gronwall's lemma applies.

\subsection{Continuation and conclusion}\label{sec:cont}

Let $\rho=\rho_0\sqrt{\underline\epsilon/\bar\epsilon}$ as in Theorem~\ref{thm:main}(a), and suppose
$\mathcal E(0)<\rho^2$. Then $E(0)\le\tfrac{\bar\epsilon}{2}\mathcal E(0)<\tfrac{\underline\epsilon}{2}\rho_0^2$, so $\mathcal E(0)\le 2E(0)/\underline\epsilon<\rho_0^2$. Let
\[
 T^\ast\eqdef\sup\big\{\,t_1\in[0,T_{\max}):\ \mathcal E(t)<\rho_0^2\ \text{for all }t\in[0,t_1]\,\big\} .
\]
Since $P,N\in C([0,T];L^2(\Om))$ for $T<T_{\max}$, by (H0) and the Lions--Magenes lemma, $t\mapsto\mathcal E(t)$ is continuous and $T^\ast>0$. On $[0,T^\ast)$ the bound \eqref{eq:rho0} holds, so \eqref{eq:Gronwall} integrates to $E(t)\le E(0)e^{-\omega t}$, hence
\[
 \mathcal E(t)\le\frac{2E(t)}{\underline\epsilon}\le\frac{2E(0)}{\underline\epsilon}<\rho_0^2,
 \qquad t\in[0,T^\ast).
\]
If $T^\ast<T_{\max}$, continuity gives $\mathcal E(T^\ast)\le 2E(0)/\underline\epsilon<\rho_0^2$, hence $\mathcal E<\rho_0^2$ on a neighbourhood of $T^\ast$, contradicting the definition of $T^\ast$. Thus $T^\ast=T_{\max}$. On $[0,T_{\max})$ we have $\nrm{p}+\nrm{n}\le\nrm{p_\ast}+\nrm{n_\ast}+\sqrt2\,\rho_0$, so the continuation criterion in (H0) gives $T_{\max}=\infty$. Hence the solution is global and, for all $t\ge0$,
\[
 \mathcal E(t)\le\frac{2E(t)}{\underline\epsilon}\le\frac{2E(0)}{\underline\epsilon}\,e^{-\omega t}
 \le\frac{\bar\epsilon}{\underline\epsilon}\,\mathcal E(0)\,e^{-\omega t},
\]
which is \eqref{eq:decay}. Integrating \eqref{eq:diffineq} over $(0,\infty)$ and using $E\ge0$ gives
$\tfrac{3\epp\epn}{4}\int_0^\infty\mathcal D\dt\le E(0)+\mathcal Z_0\int_0^\infty\mathcal E\dt<\infty$. Finally,
by \eqref{eq:psi-bounds},
\[
 \nrm{\grad\psi(t)}\le\frac{\sqrt2}{\ep\sqrt{\lambda_1}}\,\mathcal E(t)^{1/2}
 \le\frac{\sqrt2}{\ep\sqrt{\lambda_1}}\Big(\frac{2E(0)}{\underline\epsilon}\Big)^{1/2}e^{-\omega t/2},
\]
which proves Theorem~\ref{thm:main}(a).

\emph{Part (b).} Replace \eqref{eq:c} by the one-sided bound \eqref{eq:cubic-onesided}. The only remaining cubic term is \eqref{eq:Sg-quad}, which is absorbed by $\frac{\epp\epn}{8}\mathcal D$ as long as $\mathcal E^{1/2}\le\rho_0^+=\frac{\epp\epn}{8C_c'}$, and the zeroth-order coefficient becomes $\mathcal Z_0+2\epp\epn K/\ep=\frac34\epp\epn\lambda_1\Theta^+$. The rest of the argument is unchanged. This proves Theorem~\ref{thm:main}(b).

\begin{proof}[Proof of Corollary~\ref{cor:subT}]
If $\alpha_1\le\eta_0$, then $g<0$ on $(0,\infty)$; otherwise $|\grad\phi_\ast|\le\Gs<\Ec$ a.e.\ and $g\le0$ on $[0,\Ec]$ by \eqref{eq:g} and \eqref{eq:Ec}. In both cases $g_\ast\le0$ a.e.\ and $\gamma_+=0$. Dropping the nonpositive term $\epp\epn\!\int g_\ast N^2$ of $S_{\mathrm{lin}}$ gives $S_{\mathrm{lin}}\le\frac{\epn^2\gamma}{2}\mathcal E$. Alternatively, Young's inequality with weight $\epp/\epn$ gives
$\epn^2\!\int|g_\ast||N||P|\le\epp\epn\!\int|g_\ast|N^2+\frac{\epn^3}{4\epp}\!\int|g_\ast|P^2$. Since $g_\ast=-|g_\ast|$, the first term cancels against $\epp\epn\!\int g_\ast N^2$, so $S_{\mathrm{lin}}\le\frac{\epn^3\gamma}{4\epp}\nrm{P}^2\le\frac{\epn^3\gamma}{4\epp}\mathcal E$. Repeating the argument of Sections~\ref{sec:diffineq}--\ref{sec:cont} with the better of the two bounds gives Theorem~\ref{thm:main}(a) with $\Theta_{\rm sub}$. Finally, \eqref{eq:cleancond} is the condition $\mathcal Z_0^{\rm sub}<\frac34\epp\epn\lambda_1$ divided by $\epp\epn\lambda_1$, where $\mathcal Z_0^{\rm sub}\eqdef\frac34\epp\epn\lambda_1\Theta_{\rm sub}$.
\end{proof}

\section{An explicitly solvable example: the quiescent state}\label{sec:quiescent}

In one geometry $\Theta$, $\lambda_1$, $c_R$ and every quantity of Section~\ref{sec:Lstar} are explicit (only the Sobolev constants $c_0$, $c_S$ in $\rho_0$ are not). Let $d\in\{2,3\}$,
$L>0$ and
\[
 \Om=(0,1)\times(0,L)^{d-1},\qquad \dD=\{x\in\partial\Om:\ x_1\in\{0,1\}\},\qquad \dN=\partial\Om\setminus\overline{\dD},
\]
with electrodes $x_1=0$ (anode) and $x_1=1$ (cathode) and insulating side walls. Take $\bm v=0$, $p_D=n_D=0$, $\phi_D=V\ge0$ on $\{x_1=0\}$ and $\phi_D=0$ on $\{x_1=1\}$ ($V<0$ reduces to this case by the reflection $x_1\mapsto1-x_1$ and a constant shift of $\phi$). Then
\begin{equation}\label{eq:quiescent}
 \phi_\ast=V(1-x_1),\qquad p_\ast=n_\ast=0
\end{equation}
is a classical steady state (all fluxes and the source vanish), the \emph{quiescent state}; it is the case $\delta=0$ of Section~\ref{sec:numerics} read on the slab. Throughout this section
\[
 h(V)\eqdef g(V)-\tfrac{V^2}{4},\qquad
 \mu_{k,m}\eqdef\pi^2k^2+\frac{\pi^2|m|^2}{L^2},\qquad
 e_{k,m}(x)\eqdef\sin(\pi k x_1)\prod_{j=2}^{d}\cos\Big(\frac{\pi m_jx_j}{L}\Big),
\]
for $k\in\mathbb N=\{1,2,\dots\}$ and $m=(m_2,\dots,m_d)\in\mathbb N_0^{d-1}$.

\subsection{The hypotheses, \texorpdfstring{$\lambda_1$}{lambda1} and \texorpdfstring{$\Theta$}{Theta}}

\begin{lemma}[Mixed Laplacian on the slab]\label{lem:slab}
The functions $e_{k,m}$ form a complete orthogonal system in $L^2(\Om)$, and $e_{k,m}\in\HD$ satisfies $-\Delta e_{k,m}=\mu_{k,m}e_{k,m}$ with $\nu\cdot\grad e_{k,m}=0$ on $\dN$. Let $u\in\HD$ be the weak solution of $-\Delta u=f\in L^2(\Om)$, $\nu\cdot\grad u=0$ on $\dN$, as in (H2). Then $u\in H^2(\Om)$ and
\begin{equation}\label{eq:slabH2}
 \sum_{i,j=1}^d\nrm{\partial_i\partial_ju}^2=\nrm{f}^2,\qquad \nrm{\grad u}^2\le\frac{\nrm{f}^2}{\pi^2},\qquad \nrm{u}^2\le\frac{\nrm{f}^2}{\pi^4}.
\end{equation}
In particular (H2) holds with $c_R=(1+\pi^{-2}+\pi^{-4})^{1/2}\approx1.0543$, and \eqref{eq:poincare} with the sharp constant $\lambda_1=\mu_{1,0}=\pi^2$. Moreover, if $u\in\HD$ is orthogonal in $L^2(\Om)$ to $e_{1,0}=\sin(\pi x_1)$, then $\nrm{\grad u}^2\ge\mu_2\nrm{u}^2$ with $\mu_2\eqdef\pi^2\min\{4,\,1+L^{-2}\}$.
\end{lemma}

\begin{proof}
Completeness and orthogonality follow from those of $\{\sin(\pi kt)\}_{k\ge1}$ in $L^2(0,1)$ and $\{\cos(\pi mt/L)\}_{m\ge0}$ in $L^2(0,L)$; the eigenfunction properties are immediate. For $u\in\HD$ let $\hat u_{k,m}\eqdef\int_\Om ue_{k,m}\dx/\|e_{k,m}\|^2$. Integrating by parts against $e_{k,m}$, with no boundary term since $u=0$ on $\dD$ and $\partial_\nu e_{k,m}=0$ on $\dN$, gives $\int_\Om\grad u\cdot\grad e_{k,m}\dx=\mu_{k,m}\hat u_{k,m}\|e_{k,m}\|^2$. As $\{\grad e_{k,m}\}$ is orthogonal in $L^2(\Om)^d$ with $\|\grad e_{k,m}\|^2=\mu_{k,m}\|e_{k,m}\|^2$, Bessel's inequality makes the partial sums of $\sum\hat u_{k,m}e_{k,m}$ Cauchy in $H^1(\Om)$; their limit is $u$, so
\[
 \nrm{\grad u}^2=\sum\mu_{k,m}|\hat u_{k,m}|^2\|e_{k,m}\|^2\qquad\text{for every }u\in\HD .
\]
With $\mu_{k,m}\ge\pi^2=\mu_{1,0}$, and $\mu_{k,m}\ge\mu_2$ for $(k,m)\ne(1,0)$, this gives \eqref{eq:poincare} with $\lambda_1=\pi^2$ and the bound for $u\perp e_{1,0}$.

For the weak solution, $v=e_{k,m}$ gives $\mu_{k,m}\hat u_{k,m}=\hat f_{k,m}$, whence the last two bounds in \eqref{eq:slabH2} by Parseval's identity. With $\xi=(\pi k,\pi m_2/L,\dots,\pi m_d/L)$, $\partial_i\partial_je_{k,m}$ is $\pm\xi_i\xi_je_{k,m}$ with $\sin$ and $\cos$ exchanged in the factors $i$ and $j$ (a factor of frequency $0$ comes with $\xi_i\xi_j=0$). As $\sin(\pi k\,\cdot)$ and $\cos(\pi k\,\cdot)$ have equal norms in $L^2(0,1)$ for $k\ge1$, and likewise on $(0,L)$, the family $\{\partial_i\partial_je_{k,m}\}_{k,m}$ is orthogonal with $\|\partial_i\partial_je_{k,m}\|=|\xi_i\xi_j|\,\|e_{k,m}\|$, and $\sum_{i,j}\xi_i^2\xi_j^2=\mu_{k,m}^2$. So the partial sums converge in $H^2(\Om)$, and $\sum_{i,j}\nrm{\partial_i\partial_ju}^2=\sum\mu_{k,m}^2|\hat u_{k,m}|^2\|e_{k,m}\|^2=\nrm{f}^2$.
\end{proof}

\begin{proposition}[Hypotheses and $\Theta$ at the quiescent state]\label{prop:q-theta}
Let $\alpha_1>\eta_0>0$. The quiescent state \eqref{eq:quiescent} satisfies (H1) with
\[
 K=\Lambda_\ast=0,\qquad \Gs=V,\qquad g_\ast\equiv g(V),\qquad \gamma=|g(V)|,\qquad \gamma_+=g(V)^+,
\]
and (H2) and \eqref{eq:poincare} hold, the latter with $\lambda_1=\pi^2$ (Lemma~\ref{lem:slab}). Consequently
\begin{equation}\label{eq:Theta-q}
 \Theta(V)=
 \begin{cases}
 \dfrac{2\epn}{3\epp\pi^2}\,|g(V)|, & 0\le V\le\Ec,\\[8pt]
 \dfrac{2(\epn+2\epp)}{3\epp\pi^2}\,g(V), & V\ge\Ec,
 \end{cases}
\end{equation}
and $\Theta$ does not depend on $\ep$ or on $L_g$. If $2\epn\eta_0\Ec<3\epp\pi^2$, then $\Theta<1$ on $[0,\Ec]$, and $\VT$ is the unique solution $V>\Ec$ of
\begin{equation}\label{eq:VT-q}
 g(V)=\frac{3\pi^2\epp}{2(\epn+2\epp)};\qquad\text{for }\epp=\epn:\quad g(\VT)=\frac{\pi^2}{2}.
\end{equation}
For $0<V<\Ec$, Corollary~\ref{cor:subT} applies with $\Theta_{\rm sub}=\frac{4}{3\pi^2}\min\{\frac{\epn}{2\epp},\frac{\epn^2}{4\epp^2}\}\,|g(V)|$.
\end{proposition}

\begin{proof}
The values in (H1) follow from \eqref{eq:quiescent} and $|\grad\phi_\ast|\equiv V$. In \eqref{eq:Theta} the net-charge, space-charge and field--density terms carry a factor $\Lambda_\ast$ or $K$ and vanish, leaving $\Theta=\frac{4}{3\epp\epn\pi^2}\big(\frac{\epn^2}{2}|g(V)|+\epp\epn g(V)^+\big)$, which is \eqref{eq:Theta-q} by \eqref{eq:Ec}. For $0<s<\Ec$ we have $-\eta_0s\le g(s)\le0$, so $\Theta\le\frac{2\epn\eta_0\Ec}{3\epp\pi^2}<1$ on $[0,\Ec]$, with $\Theta(\Ec)=0$. For $s>\Ec$, $g'(s)\ge\alpha_1e^{-\alpha_2/s}-\eta_0>0$, and $g(s)\to\infty$ as $s\to\infty$. Hence $\Theta$ increases strictly and continuously from $0$ to $\infty$ on $[\Ec,\infty)$, which gives \eqref{eq:VT-q}. The formula for $\Theta_{\rm sub}$ is the definition in Corollary~\ref{cor:subT} with $K=\Lambda_\ast=0$.
\end{proof}

\subsection{The spectrum of the linearised operator}

At the quiescent state the Poisson-coupling terms in \eqref{eq:Lstar} carry a factor $p_\ast$ or $n_\ast$ and vanish, and the linearisation of \eqref{eq:PN} is
\begin{equation}\label{eq:Lq}
 \mathcal L_\ast\begin{pmatrix}P\\N\end{pmatrix}=
 \begin{pmatrix}\mathcal L_P&\epn g(V)\\0&\mathcal L_N\end{pmatrix}\begin{pmatrix}P\\N\end{pmatrix},\qquad
 \mathcal L_P\eqdef\epp(\Delta-V\partial_1),\quad
 \mathcal L_N\eqdef\epn(\Delta+V\partial_1+g(V)),
\end{equation}
in $L^2(\Om)^2$ with domain $D(\Delta_{DN})^2$, where $D(\Delta_{DN})\eqdef\{u\in H^2(\Om)\cap\HD:\nu\cdot\grad u=0\text{ on }\dN\}$. It is the Fr\'echet derivative: for $V>0$ because $\xi\mapsto g(|\xi|)$ is smooth near $-Ve_1$, and for $V=0$ because $n_\ast\equiv0$ makes $\Delta F=\epn N g(|\grad\psi|)=O(|N|\,|\grad\psi|)$ quadratic.

\begin{proposition}[Spectrum]\label{prop:q-spec}
For every $V\ge0$, $\mathcal L_\ast$ has compact resolvent and
\begin{equation}\label{eq:spec-q}
 \sigma(\mathcal L_\ast)=\big\{\epn\big(g(V)-\tfrac{V^2}{4}-\mu_{k,m}\big)\big\}_{k\in\mathbb N,\,m\in\mathbb N_0^{d-1}}\ \cup\ \big\{-\epp\big(\tfrac{V^2}{4}+\mu_{k,m}\big)\big\}_{k\in\mathbb N,\,m\in\mathbb N_0^{d-1}} .
\end{equation}
All eigenvalues are real; the eigenfunctions of $\mathcal L_N$ and $\mathcal L_P$ are $N_{k,m}=e^{-Vx_1/2}e_{k,m}$ and $P_{k,m}=e^{Vx_1/2}e_{k,m}$. Hence
\begin{equation}\label{eq:s-q}
 s(\mathcal L_\ast)=\max\Big\{\epn\big(h(V)-\pi^2\big),\ -\epp\big(\tfrac{V^2}{4}+\pi^2\big)\Big\},
\end{equation}
and $s(\mathcal L_\ast)<0$ if and only if $h(V)<\pi^2$, i.e.\ $g(V)<\frac{V^2}{4}+\pi^2$. In particular:
\begin{itemize}
\item[(i)] $\Vs=\inf\{V>0:\ h(V)=\pi^2\}$ when this set is nonempty. The set $\{V\ge0:\ h(V)>\pi^2\}$ is either empty or the bounded open interval $(\Vs,V^{\ast\ast})$, where $V^{\ast\ast}\eqdef\sup\{V>0:\ h(V)=\pi^2\}$. Both are independent of $\epp$, $\epn$, $\ep$, $L$ and $d$.
\item[(ii)] If $\alpha_1-\eta_0\le\pi$, then $s(\mathcal L_\ast)<0$ for every $V\ge0$, and there is no $\Vs$.
\end{itemize}
\end{proposition}

\begin{proof}
For $a\in\mathbb R$, multiplication $U_a$ by $e^{ax_1}$ is an isomorphism of $L^2(\Om)$, $\HD$ and $D(\Delta_{DN})$, since $\partial_\nu(e^{ax_1}u)=e^{ax_1}\partial_\nu u$ on $\dN$, where $\nu\perp e_1$. The Liouville transformation $(\partial_1^2\pm V\partial_1)(e^{\mp Vx_1/2}w)=e^{\mp Vx_1/2}(\partial_1^2-\frac{V^2}{4})w$ gives
\[
 \mathcal L_N=U_{-V/2}\,\epn\big(\Delta-\tfrac{V^2}{4}+g(V)\big)\,U_{-V/2}^{-1},\qquad
 \mathcal L_P=U_{V/2}\,\epp\big(\Delta-\tfrac{V^2}{4}\big)\,U_{V/2}^{-1}
\]
on $D(\Delta_{DN})$. By Lemma~\ref{lem:slab}, $\Delta$ with domain $D(\Delta_{DN})$ is self-adjoint with compact resolvent, eigenvalues $-\mu_{k,m}$ and eigenfunctions $e_{k,m}$; this gives the eigenpairs of $\mathcal L_N$ and $\mathcal L_P$.

With $B=\epn g(V)\,\mathrm{Id}$, for $\lambda\in\rho(\mathcal L_P)\cap\rho(\mathcal L_N)$,
\[
 (\mathcal L_\ast-\lambda)^{-1}=\begin{pmatrix}(\mathcal L_P-\lambda)^{-1}&-(\mathcal L_P-\lambda)^{-1}B(\mathcal L_N-\lambda)^{-1}\\0&(\mathcal L_N-\lambda)^{-1}\end{pmatrix},
\]
which is compact; so $\sigma(\mathcal L_\ast)\subset\sigma(\mathcal L_P)\cup\sigma(\mathcal L_N)$. Conversely, $(P_{k,m},0)$ is an eigenvector of $\mathcal L_\ast$ for $\lambda\in\sigma(\mathcal L_P)$, and $\big(-(\mathcal L_P-\lambda)^{-1}BN_{k,m},\,N_{k,m}\big)$ for $\lambda\in\sigma(\mathcal L_N)\setminus\sigma(\mathcal L_P)$; a common value (for isolated $V$) is still an eigenvalue, possibly with a Jordan block. The maxima over $(k,m)$ are attained at $\mu_{1,0}=\pi^2$, which gives \eqref{eq:s-q}; as the ion branch is negative, $s$ has the sign of $h(V)-\pi^2$.

For (i), $g''(s)=\alpha_1\alpha_2^2s^{-3}e^{-\alpha_2/s}$ and $g'''(s)=\alpha_1\alpha_2^2s^{-5}e^{-\alpha_2/s}(\alpha_2-3s)$. So $h'=g'-\frac V2$ is convex on $(0,\frac{\alpha_2}{3}]$ and concave on $[\frac{\alpha_2}{3},\infty)$, with $h'<0$ near $0$ ($h'(0^+)=-\eta_0\le0$, $h''(0^+)=-\frac12$). A convex function negative near its left end changes sign at most once ($-$ to $+$), a concave one at most twice ($-,+,-$); hence $h'$ changes sign at most twice, in the order $-,+,-$, and $h$ is strictly monotone in between. As $h(0)=0<\pi^2$ and $h(V)\le(\alpha_1-\eta_0)V-\frac{V^2}{4}\to-\infty$, the set $\{h>\pi^2\}$ is empty or a bounded open interval with endpoints $\Vs$ and $V^{\ast\ast}$. For (ii): for $V>0$, $g(V)<(\alpha_1-\eta_0)V$, so $h(V)<(\alpha_1-\eta_0)V-\frac{V^2}{4}\le\big((\alpha_1-\eta_0)^+\big)^2\le\pi^2$; at $V=0$, $s=-\min\{\epn,\epp\}\pi^2<0$.
\end{proof}

\paragraph{Physical reading of $\Vs$.} Divided by $V$, the instability condition $h(V)>\pi^2$ reads
\begin{equation}\label{eq:selfsust}
 \underbrace{\alpha_1e^{-\alpha_2/V}-\eta_0}_{\text{net ionisations per unit length}}\ >\ \frac{V}{4}+\frac{\pi^2}{V}\qquad(\ge\pi).
\end{equation}
In dimensional form the undivided condition reads $\nu_{\rm i}>w_e^2/(4D_e)+D_e\pi^2/\ell^2$ (ionisation frequency $\nu_{\rm i}$, drift speed $w_e$, diffusivity $D_e$, gap $\ell$): the fundamental electron mode multiplies faster than drift and diffusion remove it, electron back-diffusion replacing the secondary emission of the Townsend criterion \cite{Raizer}. So $\Vs$ is no quantitative prediction of the breakdown voltage of a real gas. Beyond $V^{\ast\ast}$, \eqref{eq:selfsust} fails again: the ionisation coefficient saturates at $\alpha_1-\eta_0$, while the drift loss grows like $V$.

\subsection{Nonlinear stability and instability}

The weights $e^{\pm Vx_1}$ (Slotboom variables \cite{Slotboom73,MRS}) symmetrise the drift--diffusion blocks of \eqref{eq:Lq}, and a small factor $\kappa$ on the ion part absorbs the one-way coupling. Set
\[
 \sigma_N\eqdef\epn\big(\pi^2-h(V)\big),\qquad \sigma_P\eqdef\epp\big(\pi^2+\tfrac{V^2}{4}\big),\qquad\text{so that } s(\mathcal L_\ast)=-\min\{\sigma_N,\sigma_P\}.
\]

\begin{proposition}[Nonlinear stability below $\Vs$]\label{prop:q-stab}
By Theorem~\ref{thm:H0} and Remark~\ref{rem:Ra}, (H0) holds for the data of this section. Let $V\ge0$ and $s(\mathcal L_\ast)<0$, i.e.\ $h(V)<\pi^2$. Fix $\tau\in(0,\frac12)$ and put
\[
 \kappa\eqdef\min\Big\{1,\frac{4\tau^2\sigma_N\sigma_P}{\epn^2g(V)^2}\Big\}\quad(\kappa=1\text{ if }g(V)=0).
\]
There is $\rho_q>0$, given in \eqref{eq:rhoq} below, such that for all admissible initial data with $\nrm{p_0}^2+\nrm{n_0}^2<\rho_q^2$ the solution is global and
\begin{equation}\label{eq:decay-q}
 \nrm{p(t)}^2+\nrm{n(t)}^2\le\frac{e^{2V}}{\kappa}\,e^{-2(1-2\tau)|s(\mathcal L_\ast)|\,t}\,\big(\nrm{p_0}^2+\nrm{n_0}^2\big),\qquad t\ge0 .
\end{equation}
\end{proposition}

The rate tends to the linear one as $\tau\to0$. Unlike Theorem~\ref{thm:main}(b), the proof does not use $p,n\ge0$; nonnegativity of the data enters only through (H0).

\begin{proof}
Here $P=p$, $N=n$ and $\Delta F=\epn N\,g(|\grad\phi|)$ exactly. Set $\tilde N\eqdef e^{Vx_1/2}N$, $\tilde P\eqdef e^{-Vx_1/2}P$ and $E_\kappa\eqdef\frac12\big(\nrm{\tilde N}^2+\kappa\nrm{\tilde P}^2\big)$. Since $U_{\pm V/2}$ are isomorphisms of $\HD$ and, by duality, of $\HD'$, $\tilde N,\tilde P\in L^2_{\rm loc}(\HD)\cap H^1_{\rm loc}(\HD')$, so $\langle\partial_tN,e^{Vx_1}N\rangle=\frac12\frac{\mathrm d}{\mathrm dt}\nrm{\tilde N}^2$ and $\langle\partial_tP,e^{-Vx_1}P\rangle=\frac12\frac{\mathrm d}{\mathrm dt}\nrm{\tilde P}^2$ for a.e.\ $t$, and $E_\kappa$ is absolutely continuous. Testing \eqref{eq:PNn} with $e^{Vx_1}N\in\HD$ and \eqref{eq:PNp} with $\kappa e^{-Vx_1}P\in\HD$, and using $\grad N+VNe_1=e^{-Vx_1}\grad(e^{Vx_1}N)$, $\grad P-VPe_1=e^{Vx_1}\grad(e^{-Vx_1}P)$ and $\int_\Om\partial_1(\tilde N^2)\dx=\int_\Om\partial_1(\tilde P^2)\dx=0$, we get
\begin{align*}
 \frac{\mathrm d}{\mathrm dt}E_\kappa={}&-\epn\Big(\nrm{\grad\tilde N}^2+\big(\tfrac{V^2}{4}-g(V)\big)\nrm{\tilde N}^2\Big)
 -\kappa\epp\Big(\nrm{\grad\tilde P}^2+\tfrac{V^2}{4}\nrm{\tilde P}^2\Big)\\
 &+\kappa\epn g(V)\!\int_\Om\! e^{-Vx_1}\tilde N\tilde P\dx+\mathcal C_N+\kappa\,\mathcal C_P,\qquad\text{where}\\
 \mathcal C_N\eqdef{}&\epn\!\int_\Om\!\tilde N\grad\psi\cdot\grad\tilde N\dx+\frac{\epn V}{2}\!\int_\Om\!\tilde N^2\partial_1\psi\dx+\epn\!\int_\Om\!\big(g(|\grad\phi|)-g(V)\big)\tilde N^2\dx,\\
 \mathcal C_P\eqdef{}&-\epp\!\int_\Om\!\tilde P\grad\psi\cdot\grad\tilde P\dx+\frac{\epp V}{2}\!\int_\Om\!\tilde P^2\partial_1\psi\dx\\
 &+\epn\!\int_\Om\!\big(g(|\grad\phi|)-g(V)\big)e^{-Vx_1}\tilde N\tilde P\dx .
\end{align*}
\emph{Linear part.} Let $\theta_N\eqdef\min\{1,\tau\sigma_N/(\epn\pi^2)\}$ and $\theta_P\eqdef\min\{1,\tau\sigma_P/(\epp\pi^2)\}$. By Lemma~\ref{lem:slab}, $(1-\theta_N)\nrm{\grad\tilde N}^2\ge(1-\theta_N)\pi^2\nrm{\tilde N}^2$. Hence
\begin{align*}
 \epn\nrm{\grad\tilde N}^2+\epn\big(\tfrac{V^2}{4}-g\big)\nrm{\tilde N}^2&\ge\theta_N\epn\nrm{\grad\tilde N}^2+(\sigma_N-\theta_N\epn\pi^2)\nrm{\tilde N}^2\\
 &\ge\theta_N\epn\nrm{\grad\tilde N}^2+(1-\tau)\sigma_N\nrm{\tilde N}^2,\\
 \epp\nrm{\grad\tilde P}^2+\epp\tfrac{V^2}{4}\nrm{\tilde P}^2&\ge\theta_P\epp\nrm{\grad\tilde P}^2+(1-\tau)\sigma_P\nrm{\tilde P}^2 .
\end{align*}
As $e^{-Vx_1}\le1$, Young's inequality and the choice of $\kappa$ give
\begin{align*}
 \kappa\epn|g(V)|\,\nrm{\tilde N}\nrm{\tilde P}&\le\kappa\tau\sigma_P\nrm{\tilde P}^2+\frac{\kappa\epn^2g(V)^2}{4\tau\sigma_P}\nrm{\tilde N}^2\\
 &\le\kappa\tau\sigma_P\nrm{\tilde P}^2+\tau\sigma_N\nrm{\tilde N}^2 .
\end{align*}
So the linear part is at most
\begin{align*}
 &-\theta_N\epn\nrm{\grad\tilde N}^2-\kappa\theta_P\epp\nrm{\grad\tilde P}^2-(1-2\tau)\big(\sigma_N\nrm{\tilde N}^2+\kappa\sigma_P\nrm{\tilde P}^2\big)\\
 &\qquad\le-\theta_N\epn\nrm{\grad\tilde N}^2-\kappa\theta_P\epp\nrm{\grad\tilde P}^2-2(1-2\tau)|s(\mathcal L_\ast)|E_\kappa .
\end{align*}
\emph{Cubic part.} H\"older's inequality, $\nrm[3]{w}\le c_0\nrm{\grad w}$ for $w\in\HD$, $\nrm[3]{\grad\psi}\le|\Om|^{1/6}\nrm[6]{\grad\psi}$ and $|g(|\grad\phi|)-g(V)|\le L_g|\grad\psi|$, as in \eqref{eq:c} and \eqref{eq:Sg-quad}, give
\begin{align*}
 |\mathcal C_N|&\le\epn\big[c_0+(\tfrac V2+L_g)c_0^2|\Om|^{1/6}\big]\nrm[6]{\grad\psi}\nrm{\grad\tilde N}^2,\\
 |\mathcal C_P|&\le\big[\epp c_0+\tfrac{\epp V}{2}c_0^2|\Om|^{1/6}\big]\nrm[6]{\grad\psi}\nrm{\grad\tilde P}^2\\
 &\quad+\tfrac{\epn L_g}{2}c_0^2|\Om|^{1/6}\nrm[6]{\grad\psi}\big(\nrm{\grad\tilde N}^2+\nrm{\grad\tilde P}^2\big),
\end{align*}
the last term coming from $\nrm[3]{\tilde N}\nrm[3]{\tilde P}\le c_0^2\nrm{\grad\tilde N}\nrm{\grad\tilde P}$. Since $\kappa\le1$,
\begin{gather*}
 |\mathcal C_N+\kappa\,\mathcal C_P|\le\nrm[6]{\grad\psi}\big(M_N\nrm{\grad\tilde N}^2+\kappa M_P\nrm{\grad\tilde P}^2\big),\qquad\text{where}\\
 M_N\eqdef\epn\Big[c_0+\Big(\frac V2+\frac{3L_g}{2}\Big)c_0^2|\Om|^{1/6}\Big],\qquad
 M_P\eqdef\epp c_0+\Big(\frac{\epp V}{2}+\frac{\epn L_g}{2}\Big)c_0^2|\Om|^{1/6}.
\end{gather*}
\emph{Closing.} By (H2) (Lemma~\ref{lem:slab}) and \eqref{eq:psi-bounds}, $\nrm[6]{\grad\psi}\le\frac{c_Sc_R}{\ep}\nrm{P-N}$, and
\[
 \nrm{P-N}\le e^{V/2}\nrm{\tilde P}+\nrm{\tilde N}\le(e^V+1)^{1/2}(2E_\kappa/\kappa)^{1/2}.
\]
Let $\eta_\tau\eqdef\min\{\theta_N\epn/M_N,\ \theta_P\epp/M_P\}$ and
\begin{equation}\label{eq:rhoq}
 r_q^2\eqdef\frac{\kappa\,\ep^2\,\eta_\tau^2}{2\,c_S^2c_R^2\,(e^V+1)},\qquad \rho_q^2\eqdef2e^{-V}r_q^2 .
\end{equation}
Whenever $E_\kappa\le r_q^2$, we have $\nrm[6]{\grad\psi}\le\eta_\tau$, the cubic part is absorbed by the gradient terms, and
$\frac{\mathrm d}{\mathrm dt}E_\kappa\le-2(1-2\tau)|s(\mathcal L_\ast)|E_\kappa$. Moreover
\[
 \tfrac{\kappa}{2}e^{-V}\big(\nrm{P}^2+\nrm{N}^2\big)\le E_\kappa\le\tfrac12e^{V}\big(\nrm{P}^2+\nrm{N}^2\big),
\]
so $\nrm{p_0}^2+\nrm{n_0}^2<\rho_q^2$ implies $E_\kappa(0)<r_q^2$. The continuation argument of Section~\ref{sec:cont}, with $E_\kappa$ in place of $E$ and $r_q^2$ in place of $\rho_0^2$, shows that $E_\kappa(t)\le E_\kappa(0)e^{-2(1-2\tau)|s|t}<r_q^2$ for all $t<T_{\max}$ and that $T_{\max}=\infty$. The norm equivalence gives \eqref{eq:decay-q}.
\end{proof}

For $V<\VT$ (with the proviso of Proposition~\ref{prop:q-theta}), Theorem~\ref{thm:main} also applies, with the smaller rate $\omega/2=\frac{3\epp\epn\pi^2}{4\bar\epsilon}(1-\Theta)$. For $V>0$, the principle of linearised stability outlined in Section~\ref{sec:linstab} (whose notation $X$, $X^\alpha$, $R$ is used here) would give the conclusion in $X^\alpha$ for admissible data in a ball: the spectrum in $X$ is again \eqref{eq:spec-q}, $R(w)=O(\|w\|_{X^\alpha}^2)$, and by reflection $-\Delta:W^{1,q}_D\to W^{-1,q}_D$ is an isomorphism for all $q\in(1,\infty)$.

\begin{proposition}[Instability above $\Vs$]\label{prop:q-unstab}
Let $h(V)>\pi^2$; (H0) holds by Theorem~\ref{thm:H0} and Remark~\ref{rem:Ra}. Then $g(V)>0$, and $\lambda_N\eqdef\epn(h(V)-\pi^2)=s(\mathcal L_\ast)>0$.
\begin{itemize}
\item[(a)] The eigenvalue $\lambda_N$ of $\mathcal L_\ast$ is algebraically simple, with eigenvector $(P_1,N_1)$, where $N_1=e^{-Vx_1/2}\sin(\pi x_1)$ and $P_1=\epn g(V)(\lambda_N-\mathcal L_P)^{-1}N_1$. Both components depend on $x_1$ only, are smooth, lie in $D(\Delta_{DN})$ and are \emph{strictly positive} in $\Om$. Every other eigenvalue has real part at most $\lambda_2\eqdef\max\{\epn(h(V)-\mu_2),-\sigma_P\}<\lambda_N$.
\item[(b)] There are $\varrho_1>0$ and $a_0>0$ such that, for every $a\in(0,a_0)$, the solution with the nonnegative, compatible initial datum $(p_0,n_0)=a(P_1,N_1)$ satisfies $\sup_{0\le t<T_{\max}}\nrm{n(t)}\ge\varrho_1$. So the quiescent state is unstable in $L^2$, even under nonnegative perturbations.
\end{itemize}
\end{proposition}

\begin{proof}
(a) Clearly $g(V)>V^2/4+\pi^2>0$. By Proposition~\ref{prop:q-spec}, $\lambda_N$ is the largest eigenvalue. It is a simple eigenvalue of $\mathcal L_N$ (similar to a self-adjoint operator) and not in $\sigma(\mathcal L_P)\subset(-\infty,0)$. If $(\mathcal L_\ast-\lambda_N)^2w=0$, then $(\mathcal L_N-\lambda_N)^2w_N=0$, so $w_N\in\ker(\mathcal L_N-\lambda_N)$ by semisimplicity, and $w_P$ is determined by $w_N$ because $\mathcal L_P-\lambda_N$ is invertible. So the generalised eigenspace is one-dimensional. The component $P_1$ solves $-\epp(P''-VP')+\lambda_NP=\epn g(V)e^{-Vx_1/2}\sin(\pi x_1)>0$ on $(0,1)$, $P(0)=P(1)=0$; since $\lambda_N>0$, the weak and strong maximum principles give $P_1>0$ on $(0,1)$. The bound on the other eigenvalues is \eqref{eq:spec-q} with $\mu_{k,m}\ge\mu_2$ for $(k,m)\ne(1,0)$.

(b) The function $M_1\eqdef e^{Vx_1/2}\sin(\pi x_1)$ satisfies $\epn(\Delta M_1-V\partial_1M_1+g(V)M_1)=\lambda_NM_1$, $M_1=0$ on $\dD$ and $\partial_\nu M_1=0$ on $\dN$, so $(0,M_1)$ is the adjoint eigenvector. Put $\beta\eqdef\int_\Om N_1M_1\dx=|\Om|/2$, $c(t)\eqdef\beta^{-1}\int_\Om N(t)M_1\dx$ and $r\eqdef(P,N)-c\,(P_1,N_1)$. Then $\tilde r_N\eqdef e^{Vx_1/2}r_N\perp\sin(\pi x_1)$ in $L^2$. Below, $C$ denotes constants independent of $a$ and $t$.

\emph{Step 1 (the unstable coordinate).} Testing \eqref{eq:PNn} with the smooth function $M_1$ gives, for a.e.\ $t$,
\begin{gather*}
 \dot c-\lambda_Nc=\beta^{-1}\epn\Big(\int_\Om N\grad\psi\cdot\grad M_1\dx+\int_\Om N\big(g(|\grad\phi|)-g(V)\big)M_1\dx\Big),\\
 |\dot c-\lambda_Nc|\le C\nrm{N}\nrm{\grad\psi}\le C\|(P,N)\|_{L^2}^2 .
\end{gather*}
\emph{Step 2 (the remainder).} The remainder satisfies $\partial_tr=\mathcal L_\ast r+\mathcal R-(\dot c-\lambda_Nc)(P_1,N_1)$ weakly, $\mathcal R$ being the nonlinear part of \eqref{eq:PN}. Let $E_r\eqdef\frac12(\nrm{\tilde r_N}^2+\kappa'\nrm{\tilde r_P}^2)$, $\tilde r_P\eqdef e^{-Vx_1/2}r_P$. The linear computation of the proof of Proposition~\ref{prop:q-stab}, now with $\nrm{\grad\tilde r_N}^2\ge\mu_2\nrm{\tilde r_N}^2$ (Lemma~\ref{lem:slab}) and with $\theta_N$, $\theta_P$, the Young parameter $\tau$ and $\kappa'$ small, gives for any fixed $\Lambda\in(\lambda_2,\lambda_N)$ a $\varrho_0>0$ with
\[
 \langle\mathcal L_\ast r,\mathrm{diag}(\kappa'e^{-Vx_1},e^{Vx_1})r\rangle\le2\Lambda E_r-\varrho_0\big(\nrm{\grad\tilde r_N}^2+\nrm{\grad\tilde r_P}^2\big).
\]
Splitting $N=cN_1+r_N$, $P=cP_1+r_P$ in the nonlinear terms as in the cubic part of that proof, with $P_1$, $N_1$, $M_1$ smooth, we obtain
\[
 \frac{\mathrm d}{\mathrm dt}E_r\le2\Lambda E_r+C\Big(\|(P,N)\|_{L^2}\|\grad\tilde r\|_{L^2}^2+|c|\,\|(P,N)\|_{L^2}\|\grad\tilde r\|_{L^2}+\|(P,N)\|_{L^2}^2\,E_r^{1/2}\Big)-\varrho_0\|\grad\tilde r\|_{L^2}^2 .
\]
\emph{Step 3 (bootstrap).} Let $\varrho\in(0,1]$ be small and take $(p_0,n_0)=a(P_1,N_1)$ with $0<a<a_0\eqdef\varrho$, so that $c(0)=a$ and $r(0)=0$. Let $T_1\eqdef\sup\{t<T_{\max}:\ c\le\varrho\text{ and }E_r^{1/2}\le c\text{ on }[0,t]\}$. On $[0,T_1)$, $\|(P,N)\|_{L^2}\le Cc\le C\varrho$, and for $\varrho$ small Steps 1--2 give $\dot c\ge\lambda'c$ with $\lambda'\eqdef\lambda_N-C\varrho$, and, after Young's inequality, $\frac{\mathrm d}{\mathrm dt}E_r\le2\Lambda E_r+Cc^3$. As $c(t')\le c(t)e^{-\lambda'(t-t')}$ for $t'\le t$, this gives $E_r(t)\le Cc(t)^3/(3\lambda'-2\Lambda)$, where $3\lambda'>2\Lambda$ for $\varrho$ small since $\Lambda<\lambda_N$ and $\lambda_N>0$. Hence $E_r^{1/2}\le C\varrho^{1/2}c\le c/2$ for $\varrho$ small: the second bootstrap condition improves strictly, and $c\ge ae^{\lambda't}$. By the blow-up alternative of Theorem~\ref{thm:H0}, $T_{\max}$ cannot occur first, so $c(T_1)=\varrho$ at some $T_1\le\lambda'^{-1}\ln(\varrho/a)$, and there $\nrm{n(T_1)}\ge\beta c(T_1)/\nrm{M_1}=\varrho\beta/\nrm{M_1}\eqdef\varrho_1$.
\end{proof}

At $\Vs$ and $V^{\ast\ast}$ the linearisation is critical and the stability of the quiescent state is not decided by it; Section~\ref{sec:bif} describes what happens there. By Theorem~\ref{thm:bif}, a curve of injection-free steady states bifurcates from the quiescent state at $\Vs$, tangent to $(P_1,N_1)$ of Proposition~\ref{prop:q-unstab}(a) with $\lambda_N=0$; its half-branch $s>0$ consists of positive steady states satisfying (H1). By Proposition~\ref{prop:bif-stab}, the bifurcation is transcritical when $\tau'(0)\ne0$, the sign of $\tau'(0)$ in \eqref{eq:tau1} fixing the side of $\Vs$ on which the positive states lie, and stability is exchanged: they are linearly stable precisely when they lie on the side $V>\Vs$, as they do for the parameters of Table~\ref{tab:quiescent} and Section~\ref{sec:numerics}; at $V^{\ast\ast}$ the same holds with the sides interchanged. For the Degond--Lucquin-Desreux--Morrow model between parallel plates, the analogous bifurcation from the sparking voltage is established in \cite{SuzukiTani20} and continued globally in \cite{StraussSuzuki19}. Whether our branch carries unbounded densities or returns to the quiescent one at $V^{\ast\ast}$ is open; in the computations of Section~\ref{sec:numerics} it is followed up to total charge $\int_\Om(p+n)\dx\approx10^{7}$ without returning.

\subsection{Comparison of the two thresholds}

For general mobilities, $\Theta\le1$ above $\Ec$ forces $g\le\frac{3\pi^2\epp}{2(\epn+2\epp)}<\frac{3\pi^2}{4}<\pi^2+\frac{V^2}{4}$. As $g$ increases on $[\Ec,\infty)$, the guaranteed threshold $\VT$ lies below the sharp threshold $\Vs$ whenever $\Vs$ exists (Table~\ref{tab:quiescent}).

\begin{table}[ht]
\centering
\caption{Thresholds at the quiescent state on the slab ($\epp=\epn=0.05$, $\alpha_2=0.4$, $\eta_0=0.1$), from Propositions~\ref{prop:q-theta}--\ref{prop:q-unstab}; $\Vs$ and $V^{\ast\ast}$ are the endpoints of $\{h>\pi^2\}$. For $\alpha_1=6$, $h'(\Vs)=4.685$. Unequal mobilities shift $\VT$ through \eqref{eq:VT-q}, not $\Vs$: $\VT=1.2479$ ($\alpha_1=1.5$), $0.4864$ ($\alpha_1=6$) for $(\epp,\epn)=(0.05,0.5)$; $5.4487$, $1.5535$ for $(0.5,0.05)$.}
\label{tab:quiescent}
\smallskip
\small
\begin{tabular}{p{0.27\linewidth}p{0.27\linewidth}p{0.36\linewidth}}
\toprule
 & $\alpha_1=1.5$ (He--Xie regime) & $\alpha_1=6$ (strong multiplication) \\ \midrule
$\Ec$ & $0.1477$ & $0.0977$ \\
$\max_{[0,\Ec]}\Theta$ & $5.0\times10^{-4}$ & $3.8\times10^{-4}$ \\
$\VT$ \ ($g=\pi^2/2$) & $3.9324$ & $1.1815$ \\
$\max_V h(V)$ (at $V$) & $1.4011$ ($2.7716$) $<\pi^2$ & $32.4502$ ($11.7933$) $>\pi^2$ \\
$\max_V s(\mathcal L_\ast)$ & $-0.4234$ & $+1.1290$ \\
$\Vs$ \ ($g=\pi^2+V^2/4$) & none ($\alpha_1-\eta_0=1.4<\pi$) & $2.2626$ \\
$V^{\ast\ast}$ (re-stabilisation) & --- & $21.3001$ \\
$\Theta(\Vs)$ & --- & $2.26$ \\
$\VT/\Vs$ & --- & $0.522$ \\
quiescent state & stable for all $V\ge0$ & unstable on $(2.2626,\,21.3001)$, stable otherwise\\ \bottomrule
\end{tabular}
\end{table}

In the He--Xie regime the quiescent state is stable at every voltage, although $\Theta\ge1$ for $V\ge\VT\approx3.932$, as in Section~\ref{sec:numerics}, whose approximation \eqref{eq:liouville} is exact here for $V\ge\Ec$. With strong multiplication, $\Theta$ certifies stability only up to $\VT=1.18$, about half of $\Vs=2.26$. The ratio $(\omega/2)/|s(\mathcal L_\ast)|$ of guaranteed to true rate is $3/4$ at $V=0$ and tends to $0$ as $V\uparrow\VT$.

\paragraph{What the energy $E$ can and cannot see.} The conservativeness of $\Theta<1$ comes from the crude bounds \eqref{eq:a}--\eqref{eq:Sg-lin} and from $E$ itself. To separate the two, let $\mu_W$ be the numerical abscissa of $\mathcal L_\ast$ in the inner product $\langle\cdot,\cdot\rangle_W$ of $E$ (Section~\ref{sec:Lstar}):
\begin{equation}\label{eq:muW}
 \mu_W\eqdef\sup\big\{\Re\langle\mathcal L_\ast w,w\rangle_W:\ w\in D(\mathcal L_\ast),\ \langle w,w\rangle_W=1\big\},\qquad \frac{\mathrm d}{\mathrm dt}E\le2\mu_W E
\end{equation}
for the linearised flow, so $-\mu_W$ is the best rate any argument based on $E$ can certify; the proof of Theorem~\ref{thm:main} shows $\mu_W\le-\omega/2$ when $\Theta<1$. At the quiescent state with $\epp=\epn=\epsilon$ the drift is skew-symmetric in $L^2$, and diagonalising the symmetric part mode by mode (a $2\times2$ problem, maximal at $\mu_{1,0}=\pi^2$) gives $\mu_W=\epsilon\big(-\pi^2+\max\{\frac{1+\sqrt2}{2}g(V),\frac{1-\sqrt2}{2}g(V)\}\big)$. Hence the three thresholds
\[
 g(\VT)=\frac{\pi^2}{2},\qquad g(V^\ast_\mu)=\frac{2\pi^2}{1+\sqrt2},\qquad g(\Vs)=\pi^2+\frac{(\Vs)^2}{4}:
\]
$\VT=1.181<V^\ast_\mu=1.749<\Vs=2.263$ for $\alpha_1=6$, $\VT=3.932<V^\ast_\mu=6.255$ for $\alpha_1=1.5$, and $V^\ast_\mu=6.261$ on the injected He--Xie branch (Figure~\ref{fig:theta}(b)). Part of the gap between $V^\ast_\mu$ and $\Vs$ is due to the fixed weights of $E$: for $\int_\Om(aP^2+bN^2)\dx$ with constants $a,b>0$, letting $a/b\to0$ moves the threshold to $g(V)=\pi^2$. The rest is beyond any energy with constant weights, which cannot see the drift loss $\epn V^2/4$; the exponentially weighted energy of Proposition~\ref{prop:q-stab} closes the whole gap.

\section{Steady states bifurcating from the quiescent state}\label{sec:bif}

In this section we construct injection-free steady states on the slab of Section~\ref{sec:quiescent} and verify that they satisfy (H1). They bifurcate from the quiescent state at the sharp threshold $\Vs$, where the eigenvalue $\epn(h(V)-\pi^2)$ of Proposition~\ref{prop:q-spec} crosses zero, and we follow the method of Suzuki and Tani \cite{SuzukiTani20} for the Degond--Lucquin-Desreux--Morrow model: trivial branch, sparking voltage, Crandall--Rabinowitz theorem \cite{CR71}, positivity of the branch from the $C^1$-smallness of the correction, direction of bifurcation by differentiating twice, exchange of stability \cite{CR73} and Kato's perturbation theory \cite{Kato}. The differences are that both species diffuse (the ion equation of \cite{SuzukiTani20} is hyperbolic), that the gate $g$ contains attachment, and that both densities are prescribed at both electrodes. The construction is independent of \cite{HX}: it uses none of the tools there (monotone operators, fixed points, truncation), and it is of a different nature, local existence near a bifurcation point instead of global existence under smallness of the data.

\paragraph{Setting.} Let $\Om=(0,1)\times(0,L)^{d-1}$, $\dD$, $\dN$ be as in Section~\ref{sec:quiescent}, with $\bm v=0$, $p_D=n_D=0$, $\phi_D=V$ on $\{x_1=0\}$ and $\phi_D=0$ on $\{x_1=1\}$. We look for steady states depending on $x\eqdef x_1$ only; such functions satisfy the Neumann conditions on $\dN$ trivially, so they are steady states on the slab for every $L$ and $d$ (this is how Sections~\ref{sec:quiescent} and~\ref{sec:linstab} treat the slab). Write $I=(0,1)$, $\phi=V(1-x)+\psi$, $p=P$, $n=N$, $u\eqdef(\psi,P,N)$, and
\[
 X\eqdef\big(H^2(I)\cap H^1_0(I)\big)^3,\qquad Y\eqdef L^2(I)^3,\qquad J\eqdef(V_0,V_1),
\]
with $0<V_0<\Vs<V_1$ fixed, and
\begin{equation}\label{eq:bif-U}
 U\eqdef\{u\in X:\ \|\psi'\|_{L^\infty(I)}<V_0/2\},
\end{equation}
so that $|\grad\phi|=|{-V}+\psi'|=V-\psi'\ge V_0/2>0$ for $(V,u)\in J\times U$ (recall $H^2(I)\subset C^1[0,1]$). Define $F=(F_1,F_2,F_3):J\times U\to Y$ by
\begin{equation}\label{eq:F-def}
\begin{aligned}
 F_1(V,u)&\eqdef-\ep\psi''-(P-N),\\
 F_2(V,u)&\eqdef-\big(\epp P'+\epp P(\psi'-V)\big)'-\epn N\,g(V-\psi'),\\
 F_3(V,u)&\eqdef-\big(\epn N'-\epn N(\psi'-V)\big)'-\epn N\,g(V-\psi').
\end{aligned}
\end{equation}
Then $F(V,u)=0$ if and only if $(V(1-x)+\psi,P,N)$ is a strong solution of the stationary system \eqref{eq:trans}--\eqref{eq:bc} on the gap $I$ with the above data: the equations hold a.e., and such a solution is $C^\infty[0,1]$ by a bootstrap in \eqref{eq:F-def} ($\psi''=-(P-N)/\ep\in H^2(I)$, then $P'',N''\in H^1(I)$, and so on). Clearly $F(V,0)=0$ for all $V\in J$. Moreover $F\in C^\infty(J\times U;Y)$: the terms $(P\psi')'=P'\psi'+P\psi''$ and $(N\psi')'$ are bounded bilinear maps $X\times X\to Y$, because $H^2(I)\subset C^1[0,1]$; the map $(V,\psi)\mapsto V-\psi'$ is affine and bounded from $J\times U$ into $C[0,1]$, with values in the compact interval $[V_0/2,\,V_1+V_0/2]$ on which $g$ is real-analytic, so the superposition operator $(V,\psi)\mapsto g(V-\psi')$ is $C^\infty$ into $C[0,1]$ (Taylor's formula with integral remainder), and multiplication $C[0,1]\times H^2(I)\to L^2(I)$ is bounded bilinear. We use only $F\in C^3$.

Throughout, we assume that the set $\{h>\pi^2\}=(\Vs,V^{\ast\ast})$ of Proposition~\ref{prop:q-spec}(i) is nonempty, and write
\[
 N_1\eqdef e^{-\Vs x/2}\sin(\pi x),\qquad M_1\eqdef e^{\Vs x/2}\sin(\pi x),
\]
and, for $f=(f_1,f_2,f_3)\in Y$, $\langle f,M_1\rangle\eqdef\int_0^1 f_3M_1\dx$.

\begin{lemma}[Transversal crossing]\label{lem:bif-h}
If $\{h>\pi^2\}\neq\emptyset$, then $h'(\Vs)>0$ and $h'(V^{\ast\ast})<0$.
\end{lemma}

\begin{proof}
From the proof of Proposition~\ref{prop:q-spec}(i): $h'<0$ on some interval $(0,\epsilon)$, $h'''=g'''$ is positive on $(0,\alpha_2/3)$ and negative on $(\alpha_2/3,\infty)$, so $h'$ is convex on $(0,\alpha_2/3]$, concave on $[\alpha_2/3,\infty)$, and $h''$ is strictly increasing on $(0,\alpha_2/3)$ and strictly decreasing on $(\alpha_2/3,\infty)$. Since $h<\pi^2$ on $[0,\Vs)$ and $h>\pi^2$ on $(\Vs,V^{\ast\ast})$, the difference quotients of $h$ at $\Vs$ are positive, so $h'(\Vs)\ge0$; if $h'(\Vs)=0$ then also $h''(\Vs)=0$, as otherwise $\Vs$ would be a strict local extremum of $h$. In the same way $h'(V^{\ast\ast})\le0$, and $h'(V^{\ast\ast})=0$ forces $h''(V^{\ast\ast})=0$. Let $W\in\{\Vs,V^{\ast\ast}\}$ satisfy $h'(W)=h''(W)=0$. If $W<\alpha_2/3$, then $W$ is a critical point of the convex function $h'|_{(0,\alpha_2/3]}$, hence its global minimum, so $h'\ge0$ on $(0,\alpha_2/3]$, contradicting $h'<0$ near $0$. If $W=\alpha_2/3$, then $h''<h''(W)=0$ on $(0,\alpha_2/3)$, so $h'>h'(W)=0$ there, the same contradiction. If $W>\alpha_2/3$, then $h''>0$ on $(\alpha_2/3,W)$ and $h''<0$ on $(W,\infty)$, so $h'\le h'(W)=0$ on $[\alpha_2/3,\infty)$ with $h'(\alpha_2/3)<0$; on $(0,\alpha_2/3]$ the convex function $h'$ is negative near $0$ and at $\alpha_2/3$, hence negative throughout. Thus $h'\le0$ on $(0,\infty)$ and $h\le h(0)=0<\pi^2$ everywhere, contradicting $\{h>\pi^2\}\ne\emptyset$.
\end{proof}

\begin{lemma}[Linearisation]\label{lem:bif-lin}
For $V\in J$, $\mathcal L_V\eqdef D_uF(V,0)\in\mathcal B(X,Y)$ is
\begin{equation}\label{eq:L-V}
 \mathcal L_V(\psi,P,N)=\Big(-\ep\psi''-P+N,\ -\epp(P'-VP)'-\epn g(V)N,\ -\epn(N'+VN)'-\epn g(V)N\Big),
\end{equation}
that is, $\mathcal L_V(\psi,P,N)=(-\ep\psi''-P+N,\,-\mathcal L_\ast(P,N))$ with $\mathcal L_\ast$ the operator \eqref{eq:Lq} on functions of $x_1$. It is Fredholm of index zero, and at $V=\Vs$:
\begin{align}
 \ker\mathcal L_{\Vs}&=\operatorname{span}\{u_1\},\qquad u_1=(\psi_1,P_1,N_1),\notag\\
 &\phantom{=}\ \text{where}\quad \epp(P_1''-\Vs P_1')=-\epn g(\Vs)N_1,\qquad -\ep\psi_1''=P_1-N_1,\label{eq:kernel}\\
 \operatorname{Ran}\mathcal L_{\Vs}&=\{f\in Y:\ \langle f,M_1\rangle=0\},\label{eq:range}\\
 \langle\partial_V\mathcal L_{\Vs}u_1,M_1\rangle&=-\frac{\epn}{2}\,h'(\Vs)\ \neq0,\qquad\text{so}\quad \partial_V\mathcal L_{\Vs}u_1\notin\operatorname{Ran}\mathcal L_{\Vs},\label{eq:transv}
\end{align}
with $P_1,\psi_1\in H^2(I)\cap H^1_0(I)$ uniquely determined by \eqref{eq:kernel}. Moreover $P_1>0$ and $N_1>0$ on $I$, $P_1'(0)>0>P_1'(1)$, $N_1'(0)=\pi$, $N_1'(1)=-\pi e^{-\Vs/2}$, and $\int_0^1N_1M_1\dx=\frac12$.
\end{lemma}

\begin{proof}
Formula \eqref{eq:L-V} collects the terms of \eqref{eq:F-def} that are linear in $u$; $\epp(P\psi')'$, $\epn(N\psi')'$ and $N\,(g(V-\psi')-g(V))$ are quadratic. The operator $\mathrm{diag}(-\ep\partial^2,-\epp\partial^2,-\epn\partial^2):X\to Y$ is an isomorphism, and $\mathcal L_V$ differs from it by an operator of order one, which is compact $X\to Y$ because $H^2(I)\hookrightarrow H^1(I)$ is compact; hence $\mathcal L_V$ is Fredholm of index zero. Comparing with \eqref{eq:Lq} gives the second expression.

\emph{Kernel.} The system $\mathcal L_{\Vs}u=0$ is block-triangular. Its third component, $\mathcal L_NN=0$ with $N\in H^2\cap H^1_0$, becomes $w''+h(\Vs)w=0$, $w(0)=w(1)=0$, for $w=e^{\Vs x/2}N$ (Liouville transformation, proof of Proposition~\ref{prop:q-spec}); as $h(\Vs)=\pi^2$, its solutions are $w=c\sin(\pi x)$, i.e.\ $N=cN_1$. Given $N=cN_1$, the second component is $\mathcal L_PP=-c\,\epn g(\Vs)N_1$, which has exactly one solution $P=cP_1$ because $\sigma(\mathcal L_P)=\{-\epp((\Vs)^2/4+\pi^2k^2)\}_{k\ge1}\not\ni0$ (Proposition~\ref{prop:q-spec}); the first component then determines $\psi=c\psi_1$. This proves \eqref{eq:kernel}. Since $h(\Vs)=\pi^2$, $g(\Vs)=\pi^2+(\Vs)^2/4>0$, so $q\eqdef(\epn/\epp)g(\Vs)e^{-\Vs x}N_1>0$ on $I$, and the $P_1$-equation reads $(e^{-\Vs x}P_1')'=-q$. Hence $e^{-\Vs x}P_1'$ is strictly decreasing on $[0,1]$; by Rolle's theorem it vanishes at some $x_0\in(0,1)$, so $P_1'>0$ on $[0,x_0)$ and $P_1'<0$ on $(x_0,1]$. Thus $P_1$ increases strictly from $P_1(0)=0$ and decreases strictly to $P_1(1)=0$: $P_1>0$ on $I$ and $P_1'(0)>0>P_1'(1)$. The statements on $N_1$ follow from $N_1'=e^{-\Vs x/2}\big(\pi\cos(\pi x)-\frac{\Vs}{2}\sin(\pi x)\big)$, and $N_1M_1=\sin^2(\pi x)$ integrates to $\frac12$.

\emph{Range.} The formal adjoint of $\mathcal L_N$ is $\mathcal L_N^\sharp M\eqdef\epn(M''-\Vs M'+g(\Vs)M)$, and $e^{-\Vs x/2}M$ solves $w''+\pi^2w=0$ when $\mathcal L_N^\sharp M=0$, so $\ker\mathcal L_N^\sharp\cap H^1_0=\operatorname{span}\{M_1\}$. If $f=\mathcal L_{\Vs}u$, then $f_3=-\mathcal L_NN$ and, integrating by parts twice with $N=M_1=0$ at $x=0,1$, $\langle f,M_1\rangle=-\int_0^1N\,\mathcal L_N^\sharp M_1\dx=0$. So $\operatorname{Ran}\mathcal L_{\Vs}\subset\{\langle f,M_1\rangle=0\}$; both subspaces are closed of codimension one (index zero and $\dim\ker=1$), whence \eqref{eq:range}. Explicitly: given $f$ with $\langle f,M_1\rangle=0$, the Fredholm alternative for $\mathcal L_N:H^2\cap H^1_0\to L^2$ (also of index zero, with kernel $\operatorname{span}\{N_1\}$ and range $M_1^\perp$ by the same argument) yields $N$ with $-\mathcal L_NN=f_3$, then $P=\mathcal L_P^{-1}(-f_2-\epn g(\Vs)N)$ and $\psi$ solve the remaining components.

\emph{Transversality.} Differentiating \eqref{eq:L-V} in $V$,
\[
 \partial_V\mathcal L_Vu=\big(0,\ \epp P'-\epn g'(V)N,\ -\epn N'-\epn g'(V)N\big).
\]
With $\int_0^1N_1'M_1\dx=\int_0^1\big(\pi\cos(\pi x)\sin(\pi x)-\tfrac{\Vs}{2}\sin^2(\pi x)\big)\dx=-\tfrac{\Vs}{4}$ and $\int_0^1N_1M_1\dx=\frac12$,
\[
 \langle\partial_V\mathcal L_{\Vs}u_1,M_1\rangle=-\epn\Big(-\frac{\Vs}{4}\Big)-\frac{\epn}{2}g'(\Vs)=-\frac{\epn}{2}\Big(g'(\Vs)-\frac{\Vs}{2}\Big)=-\frac{\epn}{2}h'(\Vs),
\]
which is nonzero by Lemma~\ref{lem:bif-h}; by \eqref{eq:range} this is \eqref{eq:transv}.
\end{proof}

Let $Z\eqdef\{(\psi,P,N)\in X:\int_0^1NM_1\dx=0\}$. Since $\int_0^1N_1M_1\dx=\frac12\neq0$, $X=\operatorname{span}\{u_1\}\oplus Z$, and the coordinate of $u\in X$ along $u_1$ is $2\int_0^1NM_1\dx$.

\begin{theorem}[Bifurcation at the sharp threshold]\label{thm:bif}
Let $\alpha_1>\eta_0>0$ and $\{h>\pi^2\}\ne\emptyset$, so that $\Vs$ is defined. Then:
\begin{itemize}
\item[(i)] There are $s_0>0$ and $C^2$ functions $\tau:(-s_0,s_0)\to\mathbb R$, $z:(-s_0,s_0)\to Z$ with $\tau(0)=0$, $z(0)=0$ such that, for $|s|<s_0$,
\[
 V(s)\eqdef\Vs+\tau(s),\qquad u(s)=(\psi_s,P_s,N_s)\eqdef s\big(u_1+z(s)\big)
\]
satisfies $F(V(s),u(s))=0$; that is, $(\phi_s,p_s,n_s)\eqdef(V(s)(1-x_1)+\psi_s,P_s,N_s)$ is a steady state on the slab with voltage $V(s)$, $p=n=0$ on both electrodes and $\bm v=0$, for every $L>0$ and $d\in\{2,3\}$. The normalisation is $s=2\int_0^1N_sM_1\dx$.
\item[(ii)] There is a neighbourhood $\mathcal N$ of $(\Vs,0)$ in $J\times U$ such that $F^{-1}(0)\cap\mathcal N=\{(V,0)\in\mathcal N\}\cup\{(V(s),u(s)):|s|<s_0\}$; in particular the nontrivial steady states in $\mathcal N$ are exactly the states $(V(s),u(s))$, $0<|s|<s_0$. For $0<s<s_0$ (after decreasing $s_0$), $P_s>0$ and $N_s>0$ on $I$, while for $-s_0<s<0$ both are negative on $I$.
\item[(iii)] For $0<s<s_0$ the state $(\phi_s,p_s,n_s)$ satisfies (H1) with $\phi_D=V(s)(1-x_1)$ and $p_D=n_D=0$ (as in Remark~\ref{rem:Ra}),
\begin{gather*}
 0\le p_s,n_s\le K(s)\eqdef s\max\big\{\|P_1+z_P(s)\|_{L^\infty(I)},\|N_1+z_N(s)\|_{L^\infty(I)}\big\}=O(s),\\
 \Gs(s)=\|V(s)-\psi_s'\|_{L^\infty(I)}\le V(s)+\|\psi_s'\|_{L^\infty(I)},
\end{gather*}
and $V_0/2\le|\grad\phi_s|\le\Gs(s)$ on $\Om$. Hypothesis (H2) holds by Lemma~\ref{lem:slab}, and (H0) is Theorem~\ref{thm:H0} read with Remark~\ref{rem:Ra}. Thus the states are admissible steady states in the sense of Section~\ref{sec:setup}.
\end{itemize}
\end{theorem}

\begin{proof}
(i)--(ii) By \eqref{eq:F-def}, $F\in C^3(J\times U;Y)$ and $F(V,0)=0$; by Lemma~\ref{lem:bif-lin}, $\dim\ker\mathcal L_{\Vs}=\operatorname{codim}\operatorname{Ran}\mathcal L_{\Vs}=1$ and $\partial_V\mathcal L_{\Vs}u_1=D^2_{Vu}F(\Vs,0)[u_1]\notin\operatorname{Ran}\mathcal L_{\Vs}$. These are the hypotheses of the Crandall--Rabinowitz theorem \cite[Thm.~1.7]{CR71}, \cite[Thm.~I.5.1]{Kielhofer}, which yields $s_0$, $\mathcal N$ and continuous functions $\tau$, $z$ with the stated properties, of class $C^1$ since $F\in C^2$; they are of class $C^2$ because $F\in C^3$ \cite[Thm.~1.18]{CR71} (they come from the implicit function theorem applied to $(V,s,z)\mapsto\int_0^1D_uF(V,\theta s(u_1+z))\,\mathrm d\theta\,(u_1+z)$, which loses one derivative). Since $z(s)\in Z$, $2\int_0^1N_sM_1\dx=s\big(2\int_0^1N_1M_1\dx\big)=s$. The remaining parts of (i) were observed after \eqref{eq:F-def}.

\emph{Positivity.} For $w\in H^2(I)\cap H^1_0(I)$, $w'$ vanishes somewhere by Rolle's theorem, so $\|w'\|_{L^\infty(I)}\le\|w''\|_{L^2(I)}\le\|w\|_{H^2(I)}$, and $|w(x)|\le\|w'\|_{L^\infty(I)}\min\{x,1-x\}$. By Jordan's inequality $\sin(\pi x)\ge2\min\{x,1-x\}$, so $N_1(x)\ge2e^{-\Vs/2}\min\{x,1-x\}$. By Lemma~\ref{lem:bif-lin}, $P_1>0$ on $I$ with $P_1'(0)>0>P_1'(1)$, so $x\mapsto P_1(x)/\min\{x,1-x\}$ is continuous and positive on $(0,1)$ with positive limits at the endpoints, and there is $c_1>0$ with $P_1(x)\ge c_1\min\{x,1-x\}$. Let $c_2\eqdef\min\{2e^{-\Vs/2},c_1\}$ and choose $s_0$ so small that $\|z(s)\|_X<c_2/2$ for $|s|<s_0$. Then for $0<s<s_0$ and $x\in I$,
\[
 N_s(x)=s\big(N_1(x)+z_N(s)(x)\big)\ge s\big(c_2-\|z_N(s)\|_{H^2(I)}\big)\min\{x,1-x\}>0,
\]
and likewise $P_s>0$; for $s<0$ the same bounds give $N_s,P_s<0$.

(iii) Let $0<s<s_0$. The functions $\phi_s,p_s,n_s$ depend on $x_1$ only and lie in $H^2(\Om)$; $\phi_s-\phi_D=\psi_s$, $p_s$, $n_s$ vanish on $\dD$, so they lie in $\HD$; $\phi_D=V(s)(1-x_1)$ is harmonic with $\nu\cdot\grad\phi_D=0$ on $\dN$ and lies in $H^2(\Om)$, as (A2) requires, and $p_D=n_D=0$ is the case of Remark~\ref{rem:Ra}. All fluxes in \eqref{eq:trans} are of the form $f(x_1)e_1$ with $f\in H^1(I)$, and $\nu\perp e_1$ on $\dN$. Hence, for $v\in\HD$, integration by parts produces no boundary term, and $F(V(s),u(s))=0$ a.e.\ gives the three integral identities of (H1). The bounds on $p_s,n_s$ follow from (ii), and $|\grad\phi_s|=V(s)-\psi_s'$ with $(V(s),u(s))\in J\times U$ gives the bounds on the field. The density bound $K(s)$ is $O(s)$ because $z(s)\to0$ in $X\subset C^1[0,1]^3$.
\end{proof}

\begin{remark}[What Theorem~\ref{thm:main} says about these states]\label{rem:bif-theta}
On the slab $\lambda_1=\pi^2$, and $\Theta$ in \eqref{eq:Theta} is a continuous function of $(\Lambda_\ast,K,\gamma,\gamma_+)$. Along the branch, $\Lambda_\ast(s)\le K(s)\to0$ and $\gamma(s)=\|g(V(s)-\psi_s')\|_{L^\infty(I)}\to g(\Vs)$, $\gamma_+(s)\to g(\Vs)^+=g(\Vs)$ as $s\to0$. Hence $\Theta(s)\to\Theta(\Vs)$, the value \eqref{eq:Theta-q} at the quiescent state, and since $g(\Vs)=\pi^2+(\Vs)^2/4$,
\[
 \lim_{s\to0}\Theta(s)=\frac{2(\epn+2\epp)}{3\epp}\Big(1+\frac{(\Vs)^2}{4\pi^2}\Big)>\frac43 ;
\]
for $\epp=\epn$ this is $2+(\Vs)^2/(2\pi^2)$ ($=2.26$ for $\alpha_1=6$, Table~\ref{tab:quiescent}). So (H0)--(H2) hold at the bifurcating states, but $\Theta>1$ for small $s$: Theorem~\ref{thm:main} does not certify their stability, which is decided spectrally in Proposition~\ref{prop:bif-stab}. The tangent $u_1$ depends on $\ep$ only through $\psi_1$, which is inversely proportional to $\ep$ by \eqref{eq:kernel}, since $P_1$, $N_1$ and $M_1$ do not involve $\ep$; by \eqref{eq:tau1} below, $\tau'(0)$ is therefore proportional to $\ep^{-1}$.
\end{remark}

For the stability statement, let $\mathcal L_\ast(s)$ denote the operator \eqref{eq:Lstar} at the steady state $(\phi_s,p_s,n_s)$ on the slab, in $L^2(\Om)^2$ with domain $D(\Delta_{DN})^2$ (as in \eqref{eq:Lq}, which is $\mathcal L_\ast(0)$ at $V=\Vs$); it is a genuine Fr\'echet derivative because $|\grad\phi_s|\ge V_0/2>0$ (see after \eqref{eq:Lstar}). In the notation of Section~\ref{sec:numerics}, the total charge of the state is $Q(s)=\int_I(p_s+n_s)\dx=s\int_0^1(P_1+N_1)\dx+O(s^2)$.

\begin{proposition}[Direction of bifurcation and exchange of stability]\label{prop:bif-stab}
Under the assumptions of Theorem~\ref{thm:bif}:
\begin{itemize}
\item[(a)] The curve satisfies
\begin{equation}\label{eq:tau1}
\begin{aligned}
 \tau'(0)&=\frac{2}{h'(\Vs)}\int_0^1\psi_1'(x)\Big(h'(\Vs)\sin^2(\pi x)-\frac{\pi}{2}\sin(2\pi x)\Big)\dx\\
 &=2\pi\!\int_0^1\psi_1(x)\Big(\frac{\pi}{h'(\Vs)}\cos(2\pi x)-\sin(2\pi x)\Big)\dx,
\end{aligned}
\end{equation}
with $\psi_1$ from \eqref{eq:kernel}. If $\tau'(0)\ne0$ the bifurcation is transcritical, and the positive states ($s>0$) exist for $V>\Vs$ (supercritical) when $\tau'(0)>0$ and for $V<\Vs$ when $\tau'(0)<0$; near $s=0$, $\mathrm dV/\mathrm dQ=\tau'(0)/\int_0^1(P_1+N_1)\dx$.
\item[(b)] There are $s_1\in(0,s_0]$, $c>0$ and a $C^1$ function $\lambda:(-s_1,s_1)\to\mathbb R$ with $\lambda(0)=0$ such that, for $|s|<s_1$, $\sigma(\mathcal L_\ast(s))\subset\{\Re z\le-c\}\cup\{\lambda(s)\}$, $\lambda(s)$ is an algebraically simple eigenvalue with an eigenfunction depending on $x_1$ only, and
\begin{equation}\label{eq:lam-s}
 \lambda(s)=-\epn h'(\Vs)\,\tau'(0)\,s+o(s)=-\epn h'(\Vs)\,\big(V(s)-\Vs\big)+o(s)\qquad(s\to0).
\end{equation}
Consequently, if $\tau'(0)>0$, the positive steady states $(\phi_s,p_s,n_s)$, $0<s<s_1$, are linearly stable, the spectral abscissa of $\mathcal L_\ast(s)$ being $\lambda(s)<0$, and the states with $s<0$ are linearly unstable; if $\tau'(0)<0$ the roles are exchanged.
\item[(c)] For the parameters of Table~\ref{tab:quiescent} and Section~\ref{sec:numerics} ($\alpha_1=6$, $\alpha_2=0.4$, $\eta_0=0.1$, $\epp=\epn=0.05$, $\ep=0.02$), solving \eqref{eq:kernel} and evaluating \eqref{eq:tau1} gives $\tau'(0)=0.5308>0$ and $\int_0^1(P_1+N_1)\dx=0.7668$, hence $\mathrm dV/\mathrm dQ=0.6923$ at $Q=0$, and the slope of the leading eigenvalue in \eqref{eq:lam-s} is $-\epn h'(\Vs)=-0.2343$ ($h'(\Vs)=4.6853$). The bifurcation is supercritical. Along the computed $\delta=0$ branch of Figure~\ref{fig:branch}(b) (graded mesh, $h_{\min}=10^{-5}$) the slopes $\mathrm dV/\mathrm dQ$ and $\mathrm d\lmax/\mathrm dV$ tend to $0.6922$ and $-0.2343$ as $Q\to0$; on uniform meshes of $200$, $400$ and $800$ cells the first slope is $0.69218$, $0.69225$, $0.69227$, converging at second order to $0.6923$.
\end{itemize}
\end{proposition}

\begin{proof}
(a) Differentiate $F(V(s),u(s))=0$ twice at $s=0$, where $u'(0)=u_1$, $u''(0)=2z'(0)$, $V'(0)=\tau'(0)$. Since $F(V,0)\equiv0$, $\partial_VF(V,0)=\partial_V^2F(V,0)=0$, and we obtain
\begin{equation}\label{eq:bif-D2}
 D^2_{uu}F(\Vs,0)[u_1,u_1]+2\tau'(0)\,\partial_V\mathcal L_{\Vs}u_1+2\mathcal L_{\Vs}z'(0)=0 .
\end{equation}
Pairing with $M_1$ kills the last term by \eqref{eq:range}, so
\[
 \tau'(0)=-\frac{\langle D^2_{uu}F(\Vs,0)[u_1,u_1],M_1\rangle}{2\langle\partial_V\mathcal L_{\Vs}u_1,M_1\rangle}.
\]
The quadratic part of $F_3$ in $u$ is $\epn(N\psi')'+\epn g'(V)N\psi'$, the second term being the quadratic part of $-\epn N(g(V-\psi')-g(V))$; hence $D^2_{uu}F_3(\Vs,0)[u_1,u_1]=2\epn\big[(N_1\psi_1')'+g'(\Vs)N_1\psi_1'\big]$. Integrating by parts ($M_1(0)=M_1(1)=0$) and using $N_1M_1'=\frac{\pi}{2}\sin(2\pi x)+\frac{\Vs}{2}\sin^2(\pi x)$,
\begin{align*}
 \langle D^2_{uu}F(\Vs,0)[u_1,u_1],M_1\rangle&=2\epn\!\int_0^1\psi_1'N_1\big(g'(\Vs)M_1-M_1'\big)\dx\\
 &=2\epn\!\int_0^1\psi_1'\Big(h'(\Vs)\sin^2(\pi x)-\frac{\pi}{2}\sin(2\pi x)\Big)\dx .
\end{align*}
Dividing by $-2\langle\partial_V\mathcal L_{\Vs}u_1,M_1\rangle=\epn h'(\Vs)$ (by \eqref{eq:transv}) gives the first form of \eqref{eq:tau1}; the second follows by integrating by parts once more, with $\psi_1(0)=\psi_1(1)=0$ and $\sin^2(\pi x)=\frac12(1-\cos(2\pi x))$. Transcriticality: $V(s)-\Vs=\tau'(0)s+O(s^2)$ changes sign with $s$, so the two half-branches lie on opposite sides of $\Vs$, and $Q(s)=s\int_0^1(P_1+N_1)\dx+O(s^2)$ gives the slope.

(b) \emph{Step 1: $\mathsf K$-simplicity.} Let $\mathsf K\in\mathcal B(X,Y)$, $\mathsf K(\psi,P,N)\eqdef(0,P,N)$. By Lemma~\ref{lem:bif-lin}, $0$ is a $\mathsf K$-simple eigenvalue of $\mathcal L_{\Vs}$ in the sense of \cite{CR73}: $\dim\ker=\operatorname{codim}\operatorname{Ran}=1$ and $\mathsf Ku_1\notin\operatorname{Ran}\mathcal L_{\Vs}$ since $\langle\mathsf Ku_1,M_1\rangle=\int_0^1N_1M_1\dx=\frac12$. The $\mathsf K$-eigenvalue problem $D_uF(V(s),u(s))[\hat w]=\mu\mathsf K\hat w$, $\hat w=(\hat\psi,\hat P,\hat N)\in X$, reads: $-\ep\hat\psi''=\hat P-\hat N$ (first component) and, by the computation leading to \eqref{eq:Lstar} with $\grad\phi_s=-(V(s)-\psi_s')e_1$ and $\widehat e_\ast=-e_1$, $-\mathcal L_\ast(s)(\hat P,\hat N)=\mu(\hat P,\hat N)$. Thus $\mu$ is a $\mathsf K$-eigenvalue of $D_uF(V(s),u(s))$ if and only if $-\mu$ is an eigenvalue of $\mathcal L_\ast(s)$ with an eigenfunction depending on $x_1$ only. Along the trivial branch, $\gamma(V)\eqdef-\epn(h(V)-\pi^2)$ is the $\mathsf K$-eigenvalue of $\mathcal L_V$ near $0$: with $N_V\eqdef e^{-Vx/2}\sin(\pi x)$ one has $-\mathcal L_NN_V=\gamma(V)N_V$ (Proposition~\ref{prop:q-spec}), $P_V\eqdef-\epn g(V)(\mathcal L_P+\gamma(V))^{-1}N_V$ is well defined for $V$ near $\Vs$ because $\sigma(\mathcal L_P)\subset(-\infty,-\epp\pi^2]$ and $\gamma(\Vs)=0$, and $\psi_V$ solves $-\ep\psi_V''=P_V-N_V$; then $\mathcal L_V(\psi_V,P_V,N_V)=\gamma(V)\mathsf K(\psi_V,P_V,N_V)$, with $\gamma'(\Vs)=-\epn h'(\Vs)\neq0$.

\emph{Step 2: the critical eigenvalue.} By \cite[Cor.~1.13]{CR73} (see \cite[Thm.~I.7.2]{Kielhofer}), applied to the $C^1$ map $s\mapsto D_uF(V(s),u(s))$ into $\mathcal B(X,Y)$, there are $s_1>0$ and $C^1$ functions $\mu:(-s_1,s_1)\to\mathbb R$, $w:(-s_1,s_1)\to Z$ with $\mu(0)=0$, $w(0)=0$ and
\begin{equation}\label{eq:bif-mu}
 D_uF(V(s),u(s))\big[u_1+w(s)\big]=\mu(s)\,\mathsf K\big[u_1+w(s)\big].
\end{equation}
Differentiating at $s=0$ gives $\tau'(0)\partial_V\mathcal L_{\Vs}u_1+D^2_{uu}F(\Vs,0)[u_1,u_1]+\mathcal L_{\Vs}w'(0)=\mu'(0)\mathsf Ku_1$. Pair with $M_1$, use \eqref{eq:range} and \eqref{eq:bif-D2}:
\[
 \mu'(0)\int_0^1N_1M_1\dx=\tau'(0)\langle\partial_V\mathcal L_{\Vs}u_1,M_1\rangle-2\tau'(0)\langle\partial_V\mathcal L_{\Vs}u_1,M_1\rangle=\frac{\epn}{2}h'(\Vs)\tau'(0),
\]
so $\mu'(0)=\epn h'(\Vs)\tau'(0)$ by \eqref{eq:transv}, and $\lambda(s)\eqdef-\mu(s)$ satisfies \eqref{eq:lam-s}. (This is the relation $\lim_{s\to0}s\tau'(s)\gamma'(\Vs)/\mu(s)=-1$ of \cite[Thm.~1.16]{CR73}: along the trivial branch the eigenvalue $\epn(h(V)-\pi^2)$ of $\mathcal L_\ast$ increases through $0$ with slope $\epn h'(\Vs)$, along the bifurcating branch $\lambda$ decreases through $0$ with slope $-\epn h'(\Vs)$ in $V$.) By Step 1, $\lambda(s)$ is an eigenvalue of $\mathcal L_\ast(s)$ with eigenfunction $(\hat P_s,\hat N_s)\eqdef\mathsf K[u_1+w(s)]$, which depends on $x_1$ only.

\emph{Step 3: the rest of the spectrum.} At $s=0$, Proposition~\ref{prop:q-spec} with $h(\Vs)=\pi^2$ and Lemma~\ref{lem:slab} give
\begin{equation}\label{eq:bif-spec0}
 \sigma(\mathcal L_\ast(0))\subset\{0\}\cup(-\infty,-2c],\qquad 2c\eqdef\min\{\epn(\mu_2-\pi^2),\ \epp(\pi^2+(\Vs)^2/4)\}>0,
\end{equation}
all eigenvalues being real and $0$ being algebraically simple (the argument of Proposition~\ref{prop:q-unstab}(a) applies verbatim with $\lambda_N=0$, since $0\notin\sigma(\mathcal L_P)$ and $\mu_{k,m}=\pi^2$ only for $(k,m)=(1,0)$). Write $\mathcal L_\ast(s)=\mathcal L_\ast(0)+B(s)$. Subtracting \eqref{eq:Lstar} at $s$ and at $0$, $B(s)(P,N)$ consists of the terms $\epp\partial_1\big(P(\Vs-V(s)+\psi_s')\big)=\epp(\Vs-V(s)+\psi_s')\partial_1P+\epp P\psi_s''$, $\epp\diver(p_s\grad\hat\psi)=\epp(p_s'\partial_1\hat\psi+p_s\Delta\hat\psi)$, $\epn(g(V(s)-\psi_s')-g(\Vs))N$ and $-\epn n_sg'(V(s)-\psi_s')\partial_1\hat\psi$ in the first row, and their analogues in the second, where $-\ep\Delta\hat\psi=P-N$ with $\hat\psi\in D(\Delta_{DN})$. Since $|V(s)-\Vs|+\|\psi_s\|_{H^2(I)}+\|p_s\|_{H^2(I)}+\|n_s\|_{H^2(I)}=O(s)$ and $H^2(I)\subset C^1[0,1]$, the coefficients $\Vs-V(s)+\psi_s'$, $p_s$, $p_s'$, $n_s$, $n_s'$ are continuous with $O(s)$ supremum norms; so is $\psi_s''=-(P_s-N_s)/\ep$ (from $F_1(V(s),u(s))=0$); moreover $|g(V(s)-\psi_s')-g(\Vs)|\le L_g(|V(s)-\Vs|+\|\psi_s'\|_{L^\infty})$, $g'$ is bounded on $[V_0/2,V_1+V_0/2]$, and $\|\grad\hat\psi\|+\|\Delta\hat\psi\|\le C\nrm{P-N}$ by Lemma~\ref{lem:slab}. Hence $\|B(s)(P,N)\|_{L^2}\le Cs\,\|(P,N)\|_{H^1(\Om)}$. For $(P,N)\in D(\Delta_{DN})^2$, $\nrm{\grad P}^2=-\int_\Om P\Delta P\dx\le\nrm{P}\nrm{\Delta P}$ and, from \eqref{eq:Lq}, $\epp\nrm{\Delta P}\le\|(\mathcal L_\ast(0)(P,N))_1\|+\epn g(\Vs)\nrm{N}+\epp\Vs\nrm{\partial_1P}$ (similarly for $N$), so, absorbing $\nrm{\partial_1P}\le\nrm{P}^{1/2}\nrm{\Delta P}^{1/2}$ by Young's inequality, $\|(P,N)\|_{H^1(\Om)}\le C\big(\|\mathcal L_\ast(0)(P,N)\|_{L^2}+\|(P,N)\|_{L^2}\big)$: $B(s)$ is $\mathcal L_\ast(0)$-bounded with relative bound $O(s)$, and $\mathcal L_\ast(s)$ is closed on $D(\Delta_{DN})^2$ \cite[Ch.~IV, Thm.~1.1]{Kato}. Let $r\in(0,c)$ and $\mathcal S\eqdef\{z\in\mathbb C:\Re z\ge-c,\ |z|\ge r\}$. For $z=a+ib\in\mathcal S$ one has $a+2c\ge c\ge|a|$ if $a<0$ (and $a-\lambda\ge a$ for $\lambda\le0$ if $a\ge0$), so every point of $(-\infty,-2c]$ is at least $|z|$ away from $z$, and $\operatorname{dist}(z,\sigma(\mathcal L_\ast(0)))=|z|\ge r$ by \eqref{eq:bif-spec0}. The resolvent formula in the proof of Proposition~\ref{prop:q-spec}, with $\mathcal L_P$ and $\mathcal L_N$ similar to self-adjoint operators via the bounded multipliers $e^{\pm\Vs x_1/2}$, gives $\|(\mathcal L_\ast(0)-z)^{-1}\|\le C/|z|$ on $\mathcal S$ (with $C$ depending on $r$), hence
\[
 \sup_{z\in\mathcal S}\big\|B(s)(\mathcal L_\ast(0)-z)^{-1}\big\|\le Cs\sup_{z\in\mathcal S}\Big(\|z(\mathcal L_\ast(0)-z)^{-1}\|+\|(\mathcal L_\ast(0)-z)^{-1}\|+1\Big)\le C's\to0 .
\]
For $s$ small, the Neumann series $(\mathcal L_\ast(s)-z)^{-1}=(\mathcal L_\ast(0)-z)^{-1}\sum_{k\ge0}\big(-B(s)(\mathcal L_\ast(0)-z)^{-1}\big)^k$ converges uniformly on $\mathcal S$, so $\mathcal S\subset\rho(\mathcal L_\ast(s))$ and the resolvent is compact. Inside $\{|z|<r\}$, $\mathcal L_\ast(0)$ has the single, simple eigenvalue $0$; since $\mathcal L_\ast(s)\to\mathcal L_\ast(0)$ in the generalised sense, the Riesz projection of $\mathcal L_\ast(s)$ for $\{|z|<r\}$ has rank one for small $s$ \cite[Ch.~IV, \S3.5]{Kato}, so $\mathcal L_\ast(s)$ has exactly one eigenvalue there, algebraically simple; by Step 2 and $\lambda(s)\to0$, it is $\lambda(s)$. Decreasing $s_1$, we obtain $\sigma(\mathcal L_\ast(s))\subset\{\Re z\le-c\}\cup\{\lambda(s)\}$ for $|s|<s_1$. Finally, \eqref{eq:lam-s} and $h'(\Vs)>0$ give $\operatorname{sign}\lambda(s)=-\operatorname{sign}(\tau'(0)s)$ for small $s\ne0$, which is the last assertion.

(c) The two linear boundary value problems \eqref{eq:kernel} are solved by Chebyshev collocation ($P_1$ is also available in closed form) and \eqref{eq:tau1} is evaluated by quadrature; both forms of \eqref{eq:tau1} agree to ten digits, and the value agrees to eight digits with the Lyapunov--Schmidt quotient $-\langle D^2_{uu}F(\Vs,0)[u_1,u_1],M_1\rangle/(2\langle\partial_V\mathcal L_{\Vs}u_1,M_1\rangle)$ evaluated with $D^2_{uu}F_3$ obtained by central differences of $F_3$. The data values are the slopes of the computed branch fitted for $Q<2\times10^{-3}$; they are compared as slopes because the discrete bifurcation voltage of the graded mesh lies $4\times10^{-5}$ below $\Vs$, which makes the quotients $(V-\Vs)/Q$ and $\lmax/(V-\Vs)$ meaningless as $Q\to0$.
\end{proof}

\paragraph{Small injection.} The computations of Section~\ref{sec:numerics} prescribe $p=n=\delta>0$ at the electrodes. Away from the resonant voltages, the injected steady state near the quiescent one is given by the implicit function theorem, and its sign is decided by $h(V)$.

\begin{proposition}[Steady states with small injection]\label{prop:bif-inj}
Let $\alpha_1>\eta_0>0$ and $V>0$ with $h(V)\ne\pi^2k^2$ for all $k\in\mathbb N$. There are $\delta_0>0$, a neighbourhood $\mathcal N_0$ of $0$ in $X$ and a $C^\infty$ map $(-\delta_0,\delta_0)\ni\delta\mapsto u_\delta=(\psi_\delta,\tilde P_\delta,\tilde N_\delta)\in\mathcal N_0$ with $u_0=0$ such that $(\phi_\delta,p_\delta,n_\delta)\eqdef\big(V(1-x_1)+\psi_\delta,\ \delta+\tilde P_\delta,\ \delta+\tilde N_\delta\big)$ is a steady state on the slab with $\bm v=0$, $\phi_D=V(1-x_1)$ and $p_D=n_D=\delta$, and it is the only one with $(\psi,p-\delta,n-\delta)\in\mathcal N_0$. Moreover $n_\delta=\delta\,n^{(1)}+O(\delta^2)$ and $p_\delta=\delta\,p^{(1)}+O(\delta^2)$ in $C^1[0,1]$, where
\begin{equation}\label{eq:bif-inj1}
\begin{gathered}
 (n^{(1)})''+V(n^{(1)})'+g(V)\,n^{(1)}=0,\qquad -\epp\big((p^{(1)})''-V(p^{(1)})'\big)=\epn g(V)\,n^{(1)},\\
 n^{(1)}(0)=n^{(1)}(1)=p^{(1)}(0)=p^{(1)}(1)=1,
\end{gathered}
\end{equation}
and:
\begin{itemize}
\item[(i)] if $h(V)<\pi^2$ (that is, $V<\Vs$ or $V>V^{\ast\ast}$) then $n^{(1)}>0$ on $[0,1]$, so $n_\delta>0$ for small $\delta>0$; if moreover $V\ge\Ec$, then $p^{(1)}\ge1$ and $p_\delta>0$ for small $\delta>0$, and $(\phi_\delta,p_\delta,n_\delta)$ satisfies (H1) with $K=O(\delta)$ and $\Gs=V+O(\delta)$;
\item[(ii)] if $h(V)>\pi^2$ (that is, $\Vs<V<V^{\ast\ast}$) then $n^{(1)}$ is negative somewhere in $I$, so $n_\delta$ changes sign for small $\delta>0$.
\end{itemize}
\end{proposition}

\begin{proof}
Let $\mathcal O_V\eqdef\{u\in X:\ \|\psi'\|_{L^\infty(I)}<V/2\}$, an open subset of $X$ on which $V-\psi'>V/2>0$, and define $\tilde F:\mathbb R\times\mathcal O_V\to Y$ by the right-hand side of \eqref{eq:F-def} evaluated at $P=\delta+\tilde P$ and $N=\delta+\tilde N$, for $u=(\psi,\tilde P,\tilde N)$. As for $F$, the map $\tilde F$ is $C^\infty$ (the products $P(\psi'-V)$ and $N(\psi'-V)$ lie in the Banach algebra $H^1(I)$, and $g(V-\psi')\in C[0,1]$ depends smoothly on $\psi$), $\tilde F(0,0)=0$, $D_u\tilde F(0,0)=\mathcal L_V$, and $\tilde F(\delta,u)=0$ if and only if $(\phi_\delta,p_\delta,n_\delta)$ is a steady state with the stated data (smooth, by the bootstrap used after \eqref{eq:F-def}). The operator $\mathcal L_V$ is injective: by the Liouville substitution $N=e^{-Vx/2}w$, its third component vanishes only if $w''+h(V)w=0$, $w(0)=w(1)=0$, which forces $w=0$ when $h(V)\notin\{\pi^2k^2\}$; then $P=0$ because $\mathcal L_P$ is invertible, and $\psi=0$. Having index zero (Lemma~\ref{lem:bif-lin}), $\mathcal L_V$ is an isomorphism, and the implicit function theorem gives $\delta_0$, $\mathcal N_0$ and the $C^\infty$ map $\delta\mapsto u_\delta$ with the uniqueness property; the passage to the slab and the weak formulation of (H1) are as in Theorem~\ref{thm:bif}(iii), with $R_a=\delta>0$ in (A3). Since $\tilde F(\delta,0)=(0,-\epn g(V)\delta,-\epn g(V)\delta)$, the derivative $u^{(1)}\eqdef\partial_\delta u_\delta|_{\delta=0}=-\mathcal L_V^{-1}\partial_\delta\tilde F(0,0)$ satisfies $\mathcal L_Vu^{(1)}=(0,\epn g(V),\epn g(V))$, and $n^{(1)}\eqdef1+\tilde N^{(1)}$, $p^{(1)}\eqdef1+\tilde P^{(1)}$ solve \eqref{eq:bif-inj1}; the expansions hold in $X\subset C^1[0,1]^3$.

(i) With $n^{(1)}=e^{-Vx/2}w$ we have $w''+h(V)w=0$, $w(0)=1$, $w(1)=e^{V/2}$. For $0<h(V)<\pi^2$, $w=\big[\sin(\sqrt{h}\,(1-x))+e^{V/2}\sin(\sqrt{h}\,x)\big]/\sin\sqrt{h}$ with $h=h(V)$; for $h(V)=0$, $w=1+(e^{V/2}-1)x$; for $h(V)<0$, $w=\big[\sinh(\kappa(1-x))+e^{V/2}\sinh(\kappa x)\big]/\sinh\kappa$ with $\kappa=\sqrt{-h(V)}$. In each case $w>0$ on $[0,1]$: in the first because $0<\sqrt{h}<\pi$, in the other two by inspection. Hence $\min_{[0,1]}n^{(1)}>0$ and $n_\delta\ge\delta(\min n^{(1)}-C\delta)>0$ for small $\delta>0$. If $V\ge\Ec$, then $g(V)\ge0$ and $q\eqdef p^{(1)}-1$ satisfies $(e^{-Vx}q')'=-\frac{\epn g(V)}{\epp}e^{-Vx}n^{(1)}\le0$, $q(0)=q(1)=0$; so $e^{-Vx}q'$ is nonincreasing, $q$ has no interior negative minimum, and $q\ge0$, i.e.\ $p^{(1)}\ge1$ and $p_\delta\ge\delta(1-C\delta)>0$ for small $\delta>0$. The bounds $K=O(\delta)$ and $\Gs=\|V-\psi_\delta'\|_{L^\infty(I)}=V+O(\delta)$ follow from $u_\delta=O(\delta)$ in $X$.

(ii) Suppose $w\ge0$ on $[0,1]$. Multiplying $w''+h(V)w=0$ by $\sin(\pi x)$ and integrating by parts twice,
\[
 0=\int_0^1\big(w''+h(V)w\big)\sin(\pi x)\dx=\pi\big(w(0)+w(1)\big)+\big(h(V)-\pi^2\big)\int_0^1w\sin(\pi x)\dx>0,
\]
a contradiction. So $w$, hence $n^{(1)}$, is negative somewhere in $I$, while $n^{(1)}=1$ at the electrodes, and the $C^0$ expansion transfers both signs to $n_\delta$ for small $\delta>0$.
\end{proof}

Thus, for $\delta>0$ small, the steady state near the quiescent one is physical for $V<\Vs$ and $V>V^{\ast\ast}$ and carries a sign-changing electron density on $(\Vs,V^{\ast\ast})$; the negative half-branch $s<0$ of Theorem~\ref{thm:bif} is the one that connects to these sign-changing states: the identity in the proof of (ii) gives $\int_0^1w\sin(\pi x)\dx<0$, the sign of the coordinate $s=2\int_0^1NM_1\dx$ along it. This is the unfolding of the transcritical bifurcation by injection seen in Figure~\ref{fig:branch}(b), where for $V>\Vs$ the physical injected branch follows the positive branch of Theorem~\ref{thm:bif}.

Only linear stability is asserted in (b); nonlinear stability would follow from the principle of linearised stability outlined in Section~\ref{sec:pls}. With $J$ chosen around $V^{\ast\ast}$ and $\Vs$ replaced by $V^{\ast\ast}$ in $N_1$, $M_1$ and \eqref{eq:kernel}, Lemma~\ref{lem:bif-lin}, Theorem~\ref{thm:bif} and Proposition~\ref{prop:bif-stab}(a)--(b) hold at the re-stabilisation voltage, where $h(V^{\ast\ast})=\pi^2$, $g(V^{\ast\ast})>0$ and $h'(V^{\ast\ast})<0$ (Lemma~\ref{lem:bif-h}): a second curve of injection-free steady states bifurcates there, and by \eqref{eq:lam-s} its positive states are linearly stable when they exist for $V<V^{\ast\ast}$ ($\tau'(0)<0$ there) and unstable when they exist for $V>V^{\ast\ast}$ ($\tau'(0)>0$). 

\section{Linearised stability and one-dimensional computations}\label{sec:linstab}

The sharp stability boundary is spectral (Section~\ref{sec:Lstar}). No Lyapunov functional is available at a current-carrying, generation-driven steady state: the free energy is not one (Section~\ref{sec:relation}), and quadratic ones for the linearised flow exist whenever $s(\mathcal L_\ast)<0$ but must be built from the spectrum. We outline the \emph{principle of linearised stability} \cite{Henry,Lunardi,Pruss,PSZ09}, then compute $s(\mathcal L_\ast)$ in one dimension.

\subsection{The principle of linearised stability}\label{sec:pls}
\paragraph{Abstract setup.} Let $\Phi:W^{-1,q}_D(\Om)\to W^{1,q}_D(\Om)$, $-\ep\Delta\Phi[f]=f$, be the Poisson solution operator, an isomorphism for some $q>d$ under geometric conditions on $\Om$ and its Dirichlet--Neumann interface ($q$ slightly above $2$ on Gr\"oger-regular domains \cite{Groger}; $q>3$ in $d=3$ needs additional conditions \cite{DKR}). Eliminating $\phi$, $w=(P,N)$ solves
\begin{equation}\label{eq:abstract}
 \dot w=\mathcal L_\ast w+R(w),\qquad R(0)=0,\quad \|R(w)\|_X=o(\|w\|_{X^\alpha})\ \text{ as }\|w\|_{X^\alpha}\to0,
\end{equation}
in $X=W^{-1,q}_D(\Om)^2$, with $\alpha$ as in step (iii) below. Here $\mathcal L_\ast$ is the operator \eqref{eq:Lstar} with $\psi=\Phi[P-N]$,
\[
 R(w)=\Big(\grad\!\cdot\big(\epp P\grad\Phi[P-N]\big)+S(w),\ -\grad\!\cdot\big(\epn N\grad\Phi[P-N]\big)+S(w)\Big),
\]
and $S$, the nonlinear part of $\Delta F$, is
\[
 S(w)\eqdef\epn\Big[(N+n_\ast)\big(g(|\grad\phi_\ast+\grad\Phi[P-N]|)-g_\ast\big)-n_\ast\,g'(|\grad\phi_\ast|)\,\widehat e_\ast\!\cdot\!\grad\Phi[P-N]\Big].
\]
The estimate in \eqref{eq:abstract} holds under the condition on $\{\grad\phi_\ast=0\}$ stated after \eqref{eq:Lstar}, and $\|R(w)\|_X=O(\|w\|_{X^\alpha}^{1+\varsigma})$, $\varsigma>0$, if $|\grad\phi_\ast|$ is bounded away from $0$.

\paragraph{Three steps.} We do not verify the mapping properties of $R$ for mixed boundary conditions; no result of this paper depends on them.
\emph{(i)} The principal part $\mathrm{diag}(\epp\Delta,\epn\Delta)$ is sectorial on $X$ with domain $X^1=W^{1,q}_D(\Om)^2$ \cite{HDR}. The remaining terms of $\mathcal L_\ast$ map $L^q(\Om)^2$ into $X$ and, since $\|u\|_{L^q}\le C\|u\|_X^{1/2}\|u\|_{X^1}^{1/2}$ under the same geometric conditions, have relative bound zero. So $\mathcal L_\ast$ generates an analytic semigroup with compact resolvent ($X^1\hookrightarrow X$ compactly), $\sigma(\mathcal L_\ast)$ is discrete, and the growth bound equals $s(\mathcal L_\ast)$.
\emph{(ii)} If $s(\mathcal L_\ast)>0$ the state is unstable \cite[Ch.~5]{Henry}; $s(\mathcal L_\ast)=0$ is not decided by the linearisation.
\emph{(iii)} If $s(\mathcal L_\ast)<0$, analyticity gives $\|e^{t\mathcal L_\ast}\|_{X\to X^\alpha}\le M t^{-\alpha}e^{-bt}$ for every $b<-s(\mathcal L_\ast)$. Choose $\alpha\in(\frac12,1)$ and $\theta<\alpha$ with $(2\theta-1)q>d$; then $X^\alpha\hookrightarrow[X,X^1]_\theta=H^{2\theta-1,q}_D\hookrightarrow L^\infty$ \cite{Lunardi} (under the same geometric conditions), which controls $P\grad\psi\in L^q$ and $S(w)$. Hence $R:X^\alpha\to X$ is locally Lipschitz with $\|R(w)\|_X=o(\|w\|_{X^\alpha})$, the Duhamel iteration contracts in $\{\sup_t e^{bt}\|w(t)\|_{X^\alpha}\le r\}$, and the state is locally exponentially stable at every rate $b<-s(\mathcal L_\ast)$ \cite[Ch.~5]{Henry}; maximal $L^p$-regularity \cite{Pruss,PSZ09} gives the same in the quasilinear setting.

\subsection{Numerical study in a one-dimensional gap}\label{sec:numerics}

\paragraph{Setting and discretisation.} All computations use the gap $\Om=(0,1)$, i.e.\ the slab of Section~\ref{sec:quiescent} with data independent of $x_2,\dots,x_d$, with $\bm v=0$, $\phi(0)=V$, $\phi(1)=0$ and $p=n=\delta$ at both electrodes ($\delta=0$ is the quiescent state). We take $\epp=\epn=0.05$, $\alpha_2=0.4$, $\eta_0=0.1$ throughout, and two parameter sets:
\begin{itemize}
\item \emph{He--Xie regime:} $\ep=0.05$, $\alpha_1=1.5$ ($\Ec=0.1477$), so that $\ep,\epp,\epn,\alpha_1,\alpha_2,\eta_0$ are the parameter values of the axisymmetric example of \cite[Sect.~3.2]{HX}; $\delta=10^{-3}$, with $\delta=10^{-4},10^{-2}$ for sensitivity;
\item \emph{strong multiplication:} $\ep=0.02$, $\alpha_1=6$ ($\Ec=0.0977$), $\delta=10^{-2}$, with $10^{-6}\le\delta\le10^{-1}$ for sensitivity.
\end{itemize}
Equal mobilities are used, as in \cite[Sect.~3.2]{HX} (physically $\epn\gg\epp$); at the quiescent state $\VT$ depends on them but $\Vs$ does not (Table~\ref{tab:quiescent}); unequal mobilities on the injected branches are not explored. A transverse mode $\prod_{j\ge2}\cos(\pi m_jx_j/L)$ on the slab, with wavenumber $k=\pi|m|/L$, is governed by $\mathcal L_\ast$ with $\partial_1^2$ replaced by $\partial_1^2-k^2$ in the transport and Poisson equations. At the He--Xie states $V=2.8,6,14$ and the strong-multiplication states $V=2.26,3,4$, its spectral abscissa decreases monotonically in $k\in[0,40]$, roughly like $s(\mathcal L_\ast)-\epn k^2$. Below, stability refers to $k=0$.

We use vertex-centred finite volumes with Scharfetter--Gummel fluxes \cite{SG69}, the gate being evaluated on a second-order nodal field (the central difference on uniform meshes), on uniform meshes of $M$ cells and on meshes graded geometrically towards both electrodes ($h_{\min}=10^{-3},\dots,10^{-6}$, ratio $1.1$, core cell size $5\times10^{-3}$, $218$--$359$ cells; one finer mesh with $h_{\min}=10^{-5}$, ratio $1.05$, core $2.5\times10^{-3}$, $587$ cells). The Jacobian is computed by the complex-step method \cite{SquireTrapp}, exact up to rounding; the discrete $\mathcal L_\ast$ is its Schur complement with respect to the Poisson block. Steady states $\mathcal R(u,V)=0$ ($u$ the nodal values of $(\phi,p,n)$, $\mathcal R_u$ the Jacobian above, $J_{\phi\phi}$ its Poisson block) are computed by Newton continuation in $V$ to round-off-level relative corrections (residual $\le3\times10^{-11}$ in the He--Xie runs), then in $Q=\int_\Om(p+n)\dx$ with $V$ as an unknown; $A$ is the Jacobian of this bordered system. At the quiescent state the spectra (dense QR) reproduce \eqref{eq:spec-q} with error $O(h^2)$ (ratio $4.00$ under halving of $h$).

\paragraph{The He--Xie regime.} The injected branch is linearly stable at every computed voltage $0.05\le V\le14$, for every $\delta$ and mesh ($M=100,200,400$ for $\delta=10^{-3}$, $M=100,200$ otherwise). At these small densities $\mathcal L_\ast$ is block-triangular up to terms of the order of the injected density, and for $V>\Ec$ its rightmost eigenvalue is that of the electron operator $\epn(N''+VN'+g(V)N)$ in the Laplace field. The Liouville substitution $N=e^{-Vx/2}w$ gives
\begin{equation}\label{eq:liouville}
 s(\mathcal L_\ast)\approx\epn\big(g(V)-V^2/4-\pi^2\big),
\end{equation}
which is exact at $\delta=0$ for $V\ge\Ec$ (Proposition~\ref{prop:q-spec}). The abscissa agrees with \eqref{eq:liouville} to $1.5\times10^{-5}$ for $V<1$ and $6.7\times10^{-4}$ for $V<4$; the larger deviation at $V=14$ ($0.075$) grows with $\delta$. The maximum of $s(\mathcal L_\ast)$ is $-0.4232$ at $V=2.80$, against $-0.4234$ at $V=2.772$ from \eqref{eq:liouville} (Figure~\ref{fig:spectrum}(a)). Stability is never lost because $\max_V(g(V)-V^2/4)=1.401<\pi^2$: the ionisation gain grows linearly in $V$, the drift loss quadratically. The leading eigenvalue is real at every computed $V$ for $\delta=10^{-3},10^{-2}$; for $\delta=10^{-4}$ the ion and electron eigenvalues cross near $\Ec$ and form a nearly real pair ($|\mathrm{Im}\,\lambda|=2.3\times10^{-6}$ at $V=0.13$). For $\delta=10^{-3}$, complex-conjugate pairs occur deeper in the spectrum for $V\ge11.35$ ($V\ge8.45$ for $\delta=10^{-2}$; rightmost pair $-3.004\pm0.586\,i$ at $V=14$, $M=100$; Figure~\ref{fig:spectrum}(b)).

\begin{figure}[!t]
 \centering
 \includegraphics[width=\linewidth]{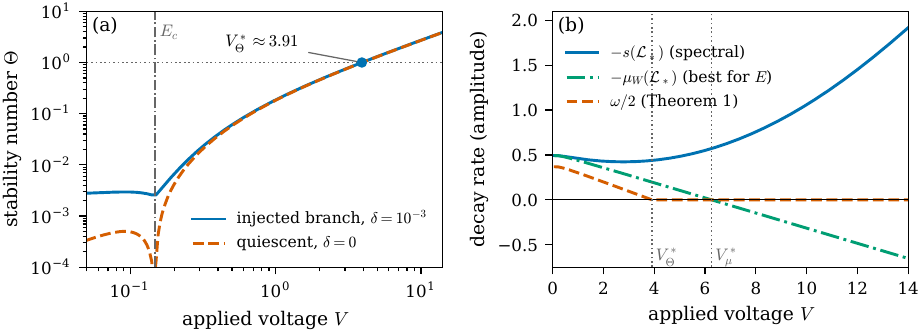}
 \caption[Stability number and decay rates in the one-dimensional gap]{He--Xie regime in the one-dimensional gap, $M=400$.
 \emph{(a)} Stability number $\Theta(V)$ from \eqref{eq:Theta} ($\lambda_1=\pi^2$, $C_b=8$, $C_g=2$) along the steady branch with $\delta=10^{-3}$ (solid) and at the quiescent state ($\delta=0$, dashed); it crosses $1$ at $\VT=3.913$ and $3.932$, respectively.
 \emph{(b)} Amplitude decay rates for $\delta=10^{-3}$: the rate $\omega/2$ guaranteed by Theorem~\ref{thm:main}, the true rate $-s(\mathcal L_\ast)$, and $-\mu_W(\mathcal L_\ast)$, the best rate the energy $E$ gives for the linearised flow \eqref{eq:muW}, negative beyond $V^\ast_\mu=6.261$.}
 \label{fig:theta}
\end{figure}

\begin{figure}[!t]
 \centering
 \includegraphics[width=\linewidth]{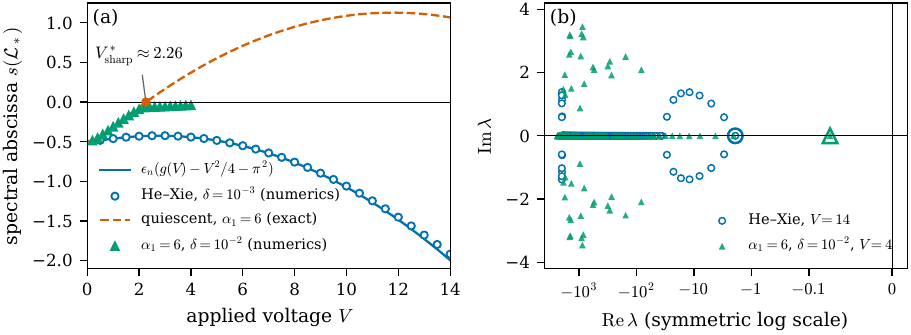}
 \caption[Spectral computations in the one-dimensional gap]{Spectral computations in the one-dimensional gap. \emph{(a)} Spectral abscissa $s(\mathcal L_\ast)$: He--Xie regime ($\delta=10^{-3}$, $M=400$, circles) with the prediction \eqref{eq:liouville} (solid); quiescent state for $\alpha_1=6$ (exact, dashed), crossing $0$ at $\Vs=2.263$; strong-multiplication branch ($\delta=10^{-2}$, $M=100$, triangles).
 \emph{(b)} Spectrum of $\mathcal L_\ast$ ($M=100$, symmetric-log real axis) for the He--Xie branch at $V=14$ and for strong multiplication at $V=4$. The rightmost eigenvalues (large symbols, $-1.917$ and $-0.0431$) are real; complex-conjugate pairs lie further left.}
 \label{fig:spectrum}
\end{figure}

Along the branch, $\Theta$ (Figure~\ref{fig:theta}(a)) crosses $1$ at $\VT=3.913$ ($3.930$ for $\delta=10^{-4}$, $3.700$ for $\delta=10^{-2}$), close to the value $3.932$ of the quiescent state (Proposition~\ref{prop:q-theta}). Where $\Theta<1$, the guaranteed amplitude rate $\omega/2$ is a fraction of the true one: $(\omega/2)/|s(\mathcal L_\ast)|=0.65$, $0.46$, $0.23$ at $V=1,2,3$ (Figure~\ref{fig:theta}(b)). The applied voltages $V\in\{0.5,1,1.5,2\}$ of the sweep in \cite[Sect.~3.2]{HX} lie where $\Theta<1$ in this one-dimensional analogue. For the computed injected states, which have equal mobilities, a bounded vacuum field and $\delta>0$, the transient solutions provided by (H0) are global in time by \cite[Thm.~1.2]{He26}, equal diffusivities in the scaled model being equal mobilities; thus $T_{\max}=\infty$ there.

\begin{figure}[!t]
 \centering
 \includegraphics[width=\linewidth]{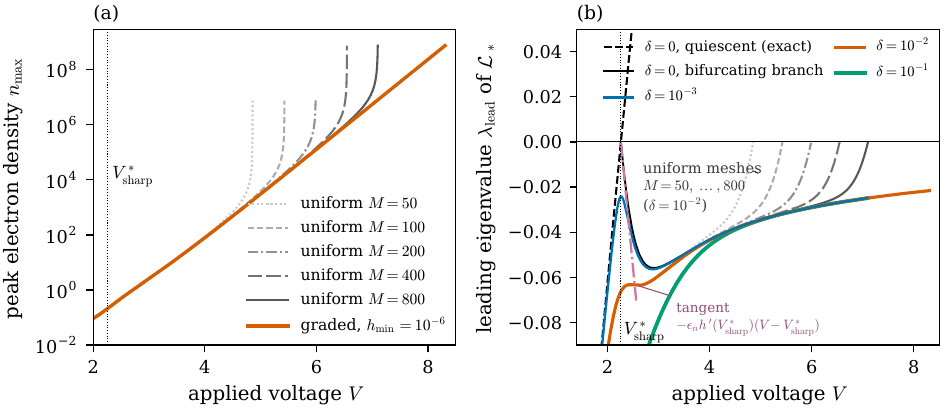}
 \caption[Strong-multiplication branch]{Strong multiplication in the one-dimensional gap. \emph{(a)} Peak electron density along the injected branch ($\delta=10^{-2}$). On uniform meshes (grey, darker with increasing $M$, $M=50,\dots,800$) the branch has an apparent, mesh-dependent vertical asymptote at $V_{\max}(M)$. The graded mesh ($h_{\min}=10^{-6}$) shows none.
 \emph{(b)} Leading eigenvalue $\lmax$ of $\mathcal L_\ast$. Dashed: quiescent state ($\delta=0$, exact), changing sign at $\Vs=2.2626$ (dotted). Thin black, from $\Vs$: the $\delta=0$ bifurcating branch; dash-dotted: its predicted tangent $-\epn h'(\Vs)(V-\Vs)$ (Proposition~\ref{prop:bif-stab}(b)). Coloured: injected branches, $\delta=10^{-3},10^{-2},10^{-1}$, on the graded mesh with $h_{\min}=10^{-5}$ ($\delta=10^{-2}$ continued with $h_{\min}=10^{-6}$). Grey: uniform meshes ($\delta=10^{-2}$, shown for $V\ge3$, below which they coincide with the graded curve), with $\lmax\to0^-$ only at the spurious asymptote.}
 \label{fig:branch}
\end{figure}

\paragraph{Strong multiplication.} The quiescent state is unstable for $\Vs=2.2626<V<21.30$ (Proposition~\ref{prop:q-spec}, Table~\ref{tab:quiescent}). For $\delta=0$, the branch of positive steady states bifurcating at $\Vs$ (Theorem~\ref{thm:bif}) is supercritical and takes over the stability of the quiescent state (Proposition~\ref{prop:bif-stab}). The computed branch agrees: $V=\Vs+0.692\,Q+O(Q^2)$ and, for its leading eigenvalue $\lmax$ (rightmost, real here, so $\lmax=s(\mathcal L_\ast)$), $\lmax=-0.234\,(V-\Vs)+o(V-\Vs)$, against the predicted $\tau'(0)/\int_0^1(P_1+N_1)\dx=0.6923$ and $-\epn h'(\Vs)=-0.2343$; the graded-mesh fits $0.69219$ and $-0.23427$ differ relatively by $1.3\times10^{-4}$ and $2.0\times10^{-5}$, within the discretisation error (Proposition~\ref{prop:bif-stab}(c)). Injection ($\delta>0$) unfolds this into an imperfect bifurcation. The injected branch is smooth, and $\lmax$ comes closest to zero near $\Vs$, where $\max_V\lmax\approx-c\sqrt\delta$ with $c=0.80,0.80,0.79,0.76$ for $\delta=10^{-6},10^{-5},10^{-4},10^{-3}$; for $\delta=10^{-2},10^{-1}$ there is no near-zero dip (Figure~\ref{fig:branch}(b)).

On uniform meshes ($M=50,\dots,800$) the branch runs into an apparent asymptote $V\to V_{\max}(M)$ with $n_{\max}\to\infty$ and $\lmax\to0^-$, where $V_{\max}(M)=4.86,\,5.43,\,5.99,\,6.55,\,7.10$ (extrapolated, correction $\le4\times10^{-3}$) grows like $0.81\ln M$. This is a discretisation artefact: the electrode boundary layers become thinner than the first cell, whose potential drop saturates at about $0.84$; the graded meshes resolve them. At $Q=10^7$, $V$ changes by $2\times10^{-4}$ between $h_{\min}=10^{-5}$ and $10^{-6}$, and by $4\times10^{-3}$ when the core cells are halved and the grading ratio is reduced to $1.05$. The branch continues past every $V_{\max}(M)$, with $\mathrm dV/\mathrm d\log_{10}Q$ decreasing from $0.66$ to $0.611$ and varying by less than $0.002$ for $10^5\le Q\le10^9$. It reaches $V=8.31$, $n_{\max}=7.5\times10^8$ at $Q=1.01\times10^9$ (Figure~\ref{fig:branch}(a)), and $-0.0271\le\lmax\le-0.0216$ for $Q\in[10^6,10^9]$.

On every mesh for $\delta=10^{-2}$, and for $\delta=10^{-3},10^{-1}$ on the mesh with $h_{\min}=10^{-5}$, $V(Q)$ is strictly increasing, $\operatorname{sign}\det\mathcal R_u$ and $\operatorname{sign}\det A$ are constant, and the leading eigenvalue is real, simple and negative wherever the spectrum was computed (every continuation point, or every second or fourth on the finest meshes). This is consistent with Cramer's rule: along a branch continued regularly in $Q$, $\mathrm dV/\mathrm dQ=\det\mathcal R_u/\det A$, and $\det\mathcal R_u$ equals $\det\mathcal L_\ast$ up to the fixed nonzero factor $\det J_{\phi\phi}$, so a simple real eigenvalue of $\mathcal L_\ast$ can change sign only at a turning point of $V(Q)$ or at a branch point ($\det A=0$). For $\delta=10^{-2}$, complex eigenvalues (Figure~\ref{fig:spectrum}(b)) arise at $V\approx2.1$ from the merging of the second and third eigenvalues, have real part $\le-1.17$, and are mesh-dependent in number and imaginary part; the gap between $\lmax$ and the rest of the spectrum is at least $0.058$; for $\delta=10^{-3}$ and $10^{-1}$ complex eigenvalues have real part $\le-1.14$ and the gap is at least $0.012$. The only unstable steady states found for $\delta>0$ lie on a second, unphysical branch with negative densities and one positive eigenvalue; near $\Vs$ it joins the unstable negative half-branch $s<0$ of Theorem~\ref{thm:bif} (Proposition~\ref{prop:bif-stab}(b)) to the sign-changing injected states of Proposition~\ref{prop:bif-inj}(ii).

Within the computed range ($V\le8.31$, $Q\le10^9$) there is no loss of stability on the injected branches, and $V(Q)$ has neither a fold nor an asymptote. Whether $V\to\infty$ or $\lmax\to0$ as $Q\to\infty$ in the continuum problem remains open. The criterion of Theorem~\ref{thm:main} is of little use on this branch: $\VT=0.787$, and at $V=4$, where $n_{\max}\approx79$, $\Theta\approx1.7\times10^6$ ($M=200$) is dominated by the space-charge term.

\section{Discussion and open problems}\label{sec:concl}

\subsection{The size of admissible perturbations}\label{sec:small}
In Theorem~\ref{thm:main}(a) the data must be small only to absorb the cubic terms \eqref{eq:c} and
\eqref{eq:Sg-quad}. The drift self-interaction in \eqref{eq:c} is bounded quadratically using only $p,n\ge0$
(Theorem~\ref{thm:main}(b), Remark~\ref{rem:cubic}). The genuine obstruction is \eqref{eq:Sg-quad}: a charge
perturbation changes the field and hence the ionisation rate felt by the perturbed electrons. Whether this
restriction can be removed is open. Finite-time blow-up is excluded by \cite[Thm.~1.2]{He26} when $\epp=\epn$ and
$\grad\phi_D\in L^\infty(\Om)$, and in general a finite-time singularity requires the charge $p-n$ to be unbounded
in $\HD'$ \cite[Thm.~1.1]{He26}; so the question is whether large perturbations of a stable steady state can grow
without bound as $t\to\infty$, which is the breakdown-threshold problem of \cite[Problem~6.2]{He26}. If they can,
a sub-threshold device is only \emph{metastable}, and the boundary of its basin of attraction is a natural dynamical
notion of breakdown.

\subsection{Relation to the free-energy method and to the equilibrium theory}\label{sec:relation}
The classical theory of the van Roosbroeck system rests on a Lyapunov free energy and, at thermal equilibrium, on a
self-adjoint linearisation. We show at a formal level that both fail at a biased, ionisation-driven steady state
(Table~\ref{tab:relation}).

\paragraph{Relative entropy.}\label{sec:entropy}
Testing with quasi-Fermi potentials gives free-energy dissipation for semiconductors (cf.\
\cite{Gaj,GG,Jungel}). Here put $\mu_p\eqdef\log p+\phi$ and $\mu_n\eqdef\log n-\phi$; then
\eqref{eq:trans-p}--\eqref{eq:trans-n} read $\partial_tp=\diver J_p+F$ and $\partial_tn=\diver J_n+F$, with
$J_p=\epp p\grad\mu_p-p\bm v$ and $J_n=\epn n\grad\mu_n-n\bm v$. Suppose that $p_\ast,n_\ast>0$, which (H1) does not
guarantee. Write $J_{p\ast}$, $J_{n\ast}$ and $F_\ast$ for the steady fluxes and source,
$\mu_l^{\rm rel}\eqdef\mu_l-\mu_{l\ast}$, and
\[
 \mathcal H\eqdef\int_\Om\Big[p\log\tfrac p{p_\ast}-p+p_\ast+n\log\tfrac n{n_\ast}-n+n_\ast+\tfrac\ep2|\grad\psi|^2\Big]\dx .
\]
Since $J_p=\epp p\grad\mu_p^{\rm rel}+\frac p{p_\ast}J_{p\ast}$ (likewise for $n$), $\diver J_{l\ast}=-F_\ast$,
$\mu_l^{\rm rel}=0$ and $p/p_\ast=n/n_\ast=1$ on $\dD$, and the normal fluxes vanish on $\dN$, an integration by
parts gives, for smooth positive solutions,
\begin{equation}\label{eq:Hdot}
\begin{split}
 \frac{\mathrm d}{\mathrm dt}\mathcal H={}&-\int_\Om\big(\epp p|\grad\mu_p^{\rm rel}|^2+\epn n|\grad\mu_n^{\rm rel}|^2\big)\dx
 \;\underbrace{-\int_\Om\Big(\tfrac p{p_\ast}J_{p\ast}-\tfrac n{n_\ast}J_{n\ast}\Big)\cdot\grad\psi\dx}_{\text{(O1)}}\\
 &+\underbrace{\int_\Om\Big[F\Big(\log\tfrac p{p_\ast}+\log\tfrac n{n_\ast}\Big)-F_\ast\Big(\tfrac p{p_\ast}+\tfrac n{n_\ast}-2\Big)\Big]\dx}_{\text{(O2)}} .
\end{split}
\end{equation}
\begin{itemize}
\item[(O1)] \emph{Current.} At thermal equilibrium $J_{p\ast}=J_{n\ast}=0$. At a biased steady state, (O1) is
indefinite, linear in $\grad\psi$ and, since $\int_\Om(J_{p\ast}-J_{n\ast})\cdot\grad\psi\dx=0$, quadratic in the
perturbation. With the field frozen ($\psi\equiv0$) and no source, $\mathcal H$ is nonincreasing even at a
current-carrying state, in the spirit of the relative entropy principle for linear equations \cite{MMP}; it is the
self-consistent field that destroys monotonicity.
\item[(O2)] \emph{Ionisation.} To second order in $(P,N)$, the local part of (O2) is
$\epn g_\ast\big[N^2/(2n_\ast)+PN/p_\ast-n_\ast P^2/(2p_\ast^2)\big]$. This form is indefinite wherever $g_\ast\ne0$,
and its $N^2$ coefficient is positive above $\Ec$: its sign is set by the field, not by detailed balance. The
nonlocal terms from $g(|\grad\phi|)-g_\ast$ have no sign either.
\end{itemize}
Either term makes $\mathcal H$ nonmonotone; hence our use of the quadratic energy \eqref{eq:energy}, at the price
of the condition $\Theta<1$.

\paragraph{Linearisation at thermal equilibrium.}\label{sec:mock}
For boundary data compatible with thermal equilibrium and detailed-balance recombination, the van Roosbroeck system
is formally a gradient flow $\partial_tu=-\mathcal K(u)\mathcal G'(u)$ of the free energy $\mathcal G$, with
$\mathcal K$ symmetric and nonnegative (cf.\ \cite{Mielke11}). Its linearisation
$-\mathcal K(u_{\rm eq})\mathcal G''(u_{\rm eq})$ at the equilibrium is thus symmetric and nonpositive in the inner
product $\langle\mathcal G''(u_{\rm eq})\cdot,\cdot\rangle$, with real spectrum. The operator $\mathcal L_\ast$ has
no such factorisation: drift, Poisson coupling and gate make it non-self-adjoint, with complex eigenvalues in our
computations (Section~\ref{sec:numerics}), and its reaction term $\epn g_\ast N$ destabilises above $\Ec$. At the
quiescent state its spectrum is real for a different reason: it is block-triangular with blocks similar to self-adjoint
operators (Proposition~\ref{prop:q-spec}). Consequently:
(i)~at an equilibrium, smallness is needed only to control the cubic remainder, whereas Theorem~\ref{thm:main} needs
both $\Theta<1$ (linear) and small data (nonlinear);
(ii)~functionals built from the second variation of the free energy carry the steady densities as weights and absorb
the Poisson coupling, whereas $E$ collects the indefinite couplings into $\Theta$ and is conservative
($\VT/\Vs=0.52$ at the quiescent state with $\alpha_1=6$, Table~\ref{tab:quiescent}); nor does $E$ use the
dielectric-relaxation sink (Remark~\ref{rem:relax});
(iii)~global decay at equilibrium relies on the Lyapunov free energy, which by (O1) and (O2) is absent here.

\begin{table}[t]
\centering
\small
\caption{Structural comparison with the classical theory of the van Roosbroeck system.}
\label{tab:relation}
\renewcommand{\arraystretch}{1.15}
\begin{tabular}{p{0.17\linewidth}p{0.37\linewidth}p{0.37\linewidth}}
\toprule
 & van Roosbroeck with detailed balance (cf.\ \cite{Mock74,Mock75,Gaj,GG}) & This paper \\ \midrule
Reference state & thermal equilibrium, $J_\ast=0$; steady states under small data \cite{Gaj85b} & biased, $J_\ast\ne0$, impact ionisation \\
Functional & free energy & mobility-weighted $L^2$ energy \eqref{eq:energy} \\
Linearisation & self-adjoint, nonpositive & non-self-adjoint; $s(\mathcal L_\ast)$ may cross $0$ \\
Nonlinear result & global in time; convergence under sufficient conditions \cite{Gaj}; decay of arbitrary perturbations under small data \cite{Gaj85b} & small perturbations, if $\Theta<1$ (Theorem~\ref{thm:main}); quiescent state: whenever $s(\mathcal L_\ast)<0$ (Proposition~\ref{prop:q-stab}) \\ \bottomrule
\end{tabular}
\end{table}

\subsection{Open problems}\label{sec:open}
Three further problems stand out.
\begin{enumerate}
\item \emph{The sharp threshold in $d=2,3$.} Beyond the quiescent state we have computed $s(\mathcal L_\ast)$, and
hence the sharp threshold $\Vs$, only in one dimension. With curved electrodes, Dirichlet--Neumann junctions or a gas
flow, the drift is not unidirectional and the leading eigenvalue need not be real. Whether stability is then lost
through a real eigenvalue or through a complex pair (cf.\ the possible travelling-wave instability leading to pulsed
oscillations in Budd's corona model \cite{Budd}) is open. Between concentric spheres or cylinders, Strauss
and Suzuki \cite{StraussSuzuki25} obtain a connected family of steady states joining the non-ionised gas to a plasma.
More modestly: can the relaxation sink and steady-state weights narrow the gap between the guaranteed threshold
$\VT$ and $\Vs$?
\item \emph{Secondary emission.} Without secondary emission, and as $F$ does not depend on $p$, electron
back-diffusion is the only feedback at the quiescent state. Ion-induced emission at the cathode, as in
\cite{SuzukiTani18}, couples the species at the electrodes and destroys the block-triangular structure; one expects the threshold then to involve the emission coefficient $\gamma_{\rm se}$, as in the
Townsend criterion \cite{Raizer}. For the Degond--Lucquin-Desreux--Morrow model with secondary emission, Strauss and Suzuki
\cite{StraussSuzukiSE} characterise the sparking and anti-sparking voltages explicitly and construct a global branch
of steady states from the sparking voltage. How our results change is open.
\item \emph{The high-density branch.} With strong multiplication, the computed injected branch stays stable up to very
large total charge, with $V$ growing roughly logarithmically in it. Deciding whether $V\to\infty$, or whether
the leading eigenvalue tends to zero, as the charge tends to infinity requires an asymptotic analysis of the electrode
sheaths. The injection-free branch bifurcating at $\Vs$ is proved to exist, with direction given by \eqref{eq:tau1}
(supercritical for the parameters of Section~\ref{sec:numerics}) and with exchange of linear stability
(Theorem~\ref{thm:bif}, Proposition~\ref{prop:bif-stab}), but only near $\Vs$; nonlinear stability along it rests
on the principle of linearised stability, which Section~\ref{sec:pls} only outlines. Its global continuation is
open: does it coincide with the curve bifurcating at $V^{\ast\ast}$, where the quiescent state regains stability
(end of Section~\ref{sec:bif}), as the anti-sparking alternative of Strauss and Suzuki \cite{StraussSuzuki19} for
the Degond--Lucquin-Desreux--Morrow model would suggest, or does it carry unbounded densities? How
this branch relates to the breakdown threshold of \cite[Problem~6.2]{He26}, a voltage separating relaxation to a
stable steady state from unbounded growth as $t\to\infty$, is open as well.
\end{enumerate}

\section*{Code availability} The Python code for Sections~\ref{sec:quiescent}, \ref{sec:bif} and~\ref{sec:numerics} is
provided as supplementary material.


\begin{thebibliography}{99}

\bibitem{Budd} C.~J.~Budd,
 \emph{Coronas and the space charge problem}, European J.\ Appl.\ Math.\ \textbf{2} (1991), 43--81.

\bibitem{CR71} M.~G.~Crandall, P.~H.~Rabinowitz, \emph{Bifurcation from simple eigenvalues}, J.~Funct.\ Anal.\ \textbf{8} (1971), 321--340.

\bibitem{CR73} M.~G.~Crandall, P.~H.~Rabinowitz, \emph{Bifurcation, perturbation of simple eigenvalues, and linearized stability}, Arch.\ Rational Mech.\ Anal.\ \textbf{52} (1973), 161--180.

\bibitem{Dauge} M.~Dauge, \emph{Elliptic Boundary Value Problems on Corner Domains: Smoothness and
 Asymptotics of Solutions}, Lecture Notes in Math.\ \textbf{1341}, Springer, Berlin, 1988.

\bibitem{DegondLD07} P.~Degond, B.~Lucquin-Desreux, \emph{Mathematical models of electrical
 discharges in air at atmospheric pressure: a derivation from asymptotic analysis},
 Int.\ J.\ Comput.\ Sci.\ Math.\ \textbf{1} (2007), 58--97.

\bibitem{DKR} K.~Disser, H.-C.~Kaiser, J.~Rehberg, \emph{Optimal Sobolev regularity for linear
 second-order divergence elliptic operators occurring in real-world problems},
 SIAM J.\ Math.\ Anal.\ \textbf{47} (2015), 1719--1746.

\bibitem{EbertEtAl06} U.~Ebert, C.~Montijn, T.~M.~P.~Briels, W.~Hundsdorfer, B.~Meulenbroek,
 A.~Rocco, E.~M.~van~Veldhuizen, \emph{The multiscale nature of streamers},
 Plasma Sources Sci.\ Technol.\ \textbf{15} (2006), S118--S129.

\bibitem{Gaj} H.~Gajewski,
 \emph{On existence, uniqueness and asymptotic behavior of solutions of the basic equations for
 carrier transport in semiconductors}, Z.~Angew.\ Math.\ Mech.\ \textbf{65} (1985), 101--108.

\bibitem{Gaj85b} H.~Gajewski,
 \emph{On uniqueness and stability of steady-state carrier distributions in semiconductors},
 in: J.~Vosmansk\'y, M.~Zl\'amal (eds.), Equadiff~6 (Brno, 1985), Lecture Notes in Math.\
 \textbf{1192}, Springer, Berlin, 1986, pp.~209--214.

\bibitem{GG} H.~Gajewski, K.~Gr\"oger,
 \emph{On the basic equations for carrier transport in semiconductors},
 J.~Math.\ Anal.\ Appl.\ \textbf{113} (1986), 12--35.

\bibitem{GilbargTrudinger} D.~Gilbarg, N.~S.~Trudinger, \emph{Elliptic Partial Differential Equations of
 Second Order}, Classics Math., Springer, Berlin, 2001.

\bibitem{GHL} H.~Gimperlein, R.~He, A.~A.~Lacey,
 \emph{Analysis of a model for electrical discharge in MEMS}, J.~Differential Equations, in press (2026);
 arXiv:2602.21439.

\bibitem{GH97} A.~Glitzky, R.~H\"unlich, \emph{Energetic estimates and asymptotics for
 electro-reaction--diffusion systems}, Z.~Angew.\ Math.\ Mech.\ \textbf{77} (1997), 823--832.

\bibitem{GoPohlman} D.~B.~Go, D.~A.~Pohlman, \emph{A mathematical model of the modified Paschen's
 curve for breakdown in microscale gaps}, J.~Appl.\ Phys.\ \textbf{107} (2010), 103303.

\bibitem{Grisvard} P.~Grisvard, \emph{Elliptic Problems in Nonsmooth Domains},
 Monogr.\ Stud.\ Math.\ \textbf{24}, Pitman, Boston, 1985; reprinted as Classics Appl.\ Math.\
 \textbf{69}, SIAM, Philadelphia, 2011.

\bibitem{Groger} K.~Gr\"oger, \emph{A $W^{1,p}$-estimate for solutions to mixed boundary value
 problems for second order elliptic differential equations}, Math.\ Ann.\ \textbf{283} (1989), 679--687.

\bibitem{HDR} R.~Haller-Dintelmann, J.~Rehberg, \emph{Maximal parabolic regularity for divergence
 operators including mixed boundary conditions}, J.~Differential Equations \textbf{247} (2009), 1354--1396.

\bibitem{He26} R.~He, \emph{Global existence for a drift--diffusion model of electrical discharge in MEMS},
 preprint, arXiv:2611.05262 (2026).

\bibitem{HX} R.~He, W.~Xie,
 \emph{Analysis and numerics of a stationary drift--diffusion model for electrical discharge in MEMS},
 preprint, arXiv:2606.28223 (2026).

\bibitem{Henry} D.~Henry,
 \emph{Geometric Theory of Semilinear Parabolic Equations}, Lecture Notes in Math.\ \textbf{840},
 Springer, Berlin, 1981.

\bibitem{Jungel} A.~J\"ungel, \emph{Transport Equations for Semiconductors}, Lecture Notes in Phys.\
 \textbf{773}, Springer, Berlin, 2009.

\bibitem{Jungel16} A.~J\"ungel, \emph{Entropy Methods for Diffusive Partial Differential Equations}, SpringerBriefs Math., Springer, Cham, 2016.

\bibitem{KNR} H.-C.~Kaiser, H.~Neidhardt, J.~Rehberg, \emph{Classical solutions of drift--diffusion
 equations for semiconductor devices: the two-dimensional case}, Nonlinear Anal.\ \textbf{71} (2009),
 1584--1605.

\bibitem{Kato} T.~Kato, \emph{Perturbation Theory for Linear Operators}, Classics Math.,
 Springer, Berlin, 1995 (reprint of the 1980 edition).

\bibitem{Kielhofer} H.~Kielh\"ofer, \emph{Bifurcation Theory: An Introduction with Applications to Partial
 Differential Equations}, 2nd ed., Appl.\ Math.\ Sci.\ \textbf{156}, Springer, New York, 2012.

\bibitem{LionsMagenes} J.-L.~Lions, E.~Magenes, \emph{Non-Homogeneous Boundary Value Problems and Applications}, Vol.~I, Grundlehren Math.\ Wiss.\ \textbf{181}, Springer, Berlin, 1972.

\bibitem{LovelessGarner} A.~M.~Loveless, A.~L.~Garner, \emph{A universal theory for gas breakdown from microscale to the classical Paschen law}, Phys.\ Plasmas \textbf{24} (2017), 113522.

\bibitem{Lunardi} A.~Lunardi,
 \emph{Analytic Semigroups and Optimal Regularity in Parabolic Problems},
 Progr.\ Nonlinear Differential Equations Appl.\ \textbf{16}, Birkh\"auser, Basel, 1995.

\bibitem{Markowich} P.~A.~Markowich, \emph{The Stationary Semiconductor Device Equations},
 Computational Microelectronics, Springer, Vienna, 1986.

\bibitem{MRS} P.~A.~Markowich, C.~A.~Ringhofer, C.~Schmeiser, \emph{Semiconductor Equations},
 Springer, Vienna, 1990.

\bibitem{MMP} P.~Michel, S.~Mischler, B.~Perthame, \emph{General relative entropy inequality: an
 illustration on growth models}, J.~Math.\ Pures Appl.\ (9) \textbf{84} (2005), 1235--1260.

\bibitem{Mielke11} A.~Mielke, \emph{A gradient structure for reaction--diffusion systems and for
 energy--drift--diffusion systems}, Nonlinearity \textbf{24} (2011), 1329--1346.

\bibitem{Mock74} M.~S.~Mock,
 \emph{An initial value problem from semiconductor device theory},
 SIAM J.\ Math.\ Anal.\ \textbf{5} (1974), 597--612.

\bibitem{Mock75} M.~S.~Mock,
 \emph{Asymptotic behavior of solutions of transport equations for semiconductor devices},
 J.~Math.\ Anal.\ Appl.\ \textbf{49} (1975), 215--225.

\bibitem{Morrow85} R.~Morrow, \emph{Theory of negative corona in oxygen}, Phys.\ Rev.~A \textbf{32}
 (1985), 1799--1809.

\bibitem{Pruss} J.~Pr\"uss, G.~Simonett,
 \emph{Moving Interfaces and Quasilinear Parabolic Evolution Equations},
 Monogr.\ Math.\ \textbf{105}, Birkh\"auser/Springer, Cham, 2016.

\bibitem{PSZ09} J.~Pr\"uss, G.~Simonett, R.~Zacher, \emph{On convergence of solutions to equilibria
 for quasilinear parabolic problems}, J.~Differential Equations \textbf{246} (2009), 3902--3931.

\bibitem{Raizer} Yu.~P.~Raizer, \emph{Gas Discharge Physics}, Springer, Berlin, 1991.

\bibitem{SG69} D.~L.~Scharfetter, H.~K.~Gummel, \emph{Large-signal analysis of a silicon Read diode oscillator}, IEEE Trans.\ Electron Devices \textbf{16} (1969), 64--77.

\bibitem{SeverinNouri02} F.~Severin, A.~Nouri, \emph{A mathematical analysis of electrical discharges},
 Quart.\ Appl.\ Math.\ \textbf{60} (2002), 131--152.

\bibitem{SijacicEbert02} D.~D.~\v{S}ija\v{c}i\'c, U.~Ebert, \emph{Transition from Townsend to glow
 discharge: subcritical, mixed, or supercritical characteristics}, Phys.\ Rev.~E \textbf{66} (2002), 066410.

\bibitem{Slotboom73} J.~W.~Slotboom, \emph{Computer-aided two-dimensional analysis of bipolar transistors}, IEEE Trans.\ Electron Devices \textbf{20} (1973), 669--679.

\bibitem{SquireTrapp} W.~Squire, G.~Trapp, \emph{Using complex variables to estimate derivatives of real functions}, SIAM Rev.\ \textbf{40} (1998), 110--112.

\bibitem{StraussSuzuki19} W.~A.~Strauss, M.~Suzuki, \emph{Large amplitude stationary solutions of the
 Morrow model of gas ionization}, Kinet.\ Relat.\ Models \textbf{12} (2019), 1297--1312.

\bibitem{StraussSuzukiSE} W.~A.~Strauss, M.~Suzuki, \emph{Steady states of gas ionization with secondary
 emission}, Methods Appl.\ Anal.\ \textbf{29} (2022), 1--30.

\bibitem{StraussSuzuki25} W.~A.~Strauss, M.~Suzuki, \emph{Ionized gas in an annular region}, Comm.\ Math.\
 Phys.\ \textbf{406} (2025), 135.

\bibitem{StrongSkinnerTien} F.~W.~Strong, J.~L.~Skinner, N.~C.~Tien, \emph{Electrical discharge across
 micrometer-scale gaps for planar MEMS structures in air at atmospheric pressure},
 J.~Micromech.\ Microeng.\ \textbf{18} (2008), 075025.

\bibitem{SuzukiTani18} M.~Suzuki, A.~Tani, \emph{Time-local solvability of the
 Degond--Lucquin-Desreux--Morrow model for gas discharge}, SIAM J.\ Math.\ Anal.\ \textbf{50} (2018),
 5096--5118.

\bibitem{SuzukiTani20} M.~Suzuki, A.~Tani, \emph{Bifurcation analysis of the
 Degond--Lucquin-Desreux--Morrow model for gas discharge}, J.~Differential Equations \textbf{268}
 (2020), 4733--4755.

\bibitem{TorresDhariwal} J.~M.~Torres, R.~S.~Dhariwal, \emph{Electric field breakdown at micrometre
 separations}, Nanotechnology \textbf{10} (1999), 102--107.

\bibitem{Townsend} J.~S.~Townsend, \emph{Electricity in Gases}, Clarendon Press, Oxford, 1915.

\end{thebibliography}
\end{document}